\documentclass[12pt,a4paper,reqno]{amsart}
\usepackage[paperheight=11in,paperwidth=8.5in]{geometry}
\usepackage[utf8]{inputenc}
\usepackage{amsmath,amsfonts,amsthm,amssymb}
\usepackage{graphicx,enumerate}
\usepackage{float}
\usepackage{mathtools,bm}
\IfFileExists{mathabx.sty}{\usepackage{mathabx}}{}
\usepackage{todonotes}
\usepackage{forest}
\usepackage{comment}
\pdfoutput=1
\makeatletter
\def\l@section{\@tocline{1}{2pt plus1pt}{0pt}{}{\bfseries}}
\def\l@subsection{\@tocline{2}{0pt}{2pc}{2pc}{}}
\makeatother
\makeatletter
\def\subsection{\@startsection{subsection}{2}{\z@}%
	{-3.25ex\@plus -1ex \@minus -.2ex}%
	{1.5ex \@plus .2ex}%
	{\normalfont\bfseries\boldmath}}
\def\subsubsection{\@startsection{subsubsection}{3}%
	\z@{.5\linespacing\@plus.7\linespacing}{-.5em}%
	{\normalfont\bfseries\boldmath}}
\renewcommand\paragraph{\@startsection{paragraph}{4}{\z@}%
	{3.25ex \@plus1ex \@minus.2ex}%
	{-1em}%
	{\normalfont\normalsize\bfseries}}
\makeatother

\numberwithin{equation}{section}
\newtheorem{theorem}{Theorem}[section]
\newtheorem*{theorem*}{Theorem}

\newtheorem{observation}[theorem]{Observation}
\newtheorem{lemma}[theorem]{Lemma}
\newtheorem{proposition}[theorem]{Proposition}

\theoremstyle{definition}
\newtheorem{remark}[theorem]{Remark}

\newtheorem{definition}[theorem]{Definition}

\newcommand{\R}{\mathbb{R}}

\newcommand{\Z}{\mathbb{Z}}
\newcommand{\N}{\mathbb{N}}
\newcommand{\s}{\mathcal{S}}

\renewcommand{\P}{\mathbb{P}}

\newcommand{\ci}{\tilde{\chi}}

\newcommand{\urho}{\underline{\rho}}
\newcommand{\uL}{\underline{\Lambda}}

\def\beq{\begin{equation}}
	\def\eeq{\end{equation}}

\def\beq{\begin{equation}}
	\def\eeq{\end{equation}}

\def\a{\alpha}
\def\r{\mathcal{R}}
\def\g{\gamma}
\def\b{\beta}
\def\F{\mathcal{F}}

\def\v{\varphi}

\def\o{\omega}
\def\K{\mathcal{K}}
\def\J{\mathcal{J}}

\def\B{\mathcal{B}}
\def\beq{\begin{equation}}
	\def\eeq{\end{equation}}

\def\beq{\begin{equation}}
	\def\eeq{\end{equation}}

\def\ep{\epsilon}
\def\L{\Lambda}
\def\O{\Omega}
\def\T{\mathbb{T}}
\def\I{\mathcal{I}}

\DeclareMathOperator{\supp}{supp}
\DeclareMathOperator{\sgn}{sgn}
\DeclareMathOperator{\pv}{p.v.}
\DeclareMathOperator{\dist}{dist}
\allowdisplaybreaks

\title[The bilinear Hilbert transform and maximal function: quadratic quasi-resonances]{\large{The bilinear Hilbert transform and maximal function along hybrid curves:\\\smallskip the quadratic (quasi) resonant setting}}

\author[V. Lie]{Victor Lie}
\address[V. Lie]{Department of Mathematics, Purdue University, IN 47907, USA \& Institute of Mathematics of the Romanian Academy, Bucharest, RO 70700, P.O. Box 1-764, Romania.}
\email{vlie@purdue.edu}

\date{\today}

\newcommand{\Av}{\operatorname{Av}}

\makeatletter
\let\fig@pinned\@float@HH
\newcommand{\figneeds}[2]{\par\penalty0\relax\typeout{FIGSPACE #2 avail=\the\dimexpr\pagegoal-\pagetotal\relax\space need=#1}%
  \ifdim\dimexpr\pagegoal-\pagetotal\relax<#1\relax\gdef\@float@HH##1[H]{\global\let\@float@HH\fig@pinned\@float@Hx{##1}[!t]}\fi}
\newcommand{\headneeds}[1]{\par\penalty0\relax\ifdim\dimexpr\pagegoal-\pagetotal\relax<#1\relax\newpage\fi}
\makeatother
\begin{document}
\begin{abstract}
For $a\notin\{0,-1\}$, $b\neq0$ we show that the quadratic quasi-resonant bilinear Hilbert transform defined by 
$$H_{a,b}^{2}(f,g)(x):=\pv\!\int_\R f(x-t)\, g(x+a\,t+b\,t^2)\,\frac{dt}{t}$$
is bounded from $L^p\times L^q$ to $L^r$ whenever $\frac1p+\frac1q=\frac1r$, $1<p,q\leq\infty$ and $\frac23<r<\infty$. The same bounds hold for the bilinear maximal counterpart
$$M_{a,b}^2(f,g)(x):=\sup_{\ep>0}\frac{1}{2\ep}\,\int_{-\ep}^{\ep} |f(x-t)\, g(x+a\,t+b\,t^2)|\,dt\,.$$

This settles the quadratic (quasi) resonant case left open by the non-resonant theory developed in \cite{GL22}. The core of the paper is the treatment of the so-called spatial dominant component, in which the standard linear wave-packet analysis/LGC method is replaced by a \emph{quadratic} wave-packet analysis built on the \emph{relational} time-frequency analysis developed by the author in the context of the Polynomial Carleson operator \cite{Lie09}, \cite{Lie20}. In this way a quadratic wave-packet analysis makes its first appearance within the multilinear Hilbert transform context. As such---and beyond the resolution of the concrete problem above---the present work is meant to serve as a stepping stone towards a theory of \emph{quadratic resonant multilinear operators}.
\end{abstract}
\maketitle

\setcounter{tocdepth}{1}
\tableofcontents

\section{Introduction}\label{intro}

In this paper we continue the program developed in \cite{Lie19} and \cite{GL22} on the interplay between zero and non-zero curvature features in harmonic analysis, within the theme of the bilinear Hilbert transform along curves. Our concrete goal is to provide a positive answer to Open Problem 1 in \cite{GL22}, which corresponds precisely to the case left open by the non-resonant theory developed therein: the \emph{quadratic (quasi) resonant} case $\a=2$ of the bilinear Hilbert transform and of the bilinear maximal function along the \emph{hybrid} curves $\g(t)=at+bt^{\a}$. Beyond the resolution of this specific problem, the main---philosophical---motivation of our paper resides in the \emph{method} that this resolution calls for: a \emph{quadratic wave-packet analysis}, which makes here its first appearance in the context of the multilinear operator theory. Our approach builds on the \emph{relational} time-frequency analysis developed by the author in the study of the quadratic and, more generally, of the Polynomial Carleson operator (\cite{Lie09}, \cite{Lie20}), which is transferred here from the linear, Carleson-type setting to a multilinear one. We stress that the regime treated here is a quadratic \emph{quasi}-resonant one, \emph{i.e.}, the quadratic modulation symmetry is present only in the approximate form described in Section \ref{context}. As such, our present approach is intended as a stepping stone towards building a general theory of the \emph{genuine} quadratic resonant regimes in the multilinear setting.

\begin{remark} The term \emph{hybrid} conveys that, due to the geometry of $\g$, the corresponding operators enjoy \emph{both}
\begin{itemize}
\item zero curvature features, \emph{i.e.}, the modulation invariance carried by the linear part of $\g$, as for the classical bilinear Hilbert transform \cite{LT97}, \cite{LT99}, and 
\item non-zero curvature features, \emph{i.e.}, a preferential role of the zero frequency, as for the bilinear Hilbert transform along the parabola \cite{Li13}, \cite{Lie15}, \cite{LX16}.
\end{itemize}     
  Indeed, we have: for $\a>1$ the linear term of $\g$ dominates as $|t|\to0$ and the curved one as $|t|\to\infty$ (and conversely for $0<\a<1$).
\end{remark}

\subsection{Main results}\label{mainres}

The main results of our paper are given by:

\begin{theorem}\label{main1} Let $a\in\R\setminus\{0,\,-1\}$, $b\in \R\setminus\{0\}$. Then, taking $\g(t):=a t\,+\,b t^{2}$, the operator
	\begin{equation}\label{bht}
		H_{a,b}^{2}(f,g)(x):=\pv\!\int_\R f(x-t)\, g(x+a\,t+b\,t^2)\,\frac{dt}{t}
	\end{equation}
	defined initially for Schwartz functions $f$, $g$, obeys the bound
	\begin{equation}\label{mainrmon}
		\|H_{a,b}^2(f,g)\|_{L^r}\lesssim_{a,p,q} \|f\|_{L^p}\,\|g\|_{L^q}\:,
	\end{equation}
	whenever $\frac{1}{p}+\frac{1}{q}=\frac{1}{r}$, $1< p,\,q\leq \infty$ and $\frac23<r<\infty$.
\end{theorem}

\begin{theorem} \label{main2} Let $a\in\R\setminus\{0,-1\}$, $b\in\R\setminus\{0\}$. Then the bilinear maximal function
	\begin{equation}\label{mht}
		M_{a,b}^2(f,g)(x):=\sup_{\ep>0}\frac{1}{2\ep}\,\int_{-\ep}^{\ep} |f(x-t)\, g(x+a\,t+b\,t^2)|\,dt
	\end{equation}
obeys
	\begin{equation}\label{mainrmonmax}
		\|M_{a,b}^2(f,g)\|_{L^r}\lesssim_{a,p,q} \|f\|_{L^p}\,\|g\|_{L^q}\:,
	\end{equation}
	whenever $\frac{1}{p}+\frac{1}{q}=\frac{1}{r}$, $1< p,\,q\leq \infty$ and $\frac23<r<\infty$.
\end{theorem}

\begin{observation}[\textsf{The range of the parameters}]\label{obsrange} By scaling (Observation \ref{Unifb}) the bounds \eqref{mainrmon} and \eqref{mainrmonmax} are uniform in $b\neq0$; in particular any $H^2_{a,b}$ controls the classical bilinear Hilbert transform $H^2_{a,0}$, which explains the range $r>\frac23$ and the \emph{hybrid} label. The value $a=-1$ is excluded exactly as in \cite{GL22} (degenerate linear part), while $a=0$ is the purely non-zero curvature case treated in \cite{Li13}, \cite{Lie15}, \cite{LX16}. The value $a=-\frac12$ is covered by Theorems \ref{main1} and \ref{main2} but is \emph{exceptional}: it produces a \emph{cubic} quasi-resonance in the transitional regime of the stationary component, which requires a separate argument based on \emph{cubic} wave-packets---see Section \ref{excsec} and the Appendix.
\end{observation}

\begin{observation}[\textsf{The $c$-shifted bilinear Hilbert transform along the parabola}]\label{cshift} For $c\in\R$ consider, as in \cite{GL22}, the (kernel) $c$-shifted expression
\begin{equation}\label{HPc}
H_{\mathcal{P}_{[c]}}(f,g)(x):=\pv\!\int_\R f(x-t)\,g(x+t^2)\,\frac{dt}{t-c}\,.
\end{equation}
Denoting the translation symmetry by $\tau_sf(x):=f(x-s)$, the change of variable $t\,\rightarrow\,t-\frac a2$ in \eqref{bht} gives
\begin{equation}\label{HPcid}
H_{a,1}^2(f,g)(x)=H_{\mathcal{P}_{[\frac a2]}}\big(\tau_{-\frac a2}f,\,\tau_{\frac{a^2}{4}}g\big)(x)\,.
\end{equation}
Thus Theorem \ref{main1} is equivalent to the statement that for every $c\in\R\setminus\{0,-\frac12\}$ the operator $H_{\mathcal{P}_{[c]}}$ obeys the bounds \eqref{mainrmon}, with constants depending on $c$. Regarded via \eqref{HPcid}, Open Problem 1 in \cite{GL22} is the source of inspiration for Open Problem 2 therein, which asks, in particular, for the boundedness properties of the maximal operator $\sup_{c}|H_{\mathcal{P}_{[c]}}(f,g)|$; the latter is not addressed in the present paper---it was recently answered in the negative in \cite{GP26} for general measurable shifts $c(\cdot)$, though under supplementary hypotheses on $c(\cdot)$ the answer might be different.
\end{observation}

\subsection{Context and relevance: the quadratic (quasi) resonance}\label{context}

In \cite{GL22} the authors developed a unified treatment, in the \emph{hybrid, non-resonant} setting, of three themes: Carleson type operators, Hilbert transforms and maximal operators along variable curves, and the bilinear Hilbert transform along curves. For the last theme, the main result therein states that the bilinear Hilbert transform $H^{\a}_{a,b}$ and the bilinear maximal function $M^{\a}_{a,b}$ along $\g(t)=at+bt^{\a}$, $\a\in(0,\infty)\setminus\{1,2\}$, obey the same bounds as their classical zero curvature analogues. Developing the considerations about this latter theme, we mention that the approach in \cite{GL22} relies on the LGC methodology introduced in \cite{Lie19}, whose key output is a \emph{smoothing estimate} which provides exponential decay in the parameter $m$ measuring the height of the phase of the multiplier (\cite[Proposition 4.2]{GL22}). As explained in \cite[Observation 1.8 and Section 9.2]{GL22}, the condition $\a\neq2$ is not a mere technical restriction: for $\a=2$ \emph{no decay in $m$ is possible} for the hybrid stationary component. The reason is the presence of a \emph{quadratic modulation quasi-invariance} as inferred by the following
\medskip

\noindent\textsf{\underline{Heuristic} [Quadratic modulation quasi-invariance]}: \emph{Take for simplicity $a=1$, let $j\in\N$ be large and $|t|\approx2^{-j}$, and assume that $\hat g$ is supported in an interval of length $\approx2^{-j}|A|$ centered at a frequency $A$ with $2^{2j}\leq|A|\ll2^{3j}$. Then, morally,}
\begin{equation}\label{introtrade}
g(x+t+t^2)\approx e^{iAt^2}g(x+t)\,.
\end{equation}
\emph{Indeed, on the Fourier side the curvature term $t^2$ acts as the multiplier $e^{i\eta t^2}=e^{iAt^2}\,e^{i(\eta-A)t^2}$, and on the support of $\hat g$ one has $|(\eta-A)t^2|\lesssim2^{-3j}|A|\ll1$, while the phase $|A|t^2\approx2^{-2j}|A|\gtrsim1$ is not negligible. We refer to \eqref{introtrade} as the \emph{curvature--modulation trade-off}, and to $2^{-j}|A|$ as the \emph{curvature--modulation trade-off scale}; in the notation of this paper $|A|\approx2^{m+2j}$, the trade-off scale is $2^{j+m}$, and the condition $|A|\ll2^{3j}$ corresponds to the regime $j>m$.}

\emph{Once here, we notice that the elementary identity
\begin{equation}\label{introquad}
q(x-t)+q(x+t)-2q(x)=-A\,t^2\qquad\textrm{for}\qquad q(x):=-\frac{A}{2}\,x^2
\end{equation}
shows that the quadratic factor produced by the curvature is \emph{exactly} absorbed by modulating the three inputs in the associated trilinear form $\Lambda(f,g,h)$ with the quadratic chirps $e^{iq}$, $e^{iq}$ and $e^{2iq}$, respectively.} 

Consequently, in the regime where the above heuristic is accurate, the above mentioned form does not distinguish a triple of resonant quadratic chirps from a triple of generic inputs, and this \emph{invites} us to consider a wave-packet analysis adapted to quadratic chirps. This is the reason for which it was expected in \cite{GL22} that a positive resolution of Open Problem 1 therein would rely on a \emph{relational time-frequency analysis} in the spirit of \cite{Lie09}, \cite{Lie20}, and not on the LGC methodology. The present paper confirms this intuition/expectation.

\subsection{Main ideas and structure of the paper}\label{structure}

\noindent\textbf{A philosophical outlook: higher order wave-packets versus chart coordinates.} The Heuristic above identifies the difficulty: at the spatial scale $2^{-j}$ and at the frequency $A$ the curvature of $\g$ acts as the quadratic modulation $e^{iAt^2}$, which the form is unable to distinguish from a feature of the inputs. There are two natural ways of confronting this phenomenon, opposite in spirit. Both of them are used in this paper, and the relation between them---what each one requires, what it delivers and where it stops---is, in our view, the heart of the matter.

\smallskip
\noindent\textsf{(I) Higher order wave-packet analysis.} The starting point is the Heuristic itself, taken at face value: \emph{the quasi-invariance is accepted, and it is built into the tools}. Since, by \eqref{introquad}, the factor $e^{iAt^2}$ produced by the trade-off \eqref{introtrade} is exactly absorbed by a triple of quadratic chirps, one analyzes the inputs by means of wave-packets which already carry such chirps: Gabor packets multiplied by $e^{iq}$, whose time-frequency portraits are no longer rectangles but \emph{parallelograms}, optimally localized \emph{relative to a line} of the time-frequency plane---this is the relational time-frequency analysis of \cite{Lie09}, \cite{Lie20}. Once the three chirps are factored out, what is left is a piece of the classical, flat, bilinear Hilbert transform. The label ``higher order'' refers to the degree of the phase of the wave-packets, which is dictated by the order of the resonance: quadratic in the generic situation, cubic when the cubic part of the phase can no longer be neglected. This approach is \emph{local}---it operates scale by scale and frequency band by frequency band, at the trade-off scale $2^{-j}|A|$---and \emph{intrinsic}: it lives in the time-frequency plane and uses nothing beyond the Taylor expansion of the phase up to the relevant order. Its price is that the wave-packets of different scales and bands carry different chirps, which have to be reconciled before any orthogonality between the scales can be exploited.

\smallskip
\noindent\textsf{(II) The chart coordinate.} The starting point is now the curve, and not the Heuristic: \emph{the quasi-invariance is not accepted, it is removed at its source}. One looks for a change of variables $X=\Phi(x)$ on the physical side which \emph{straightens the curve}, that is, for which
\begin{equation}\label{introchart}
\Phi(x+at+t^2)=(1+a)\,\Phi(x)-a\,\Phi(x-t)+\textrm{error}\,,
\end{equation}
so that in the coordinate $X$ the three arguments $x-t$, $x+at+t^2$ and $x$ lie, up to the error, on the straight line $(X-T,\,X+aT,\,X)$ of the classical bilinear Hilbert transform. A Taylor expansion in $t$ shows that the second order term of the error vanishes if and only if $\Phi''=c\,\Phi'$ with $c=-\frac{2}{a(1+a)}$: up to affine maps the chart has to be the exponential $\Phi(x)=e^{cx}$, and the error is then $\Phi(x)\cdot O(|t|^3)$---and $\Phi(x)\cdot O(t^4)$ precisely when $a=-\frac12$. This approach is \emph{global}---a single coordinate serves all the scales and all the frequencies at once---and \emph{geometric}: it does not adapt the tools to the operator, it brings the operator back to the classical tools. Its price is twofold: the error in \eqref{introchart}, a displacement of the second argument which is small but not zero; and the fact that a change of variables does not respect the frequency side, so that the transformed inputs lose their exact frequency localization and the transformed kernel its translation invariance.

\smallskip
\noindent\textsf{The antithesis and the link.} In view of what has been discussed above, we have:
\begin{itemize}
\item the higher order wave-packet view \textsf{(I)} is of time-frequency nature, local and intrinsic, and it modifies the \emph{wave-packets}: the tools are adapted to the operator;
\item the chart coordinate view \textsf{(II)} is of geometric nature, global and tied to the curve, and it modifies the \emph{operator}: the operator is brought back to the classical tools.
\end{itemize}
Nevertheless, these are two faces of the same mechanism: a pure frequency $e^{i\lambda X}$ in the chart coordinate $X=\frac1c(e^{cu}-1)$ is, at the second order in $u$, the quadratic chirp $e^{i\lambda(u+\frac c2u^2)}$ and, at the third order, a cubic chirp. In other words, \emph{the higher order wave-packets of \textsf{(I)} are the Gabor packets of the chart coordinate of \textsf{(II)}, read at the corresponding order}. What distinguishes the two approaches is therefore not what they see but what they are able to do, and this depends decisively on the operator at hand:
\begin{itemize}
\item \textsf{The bilinear Hilbert transform, $a\neq-\frac12$.} The quasi-resonance affects the regime in which the frequency $2^n$ of $g$ and the spatial scale $2^{-j}$ obey $n<3j$, and there both routes are, in principle, open: the displacement in \eqref{introchart} produces at the frequency $2^n$ a phase of size $O(2^{n-3j})$, which is bounded. However, for a \emph{signed} kernel the chart is not a shortcut: the bounded phase cannot be discarded and has to be kept exactly, the transformed kernel depends on $X$ and is no longer odd, and the summation over the scales still requires a discretization together with the whole tree, size and energy machinery, rebuilt in the chart coordinate. In short, \emph{for the singular integral the chart does not replace the wave-packet analysis; it only changes the wave-packets}. Since a time-frequency analysis is unavoidable in either case, we follow \textsf{(I)}: Sections \ref{twomod}--\ref{tritiles} develop the \emph{quadratic} wave-packet analysis, which relies only on the second order structure of the phase and makes the time-frequency geometry of the problem explicit.

\item \textsf{The bilinear Hilbert transform, $a=-\frac12$.} For this slope the cubic term of the error in \eqref{introchart} vanishes, which is the sign of a \emph{cubic} quasi-resonance: there is an additional range of scales, $3j\leq n<4j$, in which no decay is available and in which the quadratic wave-packets are no longer adequate, since the trade-off \eqref{introtrade} fails. Following \textsf{(I)}, the order has to be raised: the natural objects are \emph{cubic} wave-packets, whose portraits are neighborhoods of parabolic arcs. In order to construct and to handle them we use a \emph{mixture} of the two approaches (the Appendix): the cubic wave-packets are, by definition, the Gabor packets of the cubic truncation of the chart of \textsf{(II)}, employed locally, on suitable patches; in this coordinate the curve is a straight line up to a bounded phase, and the scheme of Sections \ref{twomod}--\ref{tritiles} is run once more.

\item \textsf{The bilinear maximal function.} Here \textsf{(II)} is by far the more efficient route, and the reason is \emph{positivity}. Firstly, no cancellation has to be preserved; hence the displacement in \eqref{introchart} need not be tracked: below a suitable frequency threshold it is simply absorbed by a pointwise domination by the Hardy--Littlewood maximal function. Secondly, no orthogonality between the scales is needed, since one deals with a supremum over the scales and not with a sum. Consequently, in Section \ref{Maxoutline} the corresponding part of the operator is reduced---in one step, with no discretization and for every $a$---to the classical bilinear maximal function along a line, that is, to the theorem of Lacey \cite{Lac00}, used as a black box.
\end{itemize}

\smallskip
\noindent\textsf{Beyond the present setting.} The above raises a natural question: if a chart is available, why insist on \textsf{(I)} for the bilinear Hilbert transform? Apart from the fact that, as explained, the chart would not spare us the time-frequency analysis, the main reason is that \textsf{(I)} is the approach designed to survive beyond the present setting. Indeed, a straightening chart exists precisely because our resonance is a \emph{quasi}-resonance, of geometric origin: the quadratic modulation in \eqref{introtrade} is not a symmetry of the operator but a by-product of the curvature of $\g$, and what the geometry of a curve creates, a change of variables may undo. For a \emph{genuine} quadratic resonance---an operator enjoying an exact quadratic modulation invariance---the situation is entirely different: the symmetry belongs to the very structure of the operator, there is no curve to straighten and hence no chart, and the resonance cannot be removed; it can only be respected. This is exactly what the higher order wave-packet analysis does: it does not eliminate the quadratic chirps, it measures the inputs against them. Thus \textsf{(I)} keeps its full meaning in the genuinely resonant regime, while \textsf{(II)} has no counterpart there. Seen from this angle, the quasi-resonant problem treated in this paper is a natural testing ground: the chart offers a geometric guide, while the quadratic wave-packet analysis has to be developed in full within a multilinear framework---parallelogram tiles whose slopes depend on the scale, separation, trees, sizes and energies. This is the sense in which the present paper is intended as a stepping stone towards a general theory of quadratic resonant multilinear operators.

\medskip
\noindent\textbf{Structure of the paper.} In what follows we focus on the trilinear form 
$$\L(f,g,h)=\int_\R H^2_{a,b}(f,g)\,\overline{h}\,.$$

\smallskip
\noindent\textsf{The initial decomposition (Section \ref{Reduction}).} Following \cite{GL22} we decompose $\L$ according to the spatial scale $2^{-j}$ of the kernel and to the (non)stationary behavior of the phase of the multiplier. All the resulting components are treated in \cite{GL22} without using the non-resonance condition $\a\neq2$ (Proposition \ref{inheritedbounds}), except for the stationary component with positive spatial parameter
\begin{equation}\label{Splus}
\L^S_+=\sum_{m\in\N}\sum_{j\geq C_0}\L_{j,m}\,,
\end{equation}
whose pieces live at the spatial scale $2^{-j}$ and at the frequency size $2^{n}$, $n=m+2j$. Its analysis splits along the line $j=m$ into the \emph{frequency dominant} component $\L^S_{TR,+}$ ($j\leq m$) and the \emph{spatial dominant} component $\L^S_{H,+}$ ($j>m$).

\smallskip
\noindent\textsf{The frequency dominant component (Section \ref{TRplus}).} For $a\neq-\frac12$ each piece obeys an $L^2\times L^2\times L^\infty$ bound with the gain $2^{-\ep(m-j)}$. Since this is not summable in $(j,m)$, we group the pieces according to the value of $m-j$, exploit the orthogonality within a group, and interpolate with restricted type estimates that are uniform in $m-j$. For $a=-\frac12$ the gain is $2^{-\ep(m-2j)}$, on the range $m\geq2j$, where the same scheme applies.

\smallskip
\noindent\textsf{The spatial dominant component (Sections \ref{twomod}--\ref{tritiles}).} This is the core of the paper: here no decay is available, since this is the quadratic quasi-resonance regime, and we follow the approach \textsf{(I)} of the above outlook. We prove that $\L^S_{H,+}$ admits an \emph{absolutely summable} positive model built from quadratic wave-packet coefficients on parallelogram tiles. The most natural implementation of the Heuristic---the \emph{raw model} \eqref{oldmodel}---has the correct tiles and is summable along any family of pieces having one spatial scale per frequency annulus, but it is \emph{one logarithm away} from the goal: it fails in the summation over the $\approx n$ scales sharing the frequency annulus $2^n$, where the absolute values destroy the separation carried by the Hilbert kernel. Two modifications repair it: (i) an odd kernel $\sigma$ whose Fourier transform is supported in a large annulus, obtained through a telescoping identity that costs only two endpoint terms per frequency annulus (Lemma \ref{annkernel}); (ii) a decomposition of $g$ into frequency bands at the \emph{curvature--modulation trade-off scale} $2^{j+m}$ with compactly supported convolution kernels, for which the heuristic trade-off \eqref{introtrade} between the curvature $t^2$ in the argument of $g$ and the quadratic modulation $e^{i\,l\,2^{j+m}t^2}$ becomes, on the bulk of the kernel, an \emph{exact} identity (Lemma \ref{alias}). The outcome is the \emph{refined model} \eqref{mainrmonhybsep}, in which the first two tiles of each triple are separated (Proposition \ref{quaddecwvsep}). For its summation (Section \ref{tritiles}) we group the tiles under common physical ancestors and common parent frequency bands, we compare each packet with a reference packet of common slope at a cost that is geometric in the scale separation, and we apply the classical tree, size and energy arguments of \cite{LT97}, \cite{LT99}, \cite{MTT02} inside each group; the group energies are then summed via a $TT^*$ argument.

\smallskip
\noindent\textsf{The remaining sections.} Section \ref{amezzo} lists the modifications for a general $a$ and treats the exceptional value $a=-\frac12$, for which the wedge $j\leq m<2j$ requires \emph{cubic} wave-packets, constructed through a mixture of the approaches \textsf{(I)} and \textsf{(II)} (the Appendix). Section \ref{proofmain1} assembles the proof of Theorem \ref{main1}, and Section \ref{Maxoutline} outlines the proof of Theorem \ref{main2}, in which positivity makes the wave-packet analysis unnecessary and the chart coordinate approach \textsf{(II)} takes over.

\medskip
\noindent\textbf{Notation.} We let $\N:=\{0,1,2,\ldots\}$. Throughout the paper $C_0\in\N$ denotes a large constant depending only on $a$, which serves both as the threshold of the singular regime $|j|\geq C_0$ and as the separation constant of the annular kernel $\sigma$. We write $A\lesssim B$ if $A\leq CB$ with $C>0$ depending only on the fixed parameters, and $A\approx B$ if $A\lesssim B\lesssim A$. Our Fourier convention is $\hat F(\zeta)=\int_\R F(u)e^{-i\zeta u}\,du$, and we ignore the harmless normalizing factors $2\pi$ produced by Fourier inversion. By $M$ we denote the Hardy--Littlewood maximal operator, and also---when no confusion is possible---a large positive integer that may change from line to line. For an interval $I$ and $D\geq1$ we set
\begin{equation}\label{avgdef}
\ci_I(x):=\Big(1+\frac{\dist(x,I)}{|I|}\Big)^{-1}\qquad\textrm{and}\qquad \Av_D(F)(I):=\frac{1}{|I|}\int_\R|F|\,\ci^D_I\,.
\end{equation}

\section{The initial decomposition of the form and the reduction to $\L^{S}_{+}$}\label{Reduction}

\subsection{The trilinear form and the normalization of the $b$ parameter}\label{norm}

Following \cite{GL22}, we decompose the trilinear form associated with $H^{2}_{a,b}$ and we isolate the only component requiring a new approach in the quadratic case: the stationary component $\L^{S}_{+}$. We start from
\begin{equation}\label{trilin}
\L(f,g,h):=\int_{\R}H^{2}_{a,b}(f,g)(x)\,\overline{h(x)}\,dx=\iint_{\R^2}\hat{f}(\xi)\,\hat{g}(\eta)\,\overline{\hat{h}(\xi+\eta)}\,m(\xi,\eta)\,d\xi \,d\eta\,,
\end{equation}
having as multiplier 
\begin{equation}\label{mult}
m(\xi,\eta):=\pv\!\int_\R e^{-i\xi t}e^{i\eta (at+bt^2)}\,\frac{dt}{t}\,.
\end{equation}

\begin{observation}[\textsf{Normalization of $b$}]\label{Unifb} For $\lambda\in\R\setminus\{0\}$ let $D_{\lambda}f(x):=f(\lambda x)$. The change of variable $t=\lambda s$ in \eqref{bht} gives
 $$D_{\lambda} H_{a,b}^{2}(f,g)=\sgn(\lambda)\,H_{a, \lambda b}^{2} (D_{\lambda} f, D_{\lambda} g)\,.$$
Using the above relation we deduce that since $\frac1p+\frac1q=\frac1r$, the $L^p\times L^q\to L^r$ norms of $H^2_{a,b_1}$ and $H^2_{a,b_2}$ coincide for all $b_1,b_2\neq0$; the same holds for $M^2_{a,b}$. Thus the bounds in Theorems \ref{main1} and \ref{main2} are uniform in $b$, and by Fatou's lemma any member of the class $\{H^2_{a,b}\}_b$ controls the classical bilinear Hilbert transform $H^2_{a,0}$, which justifies the \emph{hybrid} label. Consequently, from now on we set $b=1$.
\end{observation}

\subsection{The spatial and the phase decompositions}\label{Phdepdec}

We decompose the kernel as
\begin{equation}\label{1overt}
\frac{1}{t}=\sum_{j\in\Z}\rho_j(t)\,,\qquad \rho_j(t):=2^j\,\rho(2^j t)\,,\qquad t\in\R\setminus\{0\}\,,
\end{equation}
where $\rho\in C^\infty_0(\R)$ is \emph{odd} with $\supp\rho\subseteq\{\frac14<|t|<4\}$. Throughout, $\phi$ is a smooth non-negative even function with $\supp\phi\subseteq\{\frac14<|x|<4\}$ generating the partition of unity $\sum_{n\in\Z}\phi\big(\frac{x}{2^n}\big)=1$ on $\R\setminus\{0\}$. Accordingly, following \eqref{mult}, we decompose $m=\sum_{j}m_j$ with
\begin{equation}\label{rhoj}
m_j(\xi,\eta):=\int_\R e^{-i\frac{\xi-a\eta}{2^j}  t}\,e^{i\frac{\eta}{2^{2 j}}t^2}\,\rho(t)\,dt\,,
\end{equation}
and, denoting by $\L_j$ the form with multiplier $m_j$, we split
\begin{equation}\label{nsing}
\L=\L^{NSI}+\L^{SI}\,,\qquad \L^{NSI}:=\sum_{|j|<C_0}\L_j\,,\qquad \L^{SI}:=\sum_{|j|\geq C_0}\L_j\,.
\end{equation}
The behavior of $m_j$ is dictated by its phase
\begin{equation}\label{phasefunction}
\varphi_{j,\xi,\eta}(t):=-\frac{\xi-a\eta}{2^j}\,t + \frac{\eta}{2^{2j}}\,t^2\,,\qquad \varphi_{j,\xi,\eta}'(t)=-\frac{\xi-a\eta}{2^j}+\frac{2\,\eta}{2^{2j}}\,t\,,
\end{equation}
which invites us to compare the sizes of $\frac{\xi-a\eta}{2^j}$ and $\frac{\eta}{2^{2j}}$ on the dyadic scale:
\begin{equation}\label{decmjn}
m_j=\sum_{(m,n)\in \Z^2} m_{j,m,n}\,,\qquad m_{j,m,n}(\xi,\eta):=m_j(\xi,\eta)\,\phi\Big(\frac{\xi-a\eta}{2^{j+m}}\Big)\,\phi\Big(\frac{\eta}{2^{2j+n}}\Big)\,.
\end{equation}
With $\L_{j,m,n}$ the form with multiplier $m_{j,m,n}$ and with $\Delta:=\{(m,n)\in\Z^2\,:\,m,n\ge0\,,\ |m-n|\le C_1\}$---where $C_1\geq8$ is a fixed absolute constant and where, throughout the paper, $C_0\geq C_1+C_2$, with $C_2=C_2(a)$ specified in Section \ref{conventions}---we decompose
\begin{equation}\label{keydec}
\L^{SI}=\L^{LO}+\L^{NS}+\L^{S}\,,
\end{equation}
where, summing over $|j|\geq C_0$, we let
\begin{itemize}
\item the \emph{low oscillatory} component $\L^{LO}$ collects the pairs $m,n<0$, where the phase is $O(1)$ on $\supp\rho$;
\item the \emph{non-stationary} component $\L^{NS}$  collects the pairs $(m,n)\notin(\Z_-\times\Z_-)\cup\Delta$, where the phase has no critical point on $\supp\rho$ when $\max(m,n)$ is large (the bounded transition cases require no decay);
\item the \emph{stationary} component $\L^{S}$  collects the pairs $(m,n)\in\Delta$, where the phase may have a (non-degenerate) critical point $t_c=2^j\frac{\xi-a\eta}{2\eta}$ on the scale of $\supp\rho$.
\end{itemize}    

\subsection{The stationary component and its regimes}\label{Sstat}

\begin{figure}[H]
\centering
\begin{tikzpicture}[scale=0.585]
\fill[gray!15] (0,-1) rectangle (9.5,1);
\fill[blue!8] (1,1) -- (8,8) -- (0,8) -- (0,1) -- cycle;
\fill[orange!12] (1,1) -- (8,8) -- (9.5,8) -- (9.5,1) -- cycle;
\fill[orange!12] (1,-1) -- (8,-8) -- (9.5,-8) -- (9.5,-1) -- cycle;
\fill[green!10] (1,-1) -- (8,-8) -- (0,-8) -- (0,-1) -- cycle;
\fill[red!12,opacity=0.6] (1,1) -- (8,8) -- (9.5,8) -- (9.5,4.75) -- (2,1) -- cycle;
\draw[->] (0,0) -- (10,0) node[right] {$m$};
\draw[->] (0,-8.3) -- (0,8.6) node[above] {$j$};
\draw[thick] (1,1) -- (8,8) node[above right] {\small $j=m$};
\draw[thick] (1,-1) -- (8,-8) node[below right] {\small $j=-m$};
\draw[dashed] (0,1) -- (9.5,1);
\draw[dashed] (0,-1) -- (9.5,-1);
\draw[densely dashed,blue!70!black] (0,6.0) -- node[above,sloped] {\footnotesize $m+2j=n$} (4,4);
\draw[densely dashed,blue!70!black] (0,4.2) -- (2.8,2.8);
\draw[blue!70!black,fill=white] (4,4) circle (2.5pt);
\draw[blue!70!black,fill=white] (2.8,2.8) circle (2.5pt);
\draw[dotted,very thick,red!70!black] (2,1) -- (9.5,4.75) node[right] {\footnotesize $m=2j$};
\node[left] at (0,1) {\small $C_0$};
\node[left] at (0,-1) {\small $-C_0$};
\node at (1.3,7.55) {$\L^{S}_{H,+}$};
\node at (3.4,7.55) {\footnotesize hybrid};
\node at (7.9,2.2) {$\L^{S}_{TR,+}$};
\node at (6.8,-3.4) {$\L^{S}_{TR,-}$};
\node at (2.6,-5.0) {$\L^{S}_{NL}$};
\node at (2.6,-6.2) {\footnotesize nonlinear};
\node at (5.2,0) [fill=gray!15] {\footnotesize $|j|<C_0$: $\L^{NSI}$};
\node[right] at (10.3,7.6) {\footnotesize $|t|\approx 2^{-j}$ small:};
\node[right] at (10.3,6.8) {\footnotesize the linear term dominates};
\node[right] at (10.3,2.9) {\footnotesize shaded wedge $j\leq m< 2j$:};
\node[right] at (10.3,2.2) {\footnotesize cubic range for $a=-\frac12$};
\node[right] at (10.3,-5.2) {\footnotesize $|t|\approx 2^{-j}$ large:};
\node[right] at (10.3,-6) {\footnotesize the quadratic term dominates};
\end{tikzpicture}
\caption{\small The regimes of the stationary component in the $(m,j)$-plane. Only the components with $j\geq C_0$---the spatial dominant $\L^S_{H,+}$ and the frequency dominant $\L^S_{TR,+}$---are affected by the quadratic quasi-resonance. In the hybrid regime the pieces with the same $\eta-$frequency size $2^n$, $n=m+2j$, lie on the segments $\{m+2j=n,\ \frac n3<j\leq\frac n2\}$ (dashed), along which they are organized in Sections \ref{twomod}--\ref{tritiles}. For $a=-\frac12$ the single scale decay of Section \ref{TRplus} is used on the side $m\geq2j$ of the dotted line; the wedge $j\leq m<2j$ is the cubic transitional range treated in Section \ref{excsec} and the Appendix.}\label{fig:regimes}
\end{figure}
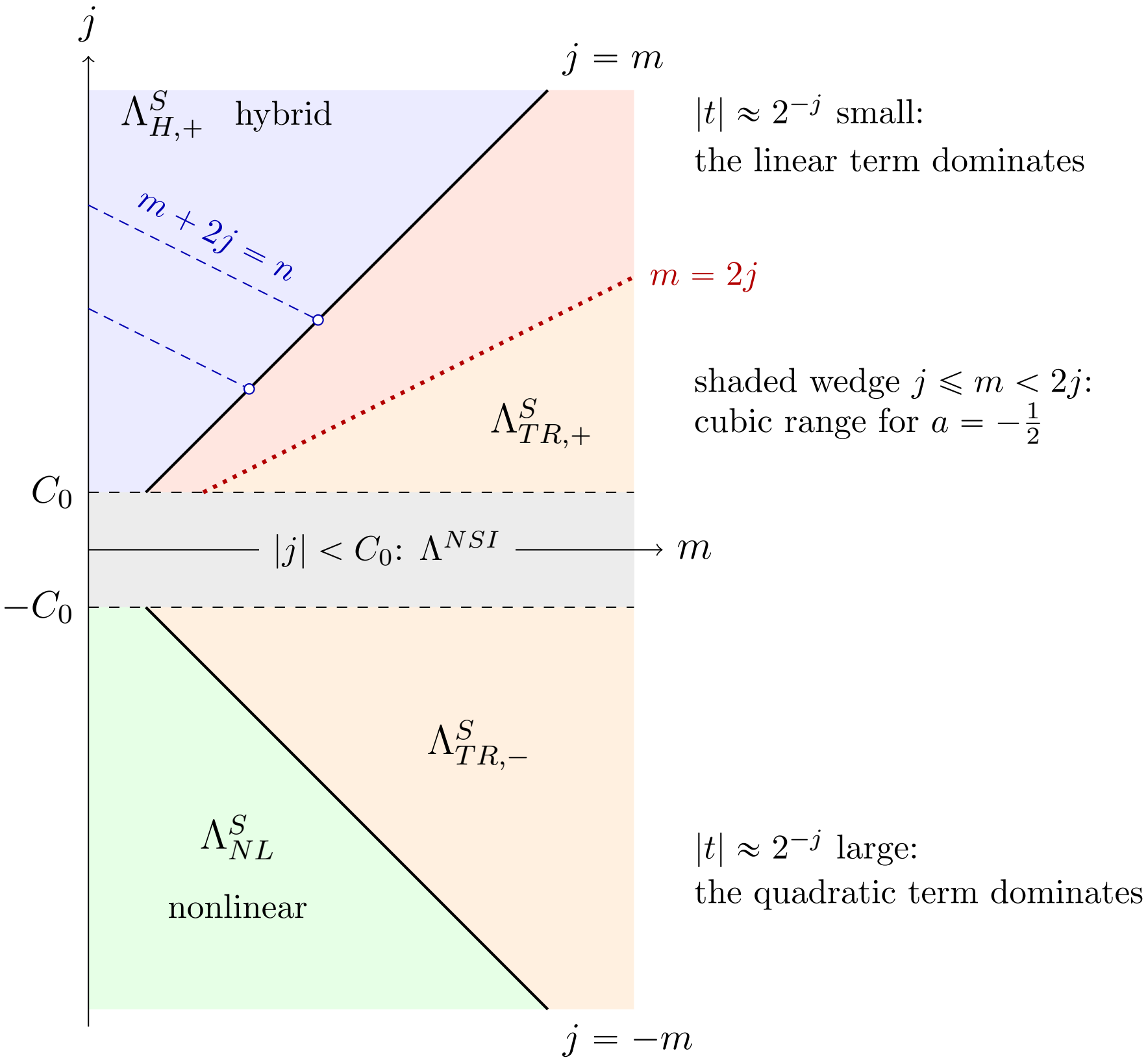

We now turn to the stationary component $\L^S$, which collects the pairs $(m,n)\in\Delta$. We organize these pairs according to their \emph{second} index---the one recording the frequency size $2^{2j+n}$ of the second input---which, from now on, we relabel as $m$: for $m\in\N$ we set
$$\L_{j,m}:=\sum_{|k|\leq C_1,\ m+k\geq0}\L_{j,m+k,m}\,,\qquad\textrm{so that}\qquad \L^S=\sum_{|j|\geq C_0}\ \sum_{m\in\N}\L_{j,m}\,.$$
Thus $\L_{j,m}$ is a sum of at most $2C_1+1$ forms of the same nature\footnote{In Section \ref{TRplus} these finitely many forms are estimated one at a time and only the central one is displayed; the change of the first cut-off only affects the numerical constants, while the regime---hence the decaying parameter $m-j$---is decided by the index $m$ of the second input. In Sections \ref{twomod}--\ref{tritiles} and in the Appendix $\L_{j,m}$ enters as a whole, through Lemma \ref{prodannlemma}.}; its central term $k=0$ is the form with multiplier
\begin{equation}\label{mjmgen}
m_{j,m}(\xi,\eta)=\left(\int_\R e^{-i\frac{\xi-a\eta}{2^j}  t}e^{i\frac{\eta}{2^{2 j}}t^2}\rho(t)\,dt\right)\,\phi\Big(\frac{\xi-a\eta}{2^{j+m}}\Big)\phi\Big(\frac{\eta}{2^{2j+m}}\Big)\,,
\end{equation}
and for the term of index $k$ the first cut-off is $\phi\big(\frac{\xi-a\eta}{2^{j+m+k}}\big)$. This yields three regimes (Figure \ref{fig:regimes}): 
\begin{itemize}
\item the \emph{hybrid} regime $j>m$, where the linear term dominates at the expense of a quadratic modulation---morally $g(x+at+t^2)\approx e^{i\eta t^2}g(x+at)$ with $|\eta t^2|\approx2^m$ for $t\in\supp \rho_j$;
\item the \emph{nonlinear} regime $j<-m$, where $|\eta t|\lesssim1$ and the form behaves like the bilinear Hilbert transform along the parabola; 
\item the \emph{transitional} regime $-m\leq j\leq m$.
\end{itemize}

\figneeds{430pt}{fig:regimes}

 We write
\begin{equation}\label{formdefcSDec}
\L^{S}=\L^{S}_{NL}+\L^{S}_{TR,-}+\L^{S}_{+}\,,\qquad \L^{S}_{NL}:=\sum_{m\in\N}\sum_{\substack{j\leq -C_0\\ j<-m}}\L_{j,m}\,,\qquad \L^{S}_{TR,-}:=\sum_{m\in\N}\sum_{-m\leq j\leq -C_0}\L_{j,m}\,,
\end{equation}
\begin{equation}\label{S+dec}
\L^{S}_{+}:=\sum_{m\in\N}\sum_{j\geq C_0} \L_{j,m}=\L^{S}_{TR,+}+\L^{S}_{H,+}\,,\qquad \L^{S}_{TR,+}:=\sum_{m\in\N}\sum_{C_0\leq j\leq m} \L_{j,m}\,,\qquad \L^{S}_{H,+}:=\sum_{m\in\N}\sum_{\substack{j>m\\ j\geq C_0}} \L_{j,m}\,.
\end{equation}
We call $\L^{S}_{TR,+}$ the \emph{frequency dominant} and $\L^{S}_{H,+}$ the \emph{spatial dominant} stationary component.

\subsection{Restricted type estimates, interpolation and negligible forms}\label{interpol}

All the components of $\L^S_+$ are treated through restricted type estimates in the sense of \cite[Section 3]{MTT02}. A tuple $\vec{\a}=(\a_1,\a_2,\a_3)$ with $\a_1+\a_2+\a_3=1$, $\a_i<1$, is admissible if at most one entry---the bad index $s$---is negative; a trilinear form $\L$ is of restricted type $\vec\a$ if for all measurable sets $E_1,E_2,E_3$ of finite positive measure there is a major subset $E'_s\subseteq E_s$, $|E'_s|\geq\frac12|E_s|$, with
\begin{equation}\label{rwtdef}
|\L(f_1,f_2,f_3)|\lesssim|E_1|^{\a_1}\,|E_2|^{\a_2}\,|E_3|^{\a_3}\qquad\textrm{whenever}\quad |f_i|\leq\mathbf{1}_{E_i}\ (i\neq s)\,,\quad |f_s|\leq\mathbf{1}_{E_s'}\,.
\end{equation}
All our major subsets are of the form
\begin{equation}\label{majorsubset}
E_s':=E_s\setminus\O\,,\qquad \O:=\bigcup_{i\neq s}\Big\{M\mathbf{1}_{E_i}>C\,\frac{|E_i|}{|E_s|}\Big\}\,,
\end{equation}
with $M$ the Hardy--Littlewood maximal operator and $C$ large, so that $|\O|\leq\frac12|E_s|$. We stress that \eqref{majorsubset} depends only on the sets $E_1,E_2,E_3$ and on $s$; thus restricted type estimates with the major subset \eqref{majorsubset} may be \emph{added}. For $s\in\{1,2,3\}$ let
\begin{equation}\label{Rs}
\mathcal{R}_s:=\Big\{\vec{\a}\,:\,\a_1+\a_2+\a_3=1\,,\ \ -\tfrac12<\a_s<0\,,\ \ \tfrac12<\a_i<1\ \ (i\neq s)\Big\}\,,
\end{equation}
\textit{i.e.} $\a_i=\frac{1+\theta_i}{2}$ ($i\neq s$), $\a_s=-\frac{1-\theta_s}{2}$ with $\theta_1,\theta_2,\theta_3\in(0,1)$, $\sum_i\theta_i=1$. These are the regions in which the restricted type estimates for forms with symbols singular along a line are proved in \cite{MTT02}, and the interpolation argument in \cite[Section 3]{MTT02} gives:

\begin{lemma}[\textsf{Interpolation}]\label{interpolemma} Let $\L(f,g,h)=\int_\R T(f,g)\,\overline{h}$ and assume that, for every $s\in\{1,2,3\}$, $\L$ is of restricted type $\vec{\a}$ for all $\vec{\a}\in\mathcal{R}_s$, with major subsets \eqref{majorsubset} and constants a priori finite and uniform on compact subsets of $\mathcal{R}_s$. Then, for all bounded functions $f,g,h$ with supports of finite measure, $|\L(f,g,h)|\lesssim\|f\|_{L^p}\|g\|_{L^q}\|h\|_{L^{r'}}$ whenever $\frac1p+\frac1q+\frac1{r'}=1$, $1<p,q\leq\infty$, $1\leq r<\infty$, and $\|T(f,g)\|_{L^r}\lesssim\|f\|_{L^p}\|g\|_{L^q}$ whenever $\frac1p+\frac1q=\frac1r$, $1<p,q\leq\infty$, $\frac23<r<1$.
\end{lemma}

Indeed, the convex hull of $\mathcal{R}_1\cup\mathcal{R}_2\cup\mathcal{R}_3$ contains the interior of the hexagon $\{\sum_i\a_i=1,\ -\frac12<\a_i<1\}$, and the multilinear interpolation of \cite[Section 3]{MTT02} gives the first statement for the tuples $(\frac1p,\frac1q,\frac{1}{r'})$ with nonnegative entries (a bounded input being kept fixed in the interpolation) and the second statement for the tuples with negative third entry. The passage to general inputs---immediate by density when the exponents are finite, but not for a bounded input---is performed in Section \ref{proofmain1}.

Error terms with a very rapid decay in the relevant parameters are handled by the following elementary observation:

\begin{lemma}[\textsf{Negligible forms}]\label{negl} Let $n\in\Z$, $\ep>0$ and let $\mu\in C^{\infty}(\R^2)$ be supported in $\{|\xi|,|\eta|\leq 2^{n}\}$, with $|\partial^{\beta}\mu|\leq\ep\,2^{-n|\beta|}$ for all multi-indices $|\beta|\leq 10$. Then the form
$$\L_\mu(f_1,f_2,f_3):=\iint_{\R^2}\hat f_1(\xi)\,\hat f_2(\eta)\,\overline{\hat f_3(\xi+\eta)}\,\mu(\xi,\eta)\,d\xi\,d\eta$$
obeys, for each $s\in\{1,2,3\}$,
\begin{equation}\label{neglbd}
|\L_\mu(f_1,f_2,f_3)|\lesssim\ep\int_\R|f_s|\,\prod_{i\neq s}Mf_i\,.
\end{equation}
Consequently, if $\sum_\nu\ep_\nu<\infty$, then $\sum_{\nu}\L_{\mu_\nu}$ is of restricted type $\vec\a$ for every $\vec\a\in\mathcal{R}_s$, $s\in\{1,2,3\}$, with the major subset \eqref{majorsubset} and with the constant $\lesssim\sum_\nu\ep_\nu$.
\end{lemma}

\begin{proof} The kernel of $\L_\mu$ is $O\big(\ep\,2^{2n}(1+2^n|u|+2^n|v|)^{-10}\big)$, which gives \eqref{neglbd}. If $f_1,f_2,f_3$ are as in \eqref{rwtdef}--\eqref{majorsubset}, then \eqref{neglbd} and the definition of $\O$ give the bound $\ep\,|E_s|^{-1}\prod_{i\neq s}|E_i|$, while H\"older's inequality and the maximal theorem give the bound $\ep\prod_{i\neq s}|E_i|^{\b_i}$ for all $\b_i\in(0,1)$ with $\sum_{i\neq s}\b_i=1$; the geometric mean of these two bounds with the weights $-\a_s$ and $1+\a_s$, for $\b_i:=\frac{\a_i+\a_s}{1+\a_s}$, is precisely $\ep\prod_i|E_i|^{\a_i}$.
\end{proof}

\subsection{The components treated in \cite{GL22}}\label{inherited}

\begin{proposition}\label{inheritedbounds} Let $a\in\R\setminus\{0,-1\}$ and $b=1$. Each of the forms $\L^{\star}$ with $\star\in\{NSI,\,LO,\,NS\}$, as well as $\L^S_{NL}$ and $\L^S_{TR,-}$, obeys $|\L^{\star}(f,g,h)|\lesssim_{a,p,q}\|f\|_{L^p}\,\|g\|_{L^q}\,\|h\|_{L^{r'}}$ whenever $\frac{1}{p}+\frac{1}{q}+\frac{1}{r'}=1$, $1<p,\,q\leq\infty$ and $1\leq r<\infty$, while for $\frac{2}{3}<r<1$ the associated bilinear operator maps $L^p\times L^q$ into $L^r$ when $\frac1p+\frac1q=\frac1r$. For the two negative stationary components taken separately we require $p,q<\infty$.\footnote{If one input is bounded, we estimate the entire sum $\sum_{-L\leq j\leq-C_0}\L_j$ instead. All these bounds are uniform with respect to the truncation of these forms to an arbitrary interval of spatial scales $j$.}
\end{proposition}

\begin{proof}[Sketch of the proof] These components are treated in \cite{GL22} for $\a\in(0,\infty)\setminus\{1,2\}$, and the condition $\a\neq2$ plays no role there: $\L^{NSI}$ consists of finitely many scales, each bounded by \cite[Theorem 7.1]{GL22}; $\L^{LO}$ reduces, by a Taylor expansion of the oscillatory factor, to symbols of (scale-truncated) bilinear Hilbert transform and paraproduct type \cite[Section 6]{GL22}; $\L^{NS}$ is treated by integration by parts \cite[Section 5]{GL22}; and for the stationary components with negative spatial parameter one interpolates between an $m$-decaying $L^2\times L^2\times L^\infty$ bound obtained via the LGC methodology \cite[Section 4.2.3]{GL22} and restricted type estimates with at most a polynomial loss in $m$ \cite[Sections 4.3.2--4.3.3]{GL22}. In the $m$-decaying bound the condition $\a\neq2$ enters only for the scales $j\geq C_0$ \cite[(4.63) and Section 9.2]{GL22}; for $j\leq-C_0$ the corresponding key estimate is \cite[(4.112)]{GL22}, whose proof is omitted therein and which we verify, for $\a=2$, in Observation \ref{keyest} below. When one input is bounded one retains the whole negative spatial sum, with kernel $K_L:=\sum_{-L\leq j\leq-C_0}\rho_j$. The change of variable $s=t+\frac a2$ turns the two arguments into $x-s+\frac a2$ and $x+s^2-\frac{a^2}{4}$ and the kernel into $K_L(s-\frac a2)$, which may be replaced by $K_L(s)$ at the price of a kernel of $L^1$ norm at most $\frac{|a|}{2}\|\rho'\|_{L^1}\sum_{j\leq-C_0}2^j$, harmless by Minkowski's and H\"older's inequalities. What is left is a truncation of the bilinear Hilbert transform $H_{\mathcal{P}_{[0]}}$ along the pure parabola (see \eqref{HPc}), with translated inputs. Since $s\,K_L(s)=\omega(2^{-L}s)-\omega(2^{1-C_0}s)$, where $\omega(u):=\sum_{j\geq0}u\,\rho_j(u)$, extended by $\omega(0):=1$, belongs to $C_0^\infty(\R)$, Fourier inversion writes this truncation as an average over $\lambda\in\R$, against a measure of total mass $\lesssim\|\hat\omega\|_{L^1}$, of the operators $(F,G)\mapsto e^{i\lambda\cdot}H_{\mathcal{P}_{[0]}}(e^{-i\lambda\cdot}F,G)$; thus it inherits, uniformly in $L$, the bounds $L^p\times L^q\to L^r$, $\frac1p+\frac1q=\frac1r$, $1<p<\infty$, $1<q\leq\infty$, $1\leq r<\infty$, of \cite[Main Theorem]{Lie18}. This covers a bounded second input. For a bounded first input, the change of variables $(x,t)\mapsto(x-t,-t)$ in the form interchanges $f$ and $\overline{h}$ and replaces $a$ by $-1-a\in\R\setminus\{0,-1\}$: the required $L^\infty\times L^q\to L^q$ bound is dual to the $L^{q'}\times L^q\to L^1$ bound just obtained.
\end{proof}

\begin{observation}[\textsf{The key estimate \cite[(4.112)]{GL22} for $\a=2$}]\label{keyest} We use the notation of \cite[Section 4.2.3]{GL22} in the normalized case $a=1$ (the general case is similar): $m\in\N$, $j\leq-C_0$, $R$ is an interval of integers of length $2^{\frac m2}$, $u(\cdot):R\to J$ is an arbitrary function into an interval $J$ of length $2^{\frac m2}$ located at $u\approx2^{\frac m2-j}$, and $v$ ranges through $M=[2^{\frac m2},2^{\frac m2+1}]\cap\Z$. For $\a=2$ the sets in \cite[(4.110)]{GL22} are
$$J_{v,\kappa}=\big\{r\in R\,:\,|r+\Theta(u(r),v)-\kappa|\leq10\big\}\,,\qquad \Theta(u,v):=2^{2j+\frac m2}\Big[c_1\,\frac{u-2v}{v}+c_2\,\frac{(u-2v)^2}{v^2}\Big]\,,$$
with $c_1,c_2\neq0$ absolute constants, and the correlation set $\mathcal{C}$ consists of those $v\in M$ for which $\#J_{v,\kappa(v)}\gtrsim2^{(\frac12-\epsilon)m}$ for some $\kappa(v)$. The claim is that $\#\mathcal{C}\lesssim2^{4\epsilon m}$. Indeed, since $\frac{u-2v}{v}\approx2^{-j}\geq2^{C_0}$ on $J\times M$, we have $|\partial_u\Theta|\approx2^{j}$ and $|\partial_u\partial_v\Theta|\approx2^{j-\frac m2}$, both derivatives having a constant sign. If $v_1,v_2\in\mathcal{C}$ and $r_1,r_2\in J_{v_1,\kappa(v_1)}\cap J_{v_2,\kappa(v_2)}$, then subtracting the four relations $r_i+\Theta(u(r_i),v_k)=\kappa(v_k)+O(1)$ gives $|u(r_1)-u(r_2)|\,|v_1-v_2|\lesssim2^{\frac m2-j}$ and $|r_1-r_2|\lesssim1+2^j|u(r_1)-u(r_2)|$, hence $|r_1-r_2|\,|v_1-v_2|\lesssim2^{\frac m2}$ whenever $|r_1-r_2|\gg1$. On the other hand, by Cauchy--Schwarz there are $\gtrsim(\#\mathcal{C})^2\,2^{-2\epsilon m}$ pairs $(v_1,v_2)$ for which the above intersection has $\gtrsim2^{(\frac12-2\epsilon)m}$ elements; for such a pair $|v_1-v_2|\lesssim2^{2\epsilon m}$, so that the number of these pairs is $\lesssim\#\mathcal{C}\cdot2^{2\epsilon m}$, and the claim follows. 
\end{observation}

Thus, the only component requiring a new approach in the quadratic case is $\L^S_+$.

\subsection{Two conventions for the pieces of $\L^S_+$}\label{conventions}

In the frequency dominant regime we work with the multiplier form \eqref{mjmgen}, in which the difference $\xi-a\eta$ of the input frequencies is localized at the scale $2^{j+m}$. In the spatial dominant regime it is convenient to work instead with the \emph{product-annular} forms
\begin{equation}\label{prodann}
\L^{ann}_{j,n}(f,g,h):=\iint_{\R^2} f_{n}(x-t)\,g_{n}(x+at+t^2)\,\overline{h_{n}(x)}\,\rho_j(t)\,dt\,dx\,,\qquad j\geq C_0\,,\ n\geq 2j\,,
\end{equation}
in which no difference cut-off is present, and where
\begin{equation}\label{annproj}
\hat g_n(\eta):=\phi\Big(\frac{\eta}{2^n}\Big)\,\hat g(\eta)\,,\qquad \hat f_n(\xi):=\chi^{(1)}\Big(\frac{\xi}{2^n}\Big)\,\hat f(\xi)\,,\qquad \hat h_n(\zeta):=\chi^{(3)}\Big(\frac{\zeta}{2^n}\Big)\,\hat h(\zeta)\,,
\end{equation}
with $\chi^{(1)},\chi^{(3)}\in C_0^\infty(\R\setminus\{0\})$ even, $\chi^{(1)}=1$ on $\{\frac{|a|}{8}\leq|\xi|\leq8|a|\}$ and $\chi^{(3)}=1$ on $\{\frac{|1+a|}{8}\leq|\zeta|\leq8|1+a|\}$. Thus $g=\sum_ng_n$ for $g\in L^2$ and, by Plancherel,
\begin{equation}\label{annplanch}
\sum_{n}\|f_n\|_2^2\lesssim_a\|f\|_2^2\,,\qquad\sum_{n}\|g_n\|_2^2\lesssim\|g\|_2^2\,,\qquad\sum_{n}\|h_n\|_2^2\lesssim_a\|h\|_2^2\,.
\end{equation}
Let $C_2=C_2(a)\in\N$ be such that $2^{4-C_2}\leq\frac{1}{100}\min\{|a|,|1+a|\}$; recall that $C_0\geq C_1+C_2$.

\begin{lemma}[\textsf{The two conventions}]\label{prodannlemma} Let $j\geq C_0$ and $n\geq2j$. Then
\begin{equation}\label{prodannid}
\L^{ann}_{j,n}=\sum_{m\,:\,(m,n-2j)\in\Delta}\L_{j,m,n-2j}\ +\sum_{\substack{m\leq n-j-C_2\\ (m,n-2j)\notin\Delta}}\L_{j,m,n-2j}\ +\ \mathcal{R}_{j,n}\,,
\end{equation}
where the first sum is precisely the form $\L_{j,n-2j}$ of Section \ref{Sstat}, and where $\mathcal{R}_{j,n}$ is a form as in Lemma \ref{negl}, at the frequency scale $2^{n+C}$ and with $\ep\lesssim_M2^{-M(n-j)}$.
\end{lemma}

\begin{proof} By \eqref{decmjn}, the multiplier of $\L^{ann}_{j,n}$ is $\sum_{m\in\Z}m_{j,m,n-2j}(\xi,\eta)\,\chi^{(1)}\big(\frac{\xi}{2^n}\big)\,\chi^{(3)}\big(\frac{\xi+\eta}{2^n}\big)$. If $m\leq n-j-C_2$ then on the support of $m_{j,m,n-2j}$ one has $|\eta|\in[2^{n-2},2^{n+2}]$ and $|\xi-a\eta|\leq2^{j+m+2}\leq2^{n-C_2+2}$, so that, by the choice of $C_2$, the two cut-offs $\chi^{(1)}$, $\chi^{(3)}$ are identically one there. This gives the first two sums in \eqref{prodannid}, since $m\leq n-2j+C_1\leq n-j-C_2$ whenever $(m,n-2j)\in\Delta$. If $m>n-j-C_2$, the support of $\chi^{(1)}$ forces $|\xi-a\eta|\lesssim2^n$, hence only $O(1)$ values of $m$ contribute, all with $|m-(n-j)|\lesssim1$. For these, the first term of $\varphi'_{j,\xi,\eta}$ in \eqref{phasefunction} has size $\approx2^{m}\approx2^{n-j}$ and dominates the second one, of size $\lesssim2^{n-2j}$, while a derivative of the multiplier in $\xi$ or $\eta$, normalized at the scale $2^n$, costs at most a factor $2^{n-j}$. Repeated integrations by parts in $t$ give the claim on $\mathcal{R}_{j,n}$.
\end{proof}

We shall use Lemma \ref{prodannlemma} as follows: let $\mathfrak{J}$ be any set of pairs $(j,n)$ with $j\geq C_0$, $n\geq2j$, and sum \eqref{prodannid} over $(j,n)\in\mathfrak{J}$. We claim that the last two terms are harmless, so that only the stationary pieces matter. Indeed, we have:

\smallskip
\noindent\textsf{The remainders $\mathcal{R}_{j,n}$.} These are negligible: they are summed by Lemma \ref{negl}, since 
$$\sum_{n}\sum_{C_0\le j\le n/2}2^{-M(n-j)}<\infty\,.$$

\smallskip
\noindent\textsf{The non-stationary pieces.} The heuristic is that each such piece is a \emph{single scale} piece of the classical bilinear Hilbert transform, with a small constant, and that these pieces have \emph{one spatial scale per frequency annulus}. Indeed, set $q:=n-2j\geq0$ and index the pieces by $p\geq0$, where $p=0$ stands for the sum over the relevant indices $m\leq0$ (a single smooth cut-off localizing to $|\xi-a\eta|\lesssim2^j$) and $p=m$ for the piece with $m\geq1$. In the normalized variables $U:=\frac{\xi-a\eta}{2^{j+p}}$, $V:=\frac{\eta}{2^n}$ the phase of the multiplier is
$$-2^p\,U\,t+2^q\,V\,t^2\,,$$
and, since we are away from the stationary pairs, when $\max(p,q)$ is large its two terms have different sizes: the phase has no critical points and its derivative is $\gtrsim2^{\max(p,q)}$. Integrating by parts, the multiplier is, together with its derivatives, a smooth function of $(U,V)$ of size $O_M(2^{-M\max(p,q)})$; moreover, by the proof of Lemma \ref{prodannlemma}, the three inputs may be replaced by their annular pieces \eqref{annproj}. Hence the corresponding form is dominated by $2^{-M\max(p,q)}$ times an average, with a rapidly decaying weight in $w\in\R$, of positive forms of the type \eqref{onescaleform}, living at the spatial scale $2^{-j-p}\geq2^{-n}$ and with the three inputs evaluated along the line $(x-t,\,x+at+2^{-n}w,\,x)$ (the translation by $2^{-n}w$ costs a power of $1+|w|$, and for linear arguments no restriction on $|t|$ is needed). Now, for fixed $(p,q)$ there is exactly one $j$ for each annulus $n=2j+q$; thus Lemma \ref{onescalesum} applies uniformly in $(p,q)$, and the factor $2^{-M\max(p,q)}$ allows us to sum over $p$ and $q$ (for the finitely many pairs with $\max(p,q)\lesssim1$ no gain is needed).

\smallskip
Consequently, bounding the sum over $(j,n)\in\mathfrak{J}$ of the stationary forms $\L_{j,n-2j}$ is equivalent to bounding $\sum_{(j,n)\in\mathfrak{J}}\L^{ann}_{j,n}$. This applies to $\mathfrak{J}=\{j>n-2j\}$, which gives $\L^S_{H,+}$, and---for $a=-\frac12$---to the wedge $\mathfrak{J}=\{j\leq n-2j<2j\}$ treated in Section \ref{excsec}.

In view of Proposition \ref{inheritedbounds} and Lemma \ref{interpolemma}, Theorem \ref{main1} is thus reduced to the corresponding restricted type estimates for $\L^S_{TR,+}$ (Theorem \ref{TRthm}) and for $\L^S_{H,+}$ (Theorem \ref{main1hybr}) with the global argument being assembled in Section \ref{proofmain1}.

\section{Treatment of $\L^{S}_{TR,+}$}\label{TRplus}

The main result of this section is the following

\begin{theorem}\label{TRthm} The form $\L^{S}_{TR,+}$ defined in \eqref{S+dec} obeys the bound
\begin{equation}\label{mainrmontr}
\left|\L^{S}_{TR,+}(f,g,h)\right|\lesssim_{p,q} \|f\|_{L^p}\,\|g\|_{L^q}\,\|h\|_{L^{r'}}
\end{equation}
whenever $\frac{1}{p}+\frac{1}{q}+\frac{1}{r'}=1$, $1< p,\,q\leq \infty$ and $1\leq r<\infty$, while for $\frac{2}{3}<r<1$ the associated bilinear operator maps $L^p\times L^q$ boundedly into $L^r$ whenever $\frac1p+\frac1q=\frac1r$. All these bounds hold uniformly for the finite truncations of the sum in \eqref{S+dec}.
\end{theorem}

In this section we take $a=1$; the changes for a general $a\neq-\frac12$ are listed in Section \ref{generala}, and the exceptional value $a=-\frac12$ is discussed in Sections \ref{cubicdecay} and \ref{amezzo}. Recall from Section \ref{Sstat} that the finitely many terms of each $\L_{j,m}$ are estimated separately, and that we display the central one. The main ingredient is a single scale estimate with the gain $2^{-\ep(m-j)}$, propagated to the whole form by grouping the pieces according to the value of $m-j$.

\subsection{The single scale decaying estimate}\label{singlescale}

\begin{theorem}\label{ctrlLsmall} There exists an absolute constant $j_0\in\N$ such that for every $m\in\N$ and $j_0\leq j\leq m$ one has
\begin{equation}\label{dec}
\left|\L_{j,m}(f,g,h)\right|\lesssim 2^{-\frac{m-j}{6}}\,\|f\|_2\,\|g\|_2\,\|h\|_{\infty}\,.
\end{equation}
\end{theorem}

Throughout this section we assume, as we may, that $C_0\geq j_0$.

\begin{proof} Ignoring the harmless normalizing factors $2\pi$ produced by Fourier inversion, we have
\begin{equation}\label{multformst}
\L_{j,m}(f,g,h)=\int_\R\int_\R \hat{f}(\xi)\,\hat{g}(\eta)\,\overline{\hat{h}(\xi+\eta)}\,m_{j,m}(\xi,\eta)\,d\xi \,d\eta\,,
\end{equation}
with
\begin{equation}\label{mjmnst}
	m_{j,m}(\xi,\eta):=\left(\int_\R e^{-i\frac{\xi-\eta}{2^j}  t}e^{i\frac{\eta}{2^{2 j}}t^2}\rho(t)dt\right)\,\phi\Big(\frac{\xi-\eta}{2^{j+m}}\Big)\phi\Big(\frac{\eta}{2^{2j+m}}\Big)\,.
\end{equation}
Completing the square in the phase and applying Fourier inversion to $\rho$ one reduces \eqref{mjmnst} to its principal term, with no error term:
\begin{equation}\label{mprinc}
	m_{j,m}(\xi,\eta)= \frac{1}{2^{\frac{m}{2}}}\, e^{-i\frac{(\xi-\eta)^2}{4\eta}}\,a_m\Big(\frac{\xi-\eta}{2^{j+m}},\,\frac{\eta}{2^{2j+m}}\Big)\,.
\end{equation}
Indeed, with $s:=\frac{\xi-\eta}{2^{j+m}}$ and $d:=\frac{\eta}{2^{2j+m}}$ the phase in \eqref{mjmnst} equals $2^m d\,\big(t-\frac{s}{2d}\big)^2-\frac{(\xi-\eta)^2}{4\eta}$, and hence
$$a_m(s,d)=\phi(s)\,\phi(d)\;C_d\int_\R\hat{\rho}(u)\,e^{i\frac{u s}{2d}}\,e^{-i\frac{u^2}{2^{m+2}d}}\,du\,,$$
with $C_d$ the Fresnel factor; on each of the two half-lines $\{d>0\}$ and $\{d<0\}$---which we treat separately---$a_m$ is a smooth function supported in $\{\frac14<|s|,|d|<4\}$, with derivatives bounded uniformly in $m$. Consequently, by H\"older's inequality,
\begin{equation}\label{l2}
\left|\L_{j,m}(f,g,h)\right|\leq\|h\|_\infty\,\big\|B_{j,m}(f,g)\big\|_{L^1}\,,\qquad B_{j,m}(f,g)(x):=\iint_{\R^2}\hat{f}(\xi)\,\hat{g}(\eta)\,m_{j,m}(\xi,\eta)\,e^{ix(\xi+\eta)}\,d\xi\,d\eta\,.
\end{equation}

\noindent\textsf{The $L^2$ estimate.} By Plancherel, $\|B_{j,m}(f,g)\|_2^2$ is a quadrilinear integral over the hyperplane $\{\xi+\eta=\xi'+\eta'\}$, involving the multiplier \eqref{mprinc} evaluated at $(\xi,\eta)$ and at $(\xi',\eta')$. Changing variables $\tau:=\xi-\xi'=\eta'-\eta$, rescaling $\xi,\eta,\tau$ by $2^{m+j}$ and inserting a smooth partition of unity $1=\sum_{l\in\Z}\phi_0(\eta-l)$ in the rescaled $\eta$ variable, with $\phi_0$ supported in $[-1,1]$, we obtain
\begin{equation} \label{bjm2}
\Big\|B_{j,m}(f,g) \Big\|_2^2= 2^{3m+3j}\, 2^{-m}\sum_{l\sim 2^j}\int_{\R} \left(\iint_{\R^2} F_{\tau,l}(\xi)\,G_{-\tau,l}(\eta)\, e^{i 2^{m+j}\,\psi_{\tau,l}(\xi, \eta)}\,A_{\tau,l}(\xi,\eta)\,d\xi\, d\eta\right) d\tau\,,
\end{equation}
where  $F_{\tau,l}(\xi):=\hat{f}\big(2^{m+j}(l+\xi)\big)\,\overline{\hat{f}\big(2^{m+j}(l+\xi-\tau)\big)}$, $G_{-\tau,l}(\eta):=\hat{g}\big(2^{m+j}(l+\eta)\big)\,\overline{\hat{g}\big(2^{m+j}(l+\eta+\tau)\big)}$,
$$ \psi_{\tau,l}(\xi, \eta):=\frac{(\xi-\eta-2\tau)^2}{4(l+\eta+\tau)}-\frac{(\xi-\eta)^2}{4(l+\eta)}\,,$$
the amplitude $A_{\tau,l}$ is smooth, with bounded derivatives, and supported in $\{|\eta|\leq 1,\:|\xi-\eta|\leq 4,\:|\tau|\leq 4\}$, and where $l\sim 2^j$ stands for $\frac{2^j}{4}-2\leq|l|\leq 4\cdot 2^j+2$. By this support condition we restrict $F_{\tau,l}$ to $|\xi|\leq5$, $G_{-\tau,l}$ to $|\eta|\leq1$, and both to $|\tau|\leq4$ without changing \eqref{bjm2}.

Next, a simple computation gives that on the support of the inner integral one has
\begin{equation} \label{l2bd}
\frac{\partial^2 \psi_{\tau,l}}{\partial \xi\,\partial \eta}(\xi,\eta)=\int_0^\tau\frac{(l+\eta+\sigma)+2(l+\xi-\sigma)}{2\,(l+\eta+\sigma)^3}\,d\sigma=\frac{3\,\tau}{2\,(l+\eta)^2}\,\big(1+O(2^{-j})\big)\,,
\end{equation}
while all the partial derivatives of $\psi_{\tau,l}$ of order at least two are $O\big(\frac{|\tau|}{l^2}\big)$. Hence, for $j\geq j_0$ with $j_0$ a suitable absolute constant, the phase $2^{m+j}\psi_{\tau,l}$ has a mixed derivative of size $\approx2^{m-j}|\tau|$, and H\"ormander's $L^2$ principle for oscillatory integral operators with non-degenerate mixed Hessian bounds the inner double integral in \eqref{bjm2} by $(1+2^{m-j}|\tau|)^{-\frac12}\,\|F_{\tau,l}\|_{L^2_\xi}\,\|G_{-\tau,l}\|_{L^2_\eta}$; trivially, it is also bounded by $\|F_{\tau,l}\|_{L^1_\xi}\,\|G_{-\tau,l}\|_{L^1_\eta}$. Splitting the $\tau$-integration according to $|\tau|\leq u$ or $|\tau|>u$, with $u:=2^{\frac{j-m}{3}}$, applying Cauchy--Schwarz in $\tau$ for the second part, and appealing to the bounded overlap of the intervals $l+[-10,10]$ and to Plancherel, we deduce
\begin{equation}\label{bjm1}
\big\|B_{j,m}(f,g)\big\|_2^2\lesssim2^{j}\,\Big\{u+\big(2^{m-j}u\big)^{-\frac12}\Big\}\,\|f\|_2^2\,\|g\|_2^2\lesssim2^{j}\,2^{\frac{j-m}{3}}\,\|f\|_2^2\,\|g\|_2^2\qquad(j\geq j_0)\,.
\end{equation}

\noindent\textsf{From $L^2$ to $L^1$.} The output $B_{j,m}(f,g)$ is localized at the spatial scale $2^{-j}$: from \eqref{mjmnst} and Fourier inversion,
\begin{equation}\label{bjmphys}
\begin{split}
B_{j,m}(f,g)(x)=\iiint_{\R^3} &f(x-v)\,g(x+v+t^2-w)\,\rho_j(t)\\
&\times 2^{j+m}\check{\phi}\big(2^{j+m}(v-t)\big)\,2^{2j+m}\check{\phi}\big(2^{2j+m}w\big)\,dt\,dv\,dw\,.
\end{split}
\end{equation}
Split $\R$ into intervals $I,J,K$ of length $2^{-j}$ and set $f_J:=f\,\chi_J$, $g_K:=g\,\chi_K$. If $J$ and $K$ lie within distance $R\,2^{-j}$ of $I$, with $R$ a fixed large constant, then Cauchy--Schwarz on $I$ and \eqref{bjm1} give $\|\chi_I\,B_{j,m}(f_J,g_K)\|_{L^1}\lesssim2^{-\frac{m-j}{6}}\,\|f_J\|_2\,\|g_K\|_2$. Otherwise, in \eqref{bjmphys} one has $|v-t|+|w|\gtrsim\dist(I,J)+\dist(I,K)$, and the Schwartz decay of $\check{\phi}$ gives the same bound with the additional factor $2^{-Nm}\big(1+2^j\dist(I,J)+2^j\dist(I,K)\big)^{-N}$. Summing over $I,J,K$ by means of Cauchy--Schwarz we obtain $\|B_{j,m}(f,g)\|_{L^1}\lesssim2^{-\frac{m-j}{6}}\,\|f\|_2\,\|g\|_2$, and \eqref{dec} follows from \eqref{l2}.
\end{proof}

\subsection{The exceptional slope $a=-\frac12$: a cubic single scale estimate}\label{cubicdecay}

For a general $a$ the corresponding phase is, in the unrescaled variables, $\psi_\tau(\xi,\eta):=\frac{(\xi-a\eta-(1+a)\tau)^2}{4(\eta+\tau)}-\frac{(\xi-a\eta)^2}{4\eta}$, with $\xi=a\eta+O(2^{m+j})$ and $|\tau|\lesssim_a 2^{m+j}$, and the computation \eqref{l2bd} gives
\begin{equation}\label{l2bdgen}
\frac{\partial^2 \psi_{\tau}}{\partial \xi\,\partial \eta}(\xi,\eta)=\frac{\xi}{2\eta^2}-\frac{\xi-\tau}{2(\eta+\tau)^2}=\frac{\tau\,(\eta+2\xi)}{2\,\eta^3}+O\Big(\frac{\tau^2}{\eta^3}\Big)=\frac{\tau}{2\eta^2}\,\big(2a+1+O_a(2^{-j})\big)\,.
\end{equation}
Thus Theorem \ref{ctrlLsmall} holds verbatim for $a\neq-\frac12$, with $j_0=j_0(a)$. For $a=-\frac12$ the leading term vanishes: this is a \emph{cubic} analogue of the quadratic quasi-resonance, and what survives is a decay in $m-2j$:

\begin{proposition}\label{cubicprop} Let $a=-\frac12$, $j\geq C_0$ and $m\geq 2j$. Then
\begin{equation}\label{aexdec}
|\L_{j,m}(f,g,h)|\lesssim 2^{-\frac{m-2j}{10}}\,\|f\|_2\,\|g\|_2\,\|h\|_\infty\,.
\end{equation}
\end{proposition}

\begin{proof} We follow the proof of Theorem \ref{ctrlLsmall} up to \eqref{bjm2}; then, for fixed $l$ and $\tau$, instead of H\"ormander's principle we estimate the kernel $\mathcal{K}_\tau(\xi,\xi')$ of $T_\tau T_\tau^*$, with $T_\tau$ the operator whose kernel is the integrand $e^{i2^{m+j}\psi_{\tau,l}}A_{\tau,l}$ of the inner integral in \eqref{bjm2}. In the unrescaled variables, writing $D:=\eta$ and $C:=\frac{\xi+\xi'}{2}$, a direct computation gives
\begin{equation}\label{TTphase}
\psi_{\tau}(\xi,\eta)-\psi_{\tau}(\xi',\eta)=-\frac{\tau\,(\xi-\xi')}{2}\,\mathfrak{r}(D)\,,\qquad \mathfrak{r}(D):=\frac{D+C}{D(D+\tau)}\,.
\end{equation}
For $a=-\frac12$ we have $C=-\frac D2+O(2^{m+j})$ and $|\tau|\lesssim2^{m+j}$ on the band $|D|\approx2^{2j+m}$, so that $\mathfrak{r}'(D)=O(2^{m+j}|D|^{-3})$---this is the vanishing of the leading term in \eqref{l2bdgen}---while $\mathfrak{r}''(D)=-D^{-3}\big(1+O(2^{-j})\big)$: the phase is degenerate at the first order but not at the second one. In the rescaled variables the second $\eta$-derivative of the phase of $\mathcal{K}_\tau$ has size $2^{m-2j}\,|\tau|\,|\xi-\xi'|$, hence van der Corput's lemma gives $|\mathcal{K}_\tau(\xi,\xi')|\lesssim(1+2^{m-2j}|\tau|\,|\xi-\xi'|)^{-\frac12}$ and, by Schur's test, $\|T_\tau\|\lesssim(1+2^{m-2j}|\tau|)^{-\frac14}$. Splitting the $\tau$-integration as before we obtain $\|B_{j,m}(f,g)\|_2^2\lesssim2^j\,2^{-\frac{m-2j}{5}}\,\|f\|_2^2\,\|g\|_2^2$, and the spatial localization at the end of the proof of Theorem \ref{ctrlLsmall} gives \eqref{aexdec}.
\end{proof}

For a fixed $d=m-2j$ the pieces live on the annuli $n=4j+d$, so that the arguments of Sections \ref{grouping}--\ref{TRconcl} below apply with $i$ replaced by $d$. Consequently, for $a=-\frac12$ they prove Theorem \ref{TRthm} \emph{restricted to the range $m\geq2j$}, while the remaining range $j\leq m<2j$ is treated in Section \ref{excsec}.

\subsection{Grouping according to the value of $m-j$ and orthogonality}\label{grouping}

The gain in \eqref{dec} is not summable in the pair $(j,m)$, since for each $i\in\N$ the family $\{(j,m)\,:\,m-j=i\}$ is infinite. We thus group the pieces according to the value of $m-j$: for $i\in\N$ we set
\begin{equation}\label{Lambdai}
\L^{(i)}:=\sum_{m\geq i+C_0}\L_{m-i,m}\,,\qquad\textrm{so that}\qquad \L^{S}_{TR,+}=\sum_{i\in\N}\L^{(i)}\,.
\end{equation}
By \eqref{mjmnst}, the piece $\L_{m-i,m}$ only involves the frequencies $|\xi|,\,|\eta|\in[2^{3m-2i-3},\,2^{3m-2i+3}]$ and $|\xi+\eta|\in[2^{3m-2i-2},\,2^{3m-2i+4}]$: thus, after splitting the summation in $m$ into $O(1)$ residue classes---which we tacitly do from now on---the pieces composing $\L^{(i)}$ live on pairwise disjoint frequency annuli in each of the three variables. Denoting by $f_{(m)}$, $g_{(m)}$ and $h_{(m)}$ smooth frequency projections of $f$, $g$ and $h$ onto slight enlargements of these annuli, we have $\L_{m-i,m}(f,g,h)=\L_{m-i,m}(f_{(m)},g_{(m)},h)$ and, by Plancherel, $\sum_m\|f_{(m)}\|_2^2\lesssim\|f\|_2^2$, $\sum_m\|g_{(m)}\|_2^2\lesssim\|g\|_2^2$.

\begin{proposition}\label{Lidecay} Uniformly in $i\in\N$ one has
\begin{equation}\label{Li2}
|\L^{(i)}(f,g,h)|\lesssim 2^{-\frac{i}{6}}\,\|f\|_2\,\|g\|_2\,\|h\|_{\infty}\,.
\end{equation}
\end{proposition}

\begin{proof} By Theorem \ref{ctrlLsmall} applied with $j=m-i\geq C_0\geq j_0$, Cauchy--Schwarz in $m$ and Plancherel,
\begin{align*}
|\L^{(i)}(f,g,h)|&\leq\sum_{m}2^{-\frac{i}{6}}\,\|f_{(m)}\|_2\,\|g_{(m)}\|_2\,\|h\|_{\infty}\\
&\leq 2^{-\frac{i}{6}}\,\|h\|_\infty\Big(\sum_m\|f_{(m)}\|_2^2\Big)^{\frac{1}{2}}\Big(\sum_m\|g_{(m)}\|_2^2\Big)^{\frac{1}{2}}\lesssim 2^{-\frac{i}{6}}\,\|f\|_2\,\|g\|_2\,\|h\|_{\infty}\,.
\end{align*}
\end{proof}

\subsection{Local analysis at the spatial scale $2^{-j}$ and uniform restricted type estimates}\label{crude}

We decompose the inputs into frequency bands of width $2^{j+m}$, the scale at which all the cut-offs in \eqref{mjmnst} are smooth.

\begin{lemma}[\textsf{Band decomposition}]\label{bandlemma} Let $C_0\leq j\leq m$, let $\tilde{\phi}_0\in C^\infty_0(\R)$ be supported in $[-8,8]$ and equal to one on $[-6,6]$, and for $l\in\Z$ define the band pieces
$$\widehat{f^{\,l}_{j,m}}(\xi):=\tilde{\phi}_0\Big(\frac{\xi}{2^{j+m}}-l\Big)\hat{f}(\xi)\,,\qquad \widehat{g^{\,l}_{j,m}}(\eta):=\tilde{\phi}_0\Big(\frac{\eta}{2^{j+m}}-l\Big)\hat{g}(\eta)\,,\qquad \widehat{h^{\,l}_{j,m}}(\zeta):=\tilde{\phi}_0\Big(\frac{\zeta}{2^{j+m}}-2l\Big)\hat{h}(\zeta)\,.$$
Then there exist coefficients $c_{\nu,l}=c^{j,m}_{\nu,l}$, $\nu=(\nu_1,\nu_2)\in\Z^2$, with $|c_{\nu,l}|\lesssim_N(1+|\nu|)^{-N}$ uniformly in $j,m,l$, such that
\begin{equation}\label{bandrep}
\L_{j,m}(f,g,h)=\sum_{l\sim 2^j}\sum_{\nu\in\Z^2}c_{\nu,l}\,\L^{l}_{j,m}\big(\tau_{\nu_1}f,\,\tau_{\nu_2}g,\,h\big)\,,
\end{equation}
where $l\sim 2^j$ stands for $2^{j-3}\leq|l|\leq 2^{j+3}$, $\tau_{\nu_1}f:=f\big(\cdot+\frac{\pi\nu_1}{8}\,2^{-j-m}\big)$, and
$$\L^{l}_{j,m}(f,g,h):=\iint_{\R^2}f^{\,l}_{j,m}(x-t)\,g^{\,l}_{j,m}(x+t+t^2)\,\overline{h^{\,l}_{j,m}(x)}\,\rho_j(t)\,dt\,dx\,.$$
\end{lemma}

\begin{proof} One multiplies the cut-offs in \eqref{mjmnst} by a partition of unity in $\eta$ at the scale $2^{j+m}$; on the support of the $l$-th piece only the values $l\sim2^j$ contribute, and the three cut-offs $\tilde\phi_0$ defining the band pieces may be inserted for free. Since the $l$-th piece has bounded derivatives of any order in the variables $\big(\frac{\xi}{2^{j+m}},\frac{\eta}{2^{j+m}}\big)$, uniformly in $j,m,l$, a double Fourier series expansion on the square $2^{j+m}\big(l+[-8,8]\big)^2$ turns it into a rapidly convergent superposition of modulations, that is, of translations of $f$ and $g$.
\end{proof}

\begin{lemma}[\textsf{Local estimates}]\label{localcrude} Let $C_0\leq j\leq m$, $l\in\Z$, and let $I$ be a dyadic interval of length $2^{-j}$. With the notation of Lemma \ref{bandlemma} set
$$\B_I:=\int_I\int_\R|f^{\,l}_{j,m}(x-t)|\,|g^{\,l}_{j,m}(x+t+t^2)|\,|h^{\,l}_{j,m}(x)|\,|\rho_j(t)|\,dt\,dx\,.$$
Then, writing $\|\cdot\|$ for the norm in $L^2(20I)$, for every $D\geq1$ we have\footnote{Recall the notation $\ci_I$ and $\Av_D(F)(I)$ introduced in \eqref{avgdef}.}
\begin{equation}\label{threecrude}
\B_I\lesssim_D\min\Big\{\Av_D(f)(I)\,\|g^{\,l}_{j,m}\|\,\|h^{\,l}_{j,m}\|\,,\ \Av_D(g)(I)\,\|f^{\,l}_{j,m}\|\,\|h^{\,l}_{j,m}\|\,,\ \Av_D(h)(I)\,\|f^{\,l}_{j,m}\|\,\|g^{\,l}_{j,m}\|\Big\}\,.
\end{equation}
\end{lemma}

\begin{proof} We drop the indices $j,m$. For $x\in I$ and $t\in\supp\rho_j$ the points $x-t$ and $x+t+t^2$ lie in $20I$, and the maps $t\mapsto x+t+t^2$ and $t\mapsto x\pm(2t+t^2)$ have derivatives of modulus at least $\frac12$. Moreover $\int_{20I}|f^{\,l}|\lesssim_D|I|\,\Av_D(f)(I)$, and similarly for $g^{\,l}$ and $h^{\,l}$, the band projections having $L^1$-normalized Schwartz kernels at the scale $2^{-j-m}\leq|I|$. The third bound in \eqref{threecrude} follows by applying, for each fixed $x\in I$, Cauchy--Schwarz in $t$. For the first one we apply Cauchy--Schwarz in $(x,t)\in I\times\R$ with respect to the measure $|f^{\,l}(x-t)|\,|\rho_j(t)|\,dt\,dx$: the factor containing $h^{\,l}$ is bounded by $\sup_{x\in I}\int|f^{\,l}(x-t)|\,|\rho_j(t)|\,dt\cdot\|h^{\,l}\|^2\lesssim\Av_D(f)(I)\,\|h^{\,l}\|^2$, and the factor containing $g^{\,l}$ is treated in the same way after the substitutions $u=x-t$ and $v=u+2t+t^2$. The second bound is symmetric.
\end{proof}

\begin{proposition}[\textsf{Uniform restricted type estimates}]\label{LiRWT} Let $s\in\{1,2,3\}$ and $\theta_1,\theta_2,\theta_3\in(0,1)$ with $\theta_1+\theta_2+\theta_3=1$. Then, uniformly in $i\in\N$, the form $\L^{(i)}$ is of restricted type $\vec{\a}$, with
$$\a_k=\frac{1+\theta_k}{2}\quad(k\not=s)\,,\qquad \a_s=-\frac{1-\theta_s}{2}\,,$$
and with the major subset \eqref{majorsubset}.
\end{proposition}

\begin{proof} Let $E_1,E_2,E_3$, $E'_s$ and $f_1,f_2,f_3$ be as in \eqref{rwtdef}--\eqref{majorsubset}, and write $(f,g,h)=(f_1,f_2,f_3)$. By Lemma \ref{bandlemma}, with $j=m-i$,
$$|\L^{(i)}(f,g,h)|\leq\sum_{m}\sum_{l\sim 2^j}\sum_{\nu\in\Z^2}|c_{\nu,l}|\sum_{|I|=2^{-j}}\B_I(\tau_{\nu_1}f,\tau_{\nu_2}g,h)\,,$$
where $\B_I(\cdot)$ is the quantity in Lemma \ref{localcrude}. The translations $\tau_{\nu}$ move the functions by at most $|\nu|\,|I|$, so that $\Av_D(\tau_\nu F)(I)\lesssim(1+|\nu|)^D\Av_D(F)(I)$, while they do not affect the $L^2$-sums below; since the coefficients decay rapidly, we may and do assume $\nu=0$.

For $\b\geq0$ let $\I_\b$ be the collection of the dyadic intervals $I$ (of all lengths $2^{-j}$) with $2^\b\leq 1+\frac{\textsf{dist}(I,\O^c)}{|I|}<2^{\b+1}$. For $I\in\I_\b$ and $k\not=s$ the definition of $\O$ gives $\Av_D(f_k)(I)\lesssim 2^\b\,\frac{|E_k|}{|E_s|}$, the point of $\O^c$ closest to $I$ being at distance $\lesssim 2^\b|I|$, while, since $f_s$ is supported in $\O^c$, $\Av_D(f_s)(I)\lesssim 2^{-(D-1)\b}$. Taking the geometric mean of the three bounds in \eqref{threecrude} with the weights $\theta_1,\theta_2,\theta_3$, summing over $m$, $l$ and $I\in\I_\b$, and applying H\"older's inequality in the summation index with the exponents $\frac{2}{1-\theta_k}$, whose reciprocals add up to one, we obtain
$$\sum_{m}\sum_{l}\sum_{I\in\I_\b}\B_I\lesssim 2^{\b(1-\theta_s)-(D-1)\b\theta_s}\,\prod_{k\not=s}\Big(\frac{|E_k|}{|E_s|}\Big)^{\theta_k}\,\prod_{k=1}^{3}\Big(\sum_{m}\sum_{l}\sum_{I}\|f^{\,l}_{k}\|^2_{L^2(20I)}\Big)^{\frac{1-\theta_k}{2}}\,,$$
where $f^{\,l}_k$ denotes the band piece of $f_k$ at the scale $(m-i,m)$. For fixed $m$ the intervals $20I$ have bounded overlap and the band pieces have bounded overlap in $l$, while the pieces with different $m$ live on disjoint annuli; thus, by Plancherel, $\sum_{m,l,I}\|f^{\,l}_{k}\|^2_{L^2(20I)}\lesssim\|f_k\|_2^2\leq|E_k|$. Choosing $D$ with $(D-1)\theta_s>1-\theta_s$ and summing over $\b\geq0$ we conclude
$$|\L^{(i)}(f_1,f_2,f_3)|\lesssim\prod_{k\not=s}|E_k|^{\frac{1-\theta_k}{2}+\theta_k}\,|E_s|^{\frac{1-\theta_s}{2}-(1-\theta_s)}\,,$$
which is the claim, since $\sum_{k\not=s}\theta_k=1-\theta_s$. No constant depends on $i$.
\end{proof}

\subsection{Proof of Theorem \ref{TRthm}}\label{TRconcl}

Let $s\in\{1,2,3\}$, $\vec{\a}\in\mathcal{R}_s$ and $\vec{c}:=(\frac12,\frac12,0)$. For $\lambda\in(0,1)$ small enough, depending on the distance from $\vec{\a}$ to the boundary of $\mathcal{R}_s$, the tuple $\vec{\b}:=\frac{\vec{\a}-\lambda\vec{c}}{1-\lambda}$ belongs to $\mathcal{R}_s$ as well, since $\mathcal{R}_s$ is relatively open in the plane $\{\a_1+\a_2+\a_3=1\}$ and $\vec\b\to\vec\a$ as $\lambda\to0$. Fix now $E_1,E_2,E_3$, the major subset $E'_s$ of \eqref{majorsubset} and functions as in \eqref{rwtdef}. By Proposition \ref{Lidecay},
$$|\L^{(i)}(f_1,f_2,f_3)|\lesssim 2^{-\frac{i}{6}}\,|E_1|^{\frac12}\,|E_2|^{\frac12}\,,$$
while, by Proposition \ref{LiRWT} applied at the tuple $\vec{\b}$, $|\L^{(i)}(f_1,f_2,f_3)|\lesssim\prod_k|E_k|^{\b_k}$. Both estimates hold for the same functions, and their geometric mean with the weights $\lambda$ and $1-\lambda$ gives
$$|\L^{(i)}(f_1,f_2,f_3)|\lesssim 2^{-\frac{\lambda i}{6}}\,|E_1|^{\a_1}\,|E_2|^{\a_2}\,|E_3|^{\a_3}\,.$$
Since the major subset $E'_s$ does not depend on $i$, summing over $i\in\N$ shows that $\L^{S}_{TR,+}$ is of restricted type $\vec{\a}$ with the major subset \eqref{majorsubset}, with constants that are uniform on the compact subsets of $\mathcal{R}_s$; the same holds, uniformly, for the finite truncations of \eqref{S+dec}, whose restricted type constants are a priori finite, each truncation being a finite sum of forms with smooth compactly supported symbols. Lemma \ref{interpolemma} concludes the proof. \qed

\section{Treatment of $\L^{S}_{H,+}$, I: from the raw model to the refined model}\label{twomod}

This section contains the conceptual core of our approach: in the terminology of the philosophical outlook of Section \ref{structure}, Sections \ref{twomod}--\ref{tritiles} implement the higher order wave-packet approach \textsf{(I)}, at the second order. We first derive the \emph{raw model} \eqref{oldmodel}---the most natural implementation of the Heuristic in Section \ref{context}---and describe its strength: it is bounded at each single scale and, more generally, along every family of pieces having one spatial scale per frequency annulus. We then isolate its weakness---the summation over the $\approx n$ spatial scales sharing the frequency annulus $2^n$---and we describe the two modifications which turn the raw model into the \emph{refined model} \eqref{mainrmonhybsep}, constructed in Section \ref{model} and summed in Section \ref{tritiles}.

\subsection{Setting, notation and the main statement}\label{setting} In Sections \ref{twomod}--\ref{tritiles} we take $a=1$ (the changes for a general $a$ are listed in Section \ref{generala}) and, in view of Lemma \ref{prodannlemma}, we work with the product-annular convention \eqref{prodann}--\eqref{annproj}: with a slight abuse of notation---justified by Lemma \ref{prodannlemma} and the discussion following it---we set $\L_{j,m}:=\L^{ann}_{j,m+2j}$ and keep the notation $\L^S_{H,+}$ for the resulting sum, so that
\begin{equation}\label{S+fhyb}
\L^{S}_{H,+}=\sum_{m\in\N}\sum_{\substack{j>m\\ j\geq C_0}} \L_{j,m}\,,\qquad \L_{j,m}(f,g,h)=\iint_{\R^2} f_{m+2j}(x-t)\,g_{m+2j}(x+t+t^2)\,\overline{h_{m+2j}(x)}\,\rho_j(t)\,dt\,dx\,.
\end{equation}
We use the shorthand $n:=m+2j$, so that the hybrid regime $j>m$ reads $2j\leq n<3j$. At a fixed annular parameter $n\in\N$ the hybrid spatial scales are
\begin{equation}\label{Jn}
j\in \J_n:=\Big\{j\in\N\,:\,\frac{n}{3}<j\leq\frac{n}{2}\,,\ j\geq C_0\Big\}\,,
\end{equation}
with $m=n-2j$; thus $\J_n$ is a set of at most $\frac n6+1$ consecutive integers, and
\begin{equation}\label{S+fhybn}
\L^{S}_{H,+}=\sum_{n\in\N}\L^{S}_{H,+,n}\,,\qquad \L^{S}_{H,+,n}:=\sum_{j\in\J_n}\L_{j,n-2j}\,.
\end{equation}
The main result of Sections \ref{twomod}--\ref{tritiles} is:

\begin{theorem}\label{main1hybr} The form $\L^{S}_{H,+}$ obeys, for every $s\in\{1,2,3\}$ and $\vec\a\in\mathcal{R}_s$, the restricted type estimate \eqref{rwtdef} with the major subset \eqref{majorsubset}, with constants uniform on compact subsets of $\mathcal{R}_s$ and uniform with respect to finite truncations in the annular parameter $n$ and in the interval of spatial scales retained within each annulus. Consequently,
\begin{equation}\label{mainrmonhyb}
\left|\L^{S}_{H,+}(f,g,h)\right|\lesssim_{p,q} \|f\|_{L^p}\,\|g\|_{L^q}\,\|h\|_{L^{r'}}\:,
\end{equation}
whenever $\frac{1}{p}+\frac{1}{q}+\frac{1}{r'}=1$, $1< p,\,q\leq \infty$ and $1\leq r<\infty$, and the associated bilinear operator maps $L^p\times L^q$ into $L^r$ for $\frac23<r<1$. Moreover, up to error terms that are controlled by positive single scale estimates, $\L^{S}_{H,+}$ admits an \emph{absolutely summable} positive model on physical dyadic intervals---the refined model \eqref{mainrmonhybsep}---built from individual quadratic wave-packet coefficients at the curvature--modulation trade-off scale $2^{j+m}$ (see \eqref{introtrade} and Lemma \ref{alias}).
\end{theorem}

\subsection{The raw model: quadratic wave-packets on parallelogram tiles}\label{direct}

Fix $j>m$. The raw model for $\L_{j,m}$ is obtained by implementing the Heuristic of Section \ref{context} in three steps.

\medskip
\noindent\textsf{Step 1: the curvature in the argument of $g$ is traded for a quadratic modulation.} On the support of $\rho_j$ we have $|t|\approx2^{-j}$, and the curvature term $t^2$ in the argument of $g_n(x+t+t^2)$ acts on the Fourier side through the factor $e^{i\eta t^2}$, $|\eta|\approx2^n$, whose phase has size $\approx 2^m$: the curvature cannot simply be discarded. Now the natural frequency scale of the piece $\L_{j,m}$ is $2^{j+m}$---the scale at which the difference $\xi-\eta$ of the input frequencies is localized, see \eqref{mjmgen}, and the scale of the frequency discretization performed in \cite[(3.33)--(3.36)]{GL22}. This is the \emph{curvature--modulation trade-off scale} of the Heuristic, that is, the scale $2^{-j}|A|$ with $|A|\approx2^n$ at which the trade-off relation \eqref{introtrade} holds---and at which it is made exact in Lemma \ref{alias}---since
\begin{equation}\label{small}
2^{j+m}\cdot2^{-2j}=2^{-(j-m)}\ll 1\,.
\end{equation}
Indeed, if $\eta\in[l\,2^{j+m},(l+1)2^{j+m})$ with $l\in\Z$, then in the factorization $e^{i\eta t^2}=e^{i\,l\,2^{j+m}t^2}\,e^{i(\eta-l\,2^{j+m})t^2}$ the second factor is, by \eqref{small}, a harmless multiplier, while the first one does not depend on $\eta$. Accordingly, splitting $g_n=\sum_{l}g^{\,l}$ into the frequency bands $[l\,2^{j+m},(l+1)2^{j+m})$, attached to the frequencies $l\,2^{j+m}$---to which we refer as the \emph{band centers}, since they are the centers of the smooth bands \eqref{nativewin} of the refined model---where
\begin{equation}\label{lsim}
l\sim2^j\qquad\textrm{stands for}\qquad 2^{j-3}\leq|l|\leq2^{j+3}\,,
\end{equation}
we obtain the following heuristic---this is \cite[(3.35)]{GL22} for $\a=2$---with a multiplier error of size $O(2^{-(j-m)})$ on each band:
\begin{equation}\label{dirfreeze}
g_n(x+t+t^2)\approx\sum_{l\sim2^j}e^{i\,l\,2^{j+m}t^2}\,g^{\,l}(x+t)\,,\qquad|t|\approx 2^{-j}\,.
\end{equation}
This is a \emph{trade-off} and not a gain: the spatial curvature of the argument is transferred, in its entirety, to the frequency indexed quadratic modulations $e^{i\,l\,2^{j+m}t^2}$---precisely the object that the identity \eqref{introquad} is able to absorb. Thus \emph{the hybrid regime $j>m$ is precisely the regime in which this trade-off is available at the frequency scale $2^{j+m}$}.

\begin{figure}[H]
\centering
\begin{tikzpicture}[scale=1.2]
\draw[->] (0,0)--(9.4,0) node[right]{$x$};
\draw[->] (0,0)--(0,6.4) node[above]{$\xi$};
\draw[dashed,thick,blue!60!black] (0,5.4)--(8.3,0.42);
\fill[blue!18] (4,2.55)--(6.5,1.05)--(6.5,1.95)--(4,3.45)--cycle;
\draw[blue,thick] (4,2.55)--(6.5,1.05)--(6.5,1.95)--(4,3.45)--cycle;
\node[blue!55!black] at (5.25,2.25){\footnotesize area $1$};
\draw[dotted] (4,0)--(4,2.55); \draw[dotted] (6.5,0)--(6.5,1.05);
\draw[thick] (4,-0.1)--(4,0.1); \draw[thick] (6.5,-0.1)--(6.5,0.1);
\node[below] at (4,-0.1){\footnotesize $r2^{-j}$}; \node[below] at (6.5,-0.1){\footnotesize $(r+1)2^{-j}$};
\draw[<->] (4,-0.8)--(6.5,-0.8); \node[below] at (5.25,-0.8){\footnotesize physical interval of length $2^{-j}$};
\fill (0,5.4) circle (1.7pt); \node[left] at (0,5.4){\footnotesize $u2^j$};
\draw[dotted] (0,3.0)--(7.7,3.0); \fill (4,3.0) circle (1.7pt); \node[left] at (0,3.0){\footnotesize $u2^j-l\,2^mr$};
\draw[<->] (3.78,2.55)--(3.78,3.45); \node[left] at (3.76,2.74){\footnotesize height $2^j$};
\draw[dotted] (6.5,1.5)--(7.7,1.5); \fill (6.5,1.5) circle (1.7pt);
\draw[<->] (7.7,1.5)--(7.7,3.0);
\node[right,align=left] at (7.75,2.25){\footnotesize $l\,2^m\approx2^{j+m}$:\\ \footnotesize $\approx2^m$ tile heights};
\node[blue!55!black,anchor=south west,align=left] at (1.15,4.95){\footnotesize central line\ \ $\xi=u2^j-l\,2^{j+m}x$\,,\\ \footnotesize slope $-l\,2^{j+m}$};
\end{tikzpicture}
\caption{\small The time-frequency portrait of the quadratic wave-packet $\v^{j,m}_{r,u,l}$ in \eqref{propwave}: the parallelogram of area one given by the vertical $2^{j-1}$-neighborhood of its central line over its physical interval. Here $r$ gives the position of the interval, $l$ the slope $-l\,2^{j+m}$ and $u$ the intercept $u2^j$ with the frequency axis; for $l\sim2^j$, $l>0$, the central line descends by $\approx2^m$ tile heights across the interval (for $l<0$ it ascends). This is the localization provided by the \emph{relational} time-frequency analysis of \cite{Lie09}, \cite{Lie20}: the optimal, area one, Heisenberg localization holds \emph{relative to the central line} of the tile and not to a fixed frequency. For the comparison with the standard, linear wave-packet theory see Observation \ref{rawLGC} and Figure \ref{figLGC}.}\label{figpacket}
\end{figure}
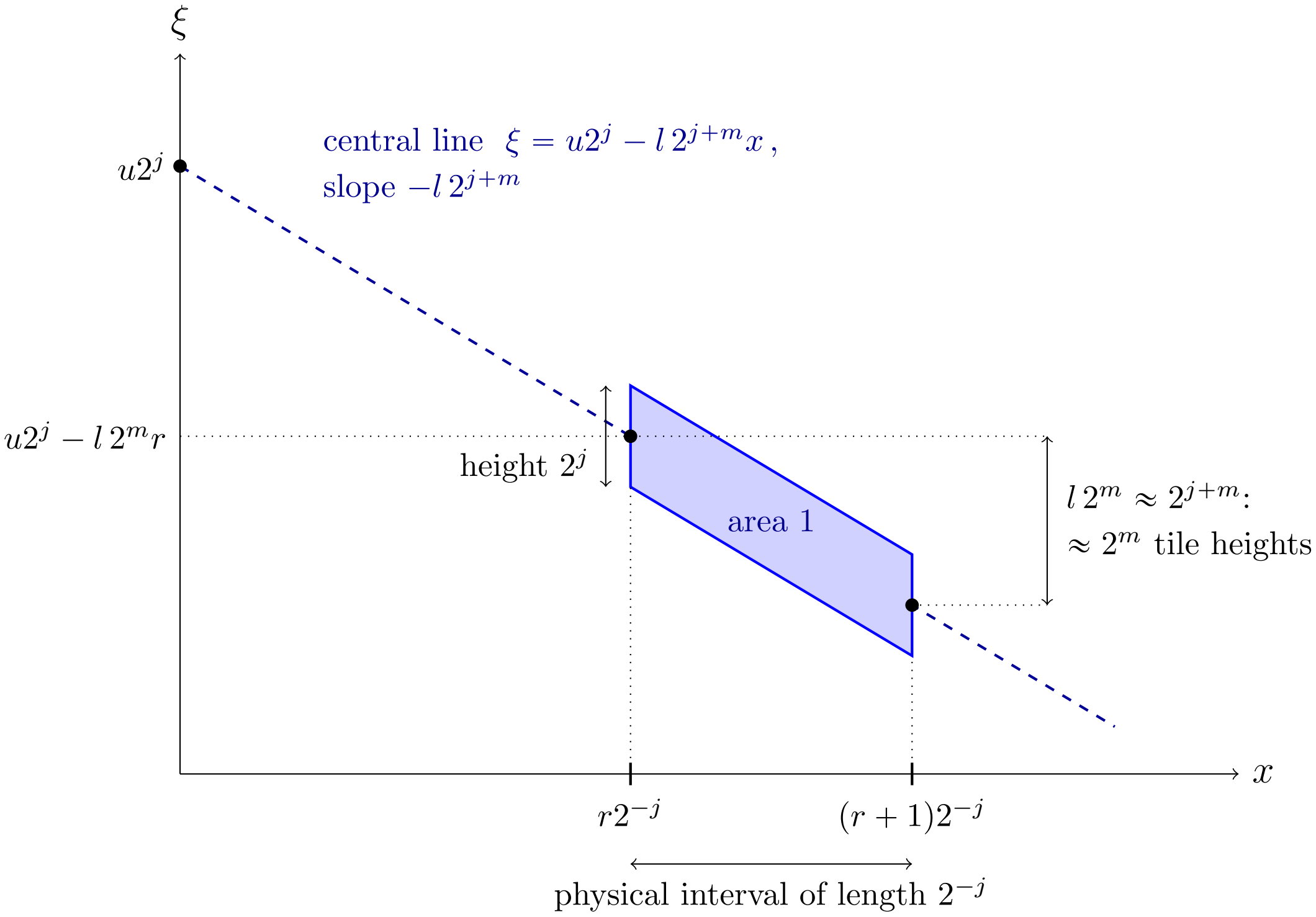

\medskip
\noindent\textsf{Step 2: the quadratic modulation is absorbed by quadratic chirps.} By the identity \eqref{introquad} with $A=l\,2^{j+m}$, the factor $e^{i\,l\,2^{j+m}t^2}$ in \eqref{dirfreeze} disappears if we factor out of the three inputs the quadratic chirps $e^{iq_l}$, $e^{iq_l}$ and $e^{2iq_l}$, $q_l(x)=-l\,2^{j+m-1}x^2$. In other words, the $l$-th term of \eqref{dirfreeze} gives rise to a \emph{flat} single scale piece of the classical bilinear Hilbert transform acting on the functions $e^{-iq_l}f_n$, $e^{-iq_l}g^{\,l}$ and $e^{-2iq_l}h_n$. Thus the curvature, which Step 1 has transferred from the argument of $g$ to a quadratic modulation in the kernel variable $t$, is now transferred once more: from the variable $t$ to the three input functions. This invites us to analyze $\L_{j,m}$ by means of the \emph{quadratic wave-packets}
\begin{equation}\label{propwave}
\v_{r,u,l}^{j,m}(x):= 2^{\frac{j}{2}}\,\v(2^j x -r)\,e^{i u 2^j x}\,e^{-i l 2^{m+j-1} x^2}\,,\qquad r,u,l\in\Z\,,
\end{equation}
with $\v$ Schwartz and $\hat\v\in C_0^\infty(\R)$, that is, by Gabor packets at the spatial scale $2^{-j}$ multiplied by the chirp $e^{iq_l}$. The packet \eqref{propwave} is adapted to the physical interval $[r2^{-j},(r+1)2^{-j})$, and the derivative of its phase is the linear function $x\mapsto u2^j-l\,2^{j+m}x$, whose slope $-l\,2^{j+m}$ is an integer multiple of the curvature--modulation trade-off scale $2^{j+m}$. Accordingly, its time-frequency portrait is a \emph{parallelogram} of area one: the vertical $2^{j-1}$-neighborhood, over the given interval, of the graph of this function---the \emph{central line} of the packet (Figure \ref{figpacket}).

\figneeds{416pt}{figpacket}

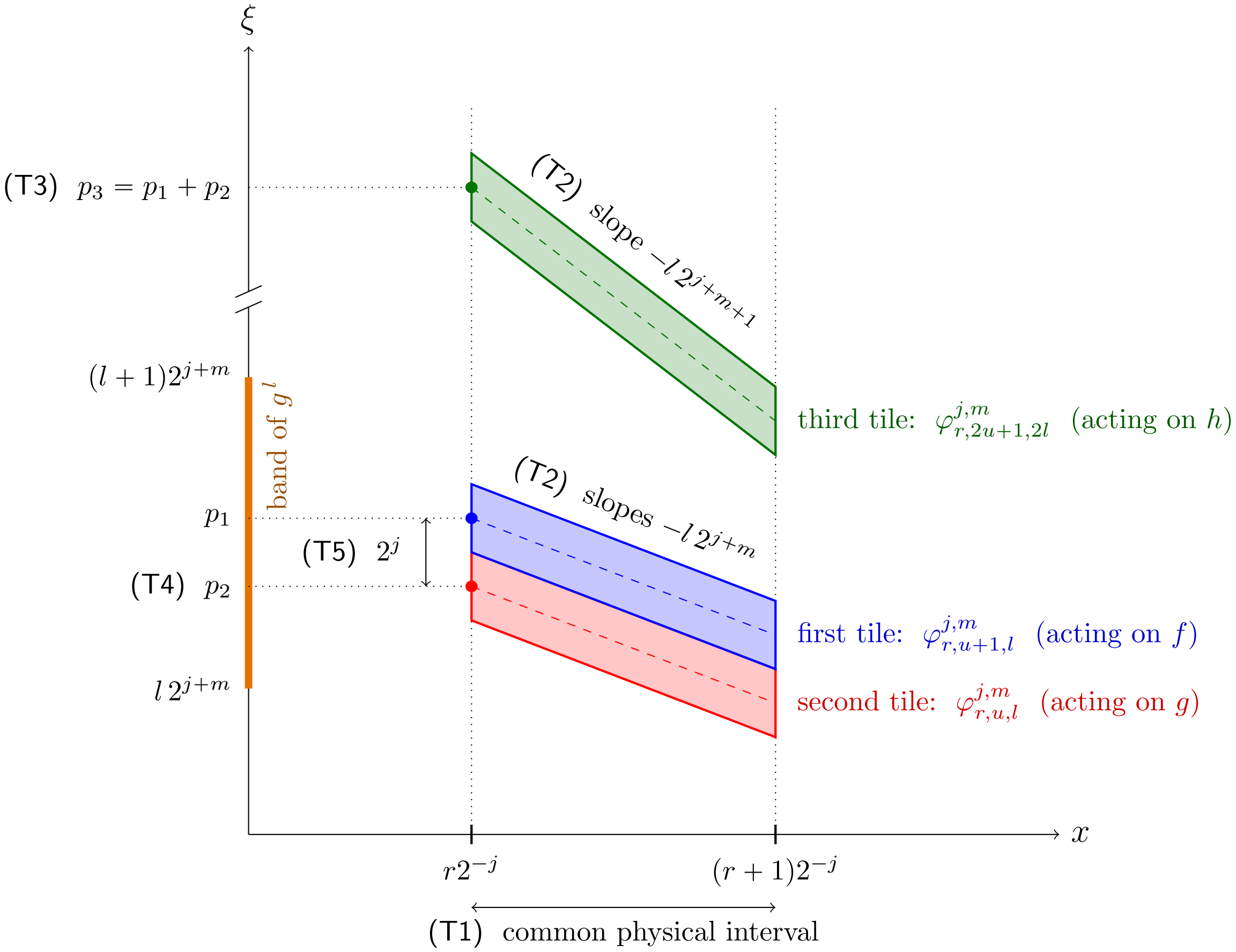
\begin{figure}[H]
\centering
\begin{tikzpicture}[xscale=1.25,yscale=1.2]
\draw[->] (0,0)--(8.0,0) node[right]{$x$};
\draw[->] (0,0)--(0,8.1) node[above]{$\xi$};
\draw[white,line width=3pt] (0,5.42)--(0,5.58);
\draw (-0.13,5.36)--(0.13,5.48); \draw (-0.13,5.52)--(0.13,5.64);
\draw[dotted] (2.2,0)--(2.2,7.5); \draw[dotted] (5.2,0)--(5.2,7.5);
\draw[thick] (2.2,-0.1)--(2.2,0.1); \draw[thick] (5.2,-0.1)--(5.2,0.1);
\node[below] at (2.2,-0.1){\footnotesize $r2^{-j}$}; \node[below] at (5.2,-0.1){\footnotesize $(r+1)2^{-j}$};
\draw[<->] (2.2,-0.75)--(5.2,-0.75); \node[below] at (3.7,-0.75){\footnotesize \textsf{(T1)}\ \ common physical interval};
\draw[orange!90!black,line width=2.6pt] (0,1.5)--(0,4.7);
\node[left] at (-0.05,1.5){\footnotesize $l\,2^{j+m}$}; \node[left] at (-0.05,4.7){\footnotesize $(l+1)2^{j+m}$};
\node[orange!60!black,rotate=90] at (0.28,4.0){\footnotesize band of $g^{\,l}$};
\fill[red!22] (2.2,2.2)--(5.2,1.0)--(5.2,1.7)--(2.2,2.9)--cycle;
\draw[red,thick] (2.2,2.2)--(5.2,1.0)--(5.2,1.7)--(2.2,2.9)--cycle;
\fill[blue!22] (2.2,2.9)--(5.2,1.7)--(5.2,2.4)--(2.2,3.6)--cycle;
\draw[blue,thick] (2.2,2.9)--(5.2,1.7)--(5.2,2.4)--(2.2,3.6)--cycle;
\fill[green!45!black!22] (2.2,6.3)--(5.2,3.9)--(5.2,4.6)--(2.2,7.0)--cycle;
\draw[green!45!black,thick] (2.2,6.3)--(5.2,3.9)--(5.2,4.6)--(2.2,7.0)--cycle;
\draw[red,dashed] (2.2,2.55)--(5.2,1.35);
\draw[blue,dashed] (2.2,3.25)--(5.2,2.05);
\draw[green!45!black,dashed] (2.2,6.65)--(5.2,4.25);
\draw[dotted] (0,2.55)--(2.2,2.55); \draw[dotted] (0,3.25)--(2.2,3.25); \draw[dotted] (0,6.65)--(2.2,6.65);
\fill[red] (2.2,2.55) circle (1.7pt); \fill[blue] (2.2,3.25) circle (1.7pt); \fill[green!45!black] (2.2,6.65) circle (1.7pt);
\node[left] at (-0.05,2.55){\footnotesize \textsf{(T4)}\ \ $p_2$};
\node[left] at (-0.05,3.25){\footnotesize $p_1$};
\node[left] at (-0.05,6.65){\footnotesize \textsf{(T3)}\ \ $p_3=p_1+p_2$};
\draw[<->] (1.75,2.55)--(1.75,3.25);
\node at (1.02,2.9){\footnotesize \textsf{(T5)}\ \ $2^j$};
\path (2.2,3.6)--(5.2,2.4) node[midway,sloped,above,yshift=1.5pt]{\footnotesize \textsf{(T2)}\ \ slopes $-l\,2^{j+m}$};
\path (2.2,7.0)--(5.2,4.6) node[midway,sloped,above,yshift=1.5pt]{\footnotesize \textsf{(T2)}\ \ slope $-l\,2^{j+m+1}$};
\node[red!80!black,right] at (5.3,1.35){\footnotesize second tile:\ \ $\v^{j,m}_{r,u,l}$\ \ (acting on $g$)};
\node[blue!80!black,right] at (5.3,2.05){\footnotesize first tile:\ \ $\v^{j,m}_{r,u+1,l}$\ \ (acting on $f$)};
\node[green!35!black,right] at (5.3,4.25){\footnotesize third tile:\ \ $\v^{j,m}_{r,2u+1,2l}$\ \ (acting on $h$)};
\end{tikzpicture}
\caption{\small A triple of tiles of the raw model \eqref{oldmodel}, with the features \textsf{(T1)}--\textsf{(T5)} of the adjacent list. Here $p_1$, $p_2$, $p_3$ are the values of the three central lines at the left endpoint $r2^{-j}$ of the common physical interval, and the frequency axis is not to scale (in reality $p_3\approx2p_2$). The feature \textsf{(T5)}---the first two tiles are neighbors, $p_1-p_2=2^j$---is the only one that changes in the refined model, where $p_1-p_2=\kappa2^j$ with $|\kappa|\approx C_0$.}\label{figtriple}
\end{figure}

\medskip
\noindent\textsf{Step 3: the time-frequency correlations.} For a flat piece of the bilinear Hilbert transform at the scale $2^{-j}$, the interaction of three Gabor packets located at $(r_1,u_1)$, $(r,u)$ and $(r_2,u_2)$ is negligible unless: (i) $r_1,r_2=r+O(1)$, since $|t|\approx2^{-j}$; (ii) $u_2=u_1+u+O(1)$, by the integration in $x$; and (iii) $u_1-u=O(1)$, since the symbol $\hat\rho\big(2^{-j}(\xi-\eta)\big)$ of the piece is concentrated in the region $|\xi-\eta|\lesssim2^j$. Moreover, the packet of $g^{\,l}$ must live in the frequency band of $g^{\,l}$: computing the trilinear coefficient of $\L_{j,m}$ against three packets \eqref{propwave} located at $(r_1,u_1,l)$, $(r,u,l)$ and $(r_2,u_2,2l)$ one finds, for $|x-2^{-j}r_2|\lesssim 2^{-j}$ and $|t|\lesssim 2^{-j}$, the nonlinear phase
\begin{equation}\label{keydeclnl3}
u 2^j t^2 - l 2^{m+j-1} (x-t)^2- l 2^{m+j-1} (x+t+t^2)^2+l 2^{m+j} x^2=\left( u 2^j -l 2^{m+j} -l 2^m r_2\right) t^2 - O(2^{-(j-m)})\,,
\end{equation}
which, under the \emph{admissibility} condition
\begin{equation}\label{rlu}
u\in\big(2^{m-j} l r + 2^m l +[0, 2^{m})\big)\cap \Z\,,\qquad l\sim 2^j\,,\quad r\in\Z\,,
\end{equation}
is of size $O(2^{-(j-m)})$. The condition \eqref{rlu} states that the central line $u2^j-l\,2^{j+m}x$ of the second wave-packet, evaluated at the left endpoint $x=r2^{-j}$ of its physical interval, belongs to the $l$-th frequency band $[l\,2^{j+m},(l+1)2^{j+m})$: the second wave-packet lives where $g^{\,l}$ does. All these correlations are displayed in Figure \ref{figtriple}.

\figneeds{429pt}{figtriple}

\medskip
Putting together the above three steps we are led to the positive model
\begin{equation}\label{oldmodel}
\L^{raw}(f,g,h):=\sum_{{m\in\N}\atop{j>m,\,j\geq C_0}} \sum_{r\in\Z}\sum_{l\sim 2^{j}}\sum_{u\,\text{as in }\eqref{rlu}}
2^{\frac{j}{2}}\,\left|\left\langle f_n, \v_{r,u+1,l}^{j,m} \right\rangle\right|\,
\left|\left\langle g_n, \v_{r,u,l}^{j,m}\right\rangle\right|\,\left|\left\langle h_n, \v_{r,2u+1,2l}^{j,m} \right\rangle\right|\,,
\end{equation}
with $n=m+2j$, which we refer to as the \emph{raw (intuitive) model}. Each of its terms is indexed by a triple of parallelogram tiles---the time-frequency portraits of the three wave-packets involved---with the following features:
\begin{itemize}
\item[\textsf{(T1)}] \emph{common physical interval}: the three tiles live over the same interval $[r2^{-j},(r+1)2^{-j})$;
\item[\textsf{(T2)}] \emph{slopes}: the three tiles have the slopes $-l\,2^{j+m}$, $-l\,2^{j+m}$ and $-l\,2^{j+m+1}$, as dictated by \eqref{introquad};
\item[\textsf{(T3)}] \emph{sum relation}: the intercept of the third tile is the sum of the intercepts of the first two;
\item[\textsf{(T4)}] \emph{admissibility}: at the left endpoint of its physical interval the second tile lives in the frequency band of $g^{\,l}$, as expressed by \eqref{rlu};
\item[\textsf{(T5)}] \emph{relative position}: the first two tiles are \emph{neighbors}. Indeed, in \eqref{oldmodel} the intercept $u+1$ of the first tile---which stands for $u+O(1)$, the value $u$ included---differs from the intercept $u$ of the second one by a bounded integer, and this is the only trace left by the Hilbert kernel.
\end{itemize}
As we shall see, the features \textsf{(T1)}--\textsf{(T4)} are exactly the right ones and they will be inherited by the refined model, while \textsf{(T5)}---the lack of separation between the first two tiles---is the single but key feature that has to be changed.

\begin{observation}[\textsf{Quadratic setting: non-resonance versus resonance}]\label{rawLGC} The raw model \eqref{oldmodel} is the quadratic counterpart of the discretization of the stationary component performed in \cite{GL22} in the non-resonant case; the two points of view are compared below and depicted in Figure \ref{figLGC}.

\figneeds{-9730pt}{figLGC}
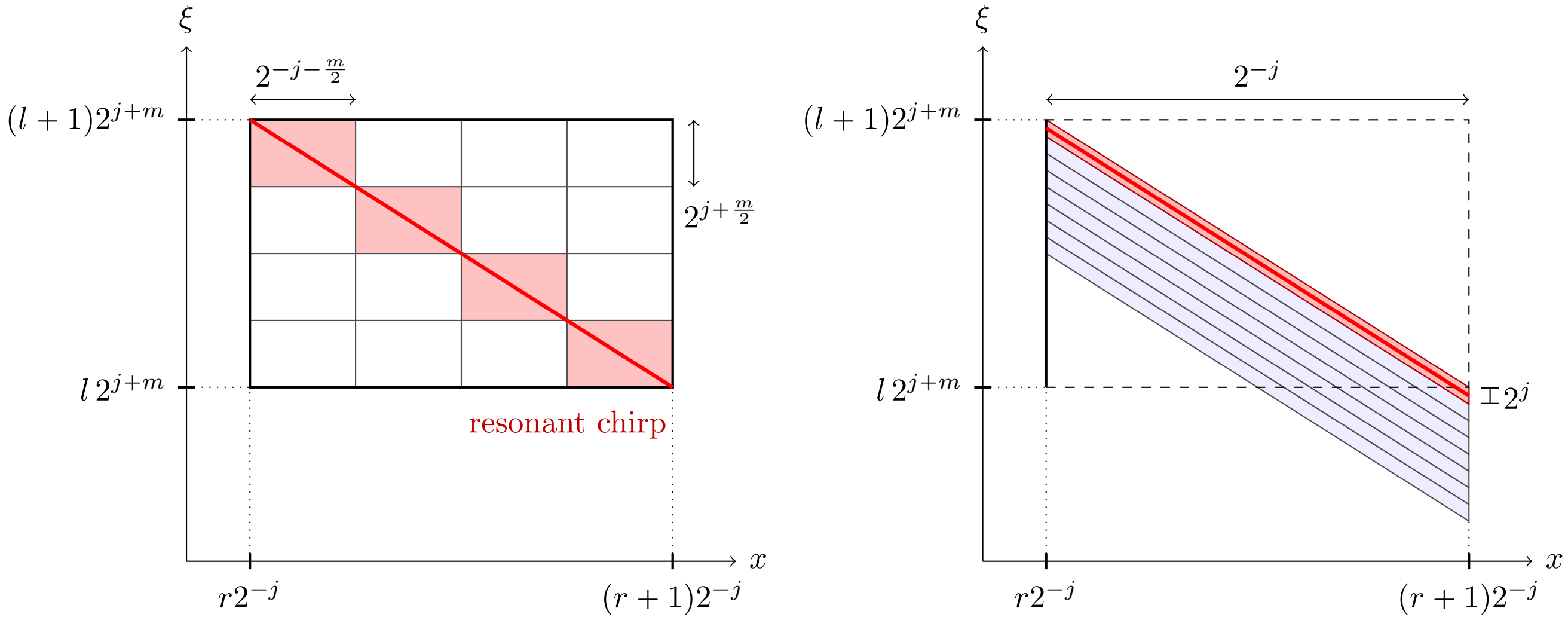
\begin{figure}[H]
\centering\normalfont
\begin{tikzpicture}[xscale=0.78,yscale=0.74]
\begin{scope}
\draw[->] (-0.9,-2.6)--(6.9,-2.6) node[right]{\footnotesize $x$};
\draw[->] (-0.9,-2.6)--(-0.9,5.1) node[above]{\footnotesize $\xi$};
\foreach \c/\r in {0/3,1/2,2/1,3/0} {\fill[red!24] (1.5*\c,\r) rectangle (1.5*\c+1.5,\r+1);}
\foreach \k in {1,2,3} {\draw[gray!60!black] (1.5*\k,0)--(1.5*\k,4); \draw[gray!60!black] (0,\k)--(6,\k);}
\draw[thick] (0,0) rectangle (6,4);
\draw[red,very thick] (0,4)--(6,0);
\draw[dotted] (0,-2.6)--(0,0); \draw[dotted] (6,-2.6)--(6,0);
\draw[thick] (0,-2.72)--(0,-2.48); \draw[thick] (6,-2.72)--(6,-2.48);
\node[below] at (0,-2.7){\footnotesize $r2^{-j}$}; \node[below] at (6,-2.7){\footnotesize $(r+1)2^{-j}$};
\draw[dotted] (-0.9,0)--(0,0); \draw[dotted] (-0.9,4)--(0,4);
\draw[thick] (-1.02,0)--(-0.78,0); \draw[thick] (-1.02,4)--(-0.78,4);
\node[left] at (-1.0,0){\footnotesize $l\,2^{j+m}$}; \node[left] at (-1.0,4){\footnotesize $(l+1)2^{j+m}$};
\draw[<->] (0,4.3)--(1.5,4.3); \node[above] at (0.75,4.3){\footnotesize $2^{-j-\frac m2}$};
\draw[<->] (6.3,3)--(6.3,4); \node[anchor=north west,inner sep=1pt] at (6.1,2.85){\footnotesize $2^{j+\frac m2}$};
\node[red!75!black,below left] at (6.1,-0.15){\footnotesize resonant chirp};
\node at (2.2,-4.45){\small (a) LGC localization \cite{GL22}: area $2^{\frac m2}$};
\end{scope}
\begin{scope}[xshift=11.3cm]
\draw[->] (-0.9,-2.6)--(6.9,-2.6) node[right]{\footnotesize $x$};
\draw[->] (-0.9,-2.6)--(-0.9,5.1) node[above]{\footnotesize $\xi$};
\foreach \k in {8,...,15} {\draw[gray!60!black,fill=blue!7] (0,0.25*\k)--(6,0.25*\k-4)--(6,0.25*\k-3.75)--(0,0.25*\k+0.25)--cycle;}
\draw[red!70!black,fill=red!28] (0,3.75)--(6,-0.25)--(6,0)--(0,4)--cycle;
\draw[thick] (0,0)--(0,4);
\draw[dashed] (0,0)--(6,0)--(6,4)--(0,4);
\draw[red,very thick] (0,3.875)--(6,-0.125);
\draw[dotted] (0,-2.6)--(0,0); \draw[dotted] (6,-2.6)--(6,-2);
\draw[thick] (0,-2.72)--(0,-2.48); \draw[thick] (6,-2.72)--(6,-2.48);
\node[below] at (0,-2.7){\footnotesize $r2^{-j}$}; \node[below] at (6,-2.7){\footnotesize $(r+1)2^{-j}$};
\draw[dotted] (-0.9,0)--(0,0); \draw[dotted] (-0.9,4)--(0,4);
\draw[thick] (-1.02,0)--(-0.78,0); \draw[thick] (-1.02,4)--(-0.78,4);
\node[left] at (-1.0,0){\footnotesize $l\,2^{j+m}$}; \node[left] at (-1.0,4){\footnotesize $(l+1)2^{j+m}$};
\draw[|-|] (6.3,-0.25)--(6.3,0); \node[right] at (6.3,-0.125){\footnotesize $2^{j}$};
\draw[<->] (0,4.3)--(6,4.3); \node[above] at (3,4.3){\footnotesize $2^{-j}$};
\node at (2.2,-4.45){\small (b) relational localization (raw model): area $1$};
\end{scope}
\end{tikzpicture}
\caption{\small The two time-frequency localizations of a resonant quadratic chirp compared in Observation \ref{rawLGC}; the thick line is the graph of the derivative of its phase. (a) The LGC method \cite{GL22}: the chirp is captured by $2^{\frac m2}$ rectangles of size $2^{-j-\frac m2}\times2^{j+\frac m2}$ (here $2^{\frac m2}=4$), a region of area $2^{\frac m2}$. (b) The relational time-frequency analysis \cite{Lie09}, \cite{Lie20}: the chirp is captured by a single parallelogram tile of length $2^{-j}$ and height $2^j$, a region of area \emph{one} (only half of the $2^m=16$ tiles starting in the band are drawn).}\label{figLGC}
\end{figure}

\begin{itemize}
\item \textsf{Method.} In the non-resonant case $\a\neq2$: the LGC-method, whose first two stages are the phase linearization and the adapted Gabor frame discretization \cite[Section 4.2.2]{GL22}. In the resonant case $\a=2$: the \emph{relational} time-frequency analysis developed by the author in the study of the quadratic and of the polynomial Carleson operators \cite{Lie09}, \cite{Lie20}, implemented here through the quadratic wave-packets \eqref{propwave}.
\item \textsf{Tiles and localization of a chirp.} For a fixed pair $(j,m)$ the LGC tiles are area one \emph{rectangles} of size $2^{-j-\frac m2}\times2^{j+\frac m2}$, on which the phase is linear up to an error of size $O(1)$; a quadratic chirp living over an interval of length $2^{-j}$ is thus captured by $\approx2^{\frac m2}$ rectangles arranged along the graph of the derivative of its phase, a region of area $2^{\frac m2}$. In the present paper the tiles are area one \emph{parallelograms} of length $2^{-j}$, height $2^{j}$ and slope $-l\,2^{j+m}$: the phase is kept quadratic, and the chirp is captured by \emph{one} tile, a region of area \emph{one}.
\item \textsf{Heisenberg principle.} In the first case it is interpreted \emph{per se}, by means of rectangles, and the area one localization of the chirp is lost by the factor $2^{\frac m2}$. In the second case it is preserved in a \emph{relational} form: the optimal localization holds relative to the central line of the tile. These are precisely the tiles adapted to the quadratic modulation quasi-invariance described by the Heuristic.
\item \textsf{Summation over $m$.} For $\a\neq2$ the above loss is affordable, because the summation over $m$ is performed by a \emph{decaying} estimate: the LGC-discretization yields the $m$-decaying bound \cite[Proposition 4.2]{GL22}, which only needs to be interpolated with bounds having no decay in $m$; the latter are derived from the positive model \cite[(4.134)]{GL22}, in which the first two inputs are localized in the \emph{same} frequency band. For $\a=2$ no decay in $m$ is available \cite[Section 9.2]{GL22}, so that there is nothing to interpolate with: the positive model must perform the whole summation by itself. The raw model is the analogue of \cite[(4.134)]{GL22}---its first two tiles are neighbors, see \textsf{(T5)}---and, as shown in Sections \ref{achieves} and \ref{fails}, this is enough along the families of pieces having one spatial scale per frequency annulus, but not for the summation over the scales sharing a frequency annulus. This is why \textsf{(T5)} has to be replaced by a separation.
\end{itemize}
\end{observation}

\subsection{The strength of the raw model: one spatial scale per frequency annulus}\label{achieves}

The raw model is bounded at each single scale and, more generally, along any family of pieces having \emph{one spatial scale per frequency annulus}. The mechanism is elementary and uses no cancellation: an $L^1$ weighted average in one slot and local $L^2$ norms in the other two. Since the same mechanism will control all the remainders produced in this paper, we formulate it in a general form.

\begin{proposition}[\textsf{One-scale estimate}]\label{onescaleprop} Let $I\subseteq\R$ be an interval, $U\subseteq\R$ a measurable set, and let $X_1,X_2,X_3:I\times U\to 5I$ be three (argument) functions with the following \emph{transversality} property: there exist $\nu\in\N$, $c>0$ and a partition of $U$ into at most $\nu$ intervals such that, on each of them, each of the three maps $(x,t)\mapsto(X_i(x,t),X_k(x,t))$, $1\leq i<k\leq3$, is injective and of class $C^1$, with Jacobian of modulus at least $c$. Then, for any permutation $\{i_0,i_1,i_2\}$ of $\{1,2,3\}$,
\begin{equation}\label{onescalebd}
\iint_{I\times U}\prod_{i=1}^3\big|F_i\big(X_i(x,t)\big)\big|\,dt\,dx\leq\frac{\nu}{c}\,\|F_{i_0}\|_{L^1(5I)}\,\|F_{i_1}\|_{L^2(5I)}\,\|F_{i_2}\|_{L^2(5I)}\,.
\end{equation}
\end{proposition}

\begin{proof} By Cauchy--Schwarz with respect to the measure $|F_{i_0}(X_{i_0})|\,dt\,dx$, the left hand side of \eqref{onescalebd} is bounded by the geometric mean of the two expressions $\iint|F_{i_0}(X_{i_0})|\,|F_{i_k}(X_{i_k})|^2\,dt\,dx$, $k\in\{1,2\}$; on each of the $\nu$ pieces of $U$ the change of variables $(x,t)\mapsto(X_{i_0},X_{i_k})$ bounds such an expression by $\frac1c\,\|F_{i_0}\|_{L^1(5I)}\,\|F_{i_k}\|^2_{L^2(5I)}$.
\end{proof}

In our applications the functions $X_1,X_2,X_3$ are the arguments of the three inputs of a piece of our form: for $a=1$,
\begin{equation}\label{positions}
X_1=x-t\,,\qquad X_2=x+t+\tau(t)\,,\qquad X_3=x\,,\qquad |t|\leq c_0\,,
\end{equation}
with $c_0$ a small absolute constant and with $\tau(t)=t^2$ or a piecewise smooth perturbation of it (see Section \ref{onescale}). The three Jacobians are $1$, $1+\tau'$ and $2+\tau'$, with $|\tau'(t)|=2|t|\leq\frac12$; for a general $a$ they become $1$, $a+\tau'$, $1+a+\tau'$, which is where the conditions $a\notin\{0,-1\}$ are used (the constant $c_0$ and the enlargement $5I$ then depend on $a$).

\begin{lemma}[\textsf{Summation of the one-scale terms}]\label{onescalesum} Let $\mathcal{N}\subseteq\N$ and assume that to each $n\in\mathcal{N}$ we associate \emph{one} spatial scale $2^{-j_n}$, $j_n\in\Z$, with $2^{-n}\leq 2^{-j_n}\leq c_0$, and a positive form
\begin{equation}\label{onescaleform}
\L^{+}_n(F_1,F_2,F_3):=\iint_{\R^2}|F_1(x-t)|\,|F_2(X_{2,n}(x,t))|\,|F_3(x)|\,K_n(x,t)\,dt\,dx\,,
\end{equation}
where $0\leq K_n(x,t)\leq 2^{j_n}\big(1+2^{j_n}|t|\big)^{-M}\mathbf{1}_{\{|t|\leq c_0\}}$ and where, for every $R\geq1$, the argument functions $(x-t,X_{2,n}(x,t),x)$ restricted to $\{|t|\leq R\,2^{-j_n}\}$ satisfy $|X_{2,n}(x,t)-x|\leq2R\,2^{-j_n}$ and the transversality property of Proposition \ref{onescaleprop} with $c$ independent of $n,R$ and with $\nu\lesssim R^{C}$. Then, if $M$ is large enough, the form
$$(f_1,f_2,f_3)\mapsto\sum_{n\in\mathcal{N}}\L^{+}_n\big((f_1)_n,(f_2)_n,(f_3)_n\big)\,,$$
with $(f_i)_n$ the annular pieces in \eqref{annproj}, is of restricted type $\vec\a$ for every $\vec\a\in\mathcal{R}_s$, $s\in\{1,2,3\}$, with the major subset \eqref{majorsubset} and with constants depending only on $\vec\a$, $c$, $C$ and $M$.
\end{lemma}

\begin{proof} Fix $n$ and $R=2^k$, $k\geq0$, and consider the part of \eqref{onescaleform} with $|t|\leq2^{-j_n}$ if $k=0$, and with $\frac R2\,2^{-j_n}<|t|\leq R\,2^{-j_n}$ if $k\geq1$, on which $K_n\lesssim 2^{j_n}R^{-M}$. Splitting $\R$ into the dyadic intervals $I$ of length $R\,2^{-j_n}$ and applying Proposition \ref{onescaleprop} on each of them we get, for any choice of the $L^1$ slot $i_0$,
\begin{equation}\label{onescaleloc}
\L^{+}_n(F_1,F_2,F_3)\lesssim\sum_{R}R^{C+1-M}\sum_{|I|=R2^{-j_n}}\Av_D(F_{i_0})(I)\,\|F_{i_1}\|_{L^2(5I)}\,\|F_{i_2}\|_{L^2(5I)}\,.
\end{equation}
This bound, valid for each interval $I$ and each $i_0$ separately, is the exact analogue of \eqref{threecrude}---with $\Av_D((f_i)_n)(I)\lesssim_D\Av_D(f_i)(I)$, since $|I|\geq2^{-n}$---and from here we proceed as in the proof of Proposition \ref{LiRWT}. The only new point is the Plancherel step: since to each $n$ there corresponds only one scale, the bounded overlap of the intervals $5I$ and \eqref{annplanch} give $\sum_{n\in\mathcal{N}}\sum_{|I|=R2^{-j_n}}\|(f_i)_n\|^2_{L^2(5I)}\lesssim\sum_{n}\|(f_i)_n\|_2^2\lesssim|E_i|$.
\end{proof}

We stress that in Lemma \ref{onescalesum} the spatial scale is a \emph{function} of the frequency annulus, but otherwise arbitrary: the frequency annuli are orthogonal, the spatial scales are not.

\subsection{The weakness of the raw model: the scales sharing a frequency annulus}\label{fails}

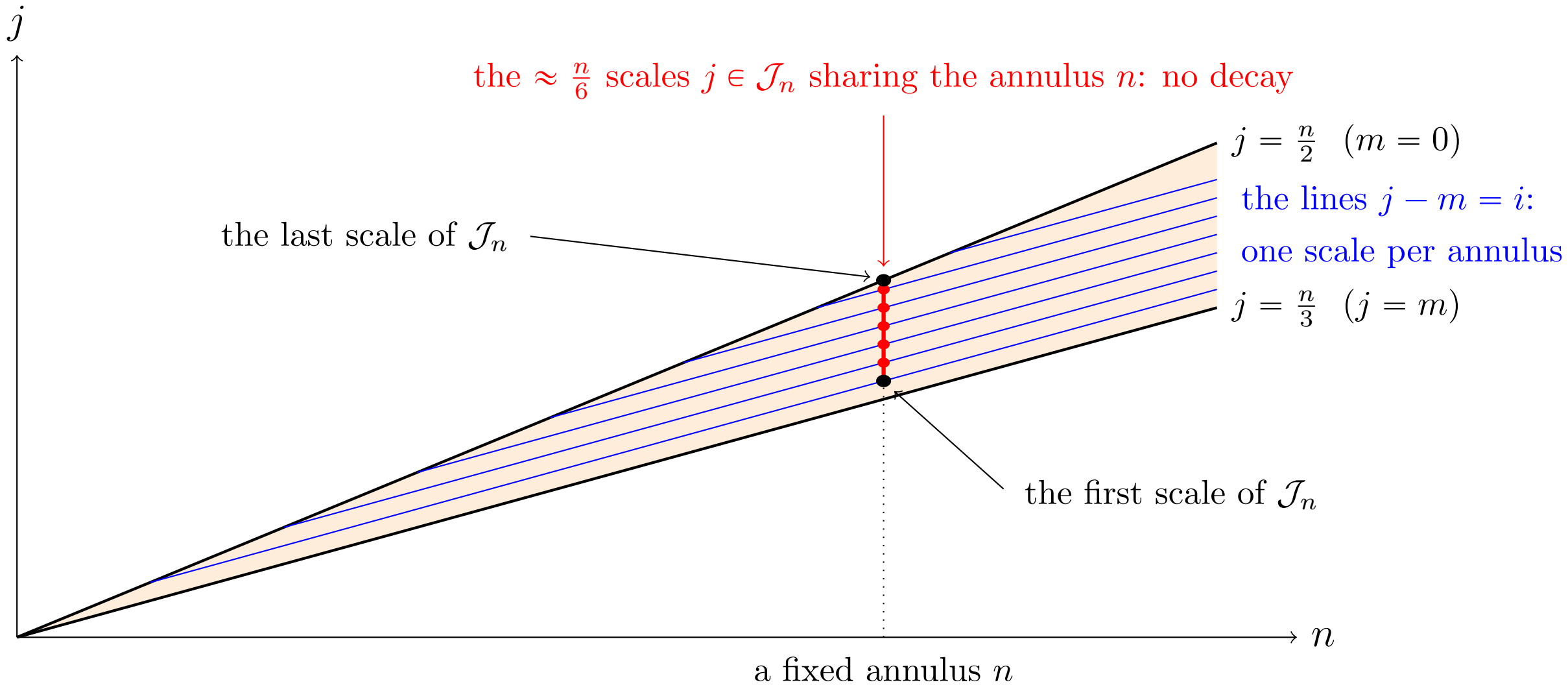
\begin{figure}[H]
\centering
\begin{tikzpicture}[xscale=0.68,yscale=0.56]
\fill[orange!14] (0,0)--(18,9)--(18,6)--cycle;
\draw[->] (0,0)--(19.2,0) node[right]{$n$};
\draw[->] (0,0)--(0,10.6) node[above]{$j$};
\draw[thick] (0,0)--(18,9) node[right]{\footnotesize $j=\frac n2$\ \ ($m=0$)};
\draw[thick] (0,0)--(18,6) node[right]{\footnotesize $j=\frac n3$\ \ ($j=m$)};
\foreach \i in {1,...,7}{\draw[blue] ({2*\i},{\i})--(18,{(18+\i)/3});}
\node[blue,anchor=west] at (18.15,7.95){\footnotesize the lines $j-m=i$:};
\node[blue,anchor=west] at (18.15,7.0){\footnotesize one scale per annulus};
\draw[red,very thick] (13,{14/3})--(13,6.5);
\foreach \i in {1,...,6}{\fill[red] (13,{(13+\i)/3}) circle (2.6pt);}
\fill[black] (13,{14/3}) circle (3.2pt); \fill[black] (13,6.5) circle (3.2pt);
\draw[dotted] (13,0)--(13,{14/3});
\node[anchor=north] at (13,-0.1){\footnotesize a fixed annulus $n$};
\node[red,anchor=south] at (13,9.55){\footnotesize the $\approx\frac n6$ scales $j\in\J_n$ sharing the annulus $n$: no decay};
\draw[->,red] (13,9.5)--(13,6.75);
\node[anchor=east] at (7.6,7.3){\footnotesize the last scale of $\J_n$};
\draw[->] (7.7,7.3)--(12.8,6.56);
\node[anchor=west] at (14.9,2.6){\footnotesize the first scale of $\J_n$};
\draw[->] (14.8,2.7)--(13.16,4.48);
\end{tikzpicture}
\caption{\small The hybrid pieces in the $(n,j)$-plane, $n=m+2j$ being the frequency annulus and $2^{-j}$ the spatial scale. Along each of the lines $j-m=i$ (blue) there is one spatial scale per frequency annulus, and both the form and the raw model are summable \emph{with the absolute values inside}, uniformly in $i$ (Observation \ref{onescaleobs}). What cannot be summed in this way is the transversal direction (red): each annulus $n$ carries the $\approx\frac n6$ spatial scales $j\in\J_n$, with no decay in $j-m$. The two black dots are the first and the last scale of $\J_n$, which produce the only new terms created by the first modification (Section \ref{annular}).}\label{figwedge}
\end{figure}

For the hybrid stationary component, Lemma \ref{onescalesum} has the following consequence, which measures precisely how far the raw model is from our goal (Figure \ref{figwedge}):

\begin{observation}[\textsf{The raw model is one logarithm away}]\label{onescaleobs} For a fixed $i\geq1$ the family $\{\L_{m+i,m}\}_{m\in\N}$ of the pieces of $\L^S_{H,+}$ with $j-m=i$ has one spatial scale per frequency annulus ($n=3j-i$); hence, by Lemma \ref{onescalesum}, it obeys the restricted type estimates of Theorem \ref{main1hybr} \emph{uniformly in $i$ and with all the absolute values inside}. The same is true for the part of the raw model \eqref{oldmodel} with $j-m=i$, since the quadratic wave-packets of a fixed scale obey a Bessel inequality (Lemma \ref{bessellemma} and \eqref{packetonescale}). Consequently, the raw model is bounded, with the correct exponents, along each of the lines $j-m=i$. However, when we unfreeze the summation in the $i$ parameter and if only the frequency annuli $n\leq n_0$ are retained, then, the same raw model is bounded with a loss of $\approx n_0$, \textit{i.e.} a logarithm of the top frequency. For the natural amplitudes the removal of this logarithmic loss in the raw model estimate is not possible---see \eqref{logloss} and the comments following it: no decay in $i=j-m$ is available.
\end{observation}

\figneeds{320pt}{figwedge}

Thus everything is reduced to the summation over the scales $j\in\J_n$ sharing the same frequency annulus. We now explain why the raw model cannot perform this summation and where exactly this failure originates.

\medskip
\noindent\textsf{The resonant chirps.} Fix $n$ and $\lambda\approx2^n$, and consider
\begin{equation}\label{reschirp}
f=g:=e^{i\lambda(x-\frac{x^2}{2})}\,\psi(2^{\frac n3}x)\,,\qquad h:=e^{2i\lambda(x-\frac{x^2}{2})}\,\psi(2^{\frac n3}x)\,,
\end{equation}
with $\psi$ a fixed smooth compactly supported bump equal to one on $[0,1]$: three chirps living on an interval of length $\approx2^{-\frac n3}$, which dominates all the spatial scales $2^{-j}$, $j\in\J_n$. By \eqref{introquad}, for $|x|\lesssim 2^{-\frac n3}$ and $|t|\approx2^{-j}$ with $j\in\J_n$ the phase of $f(x-t)\,g(x+t+t^2)\,\overline{h(x)}$ equals $-\lambda\big(xt^2+t^3+\frac{t^4}{2}\big)=O(1)$: the triple \eqref{reschirp} is \emph{resonant at all the scales of the annulus simultaneously}. The form and the raw model react differently to it:
\begin{itemize}
\item \emph{the form sees a cancellation}: since $\rho_j$ is odd, only the odd part in $t$ of $f(x-t)\,g(x+t+t^2)\,\overline{h(x)}$ contributes. The odd part of the above phase is $-\lambda t^3$, of size $\approx2^{n-3j}$, and the odd part of the product of the two translated bumps---a smooth function of $(2^{\frac n3}t,\,2^{\frac n3}t^2)$, even in $t$ when its second variable vanishes---is $O(2^{\frac{2n}{3}}|t|^3)$, which is smaller. Hence the signed integral at the scale $j$ is $O\big(2^{-\frac n3}\,2^{n-3j}\big)$ and the sum over $j\in\J_n$ is $O(2^{-\frac n3})$, where $2^{-\frac n3}\approx\|f\|_2\,\|g\|_2\,\|h\|_\infty$;
\item \emph{the raw model sees no cancellation}: at each scale $j\in\J_n$ and over each interval of length $2^{-j}$ inside the support of the bump, the three wave-packets whose central lines follow the graphs of the derivatives of the phases of the three chirps have coefficients of size $\approx2^{-\frac j2}$ and, since $f=g$, the first two of the corresponding tiles are neighbors; hence each scale contributes with $\approx2^{j-\frac n3}\cdot2^{\frac j2}\cdot2^{-\frac{3j}{2}}=2^{-\frac n3}$, and therefore (heuristically)
\begin{equation}\label{logloss}
\L^{raw}(f,g,h)\gtrsim\#\J_n\cdot\|f\|_2\,\|g\|_2\,\|h\|_\infty\approx n\,\|f\|_2\,\|g\|_2\,\|h\|_\infty\,.
\end{equation}
\end{itemize}
Thus the raw model is not absolutely summable. Moreover, the relation \eqref{logloss} can be made rigorous, so that the logarithmic loss in Observation \ref{onescaleobs} is \emph{optimal} for the raw model. Briefly: one takes $\lambda=\alpha2^n$ with $\alpha>0$ fixed and $\phi(\alpha)\neq0$, so that at the scale $2^{-n}$ of the projections \eqref{annproj} the three chirps are essentially pure frequencies and, on the intervals below, $f_n$, $g_n$, $h_n$ coincide with $f$, $\phi(\alpha)\,g$, $h$ up to $o(1)$ as $n\to\infty$. One retains only the scales $j\in\J_n$ with $j-m\geq C$ and the intervals $I=[r2^{-j},(r+1)2^{-j})\subseteq[0,c\,2^{-\frac n3}]$, with $C$ large and $c$ small, and for each of them the admissible triple of tiles whose central lines are closest, at $x_r=r2^{-j}$, to the graphs of the derivatives of the three phases ($l=\lfloor\lambda(1-x_r)2^{-(j+m)}\rfloor$, and $u$ the integer in \eqref{rlu} closest to $2^{-j}\lambda(1-x_r)+l\,2^mx_r$). A Taylor expansion at $x_r$ shows that, in the variable $y=2^jx-r$, the phase of each input against its wave-packet is, up to a constant, $\theta y+O\big((c+2^{-C})\,y^2\big)$ with $|\theta|\leq3$; hence each of the three coefficients has modulus $\gtrsim2^{-\frac j2}$, provided that the amplitude $\v$ satisfies $|\hat\v|\gtrsim1$ on $[-3,3]$. Summing over the $\approx c\,2^{j-\frac n3}$ intervals and over the $\approx\frac n6$ scales one obtains \eqref{logloss}.

\figneeds{414pt}{figdirfinal}
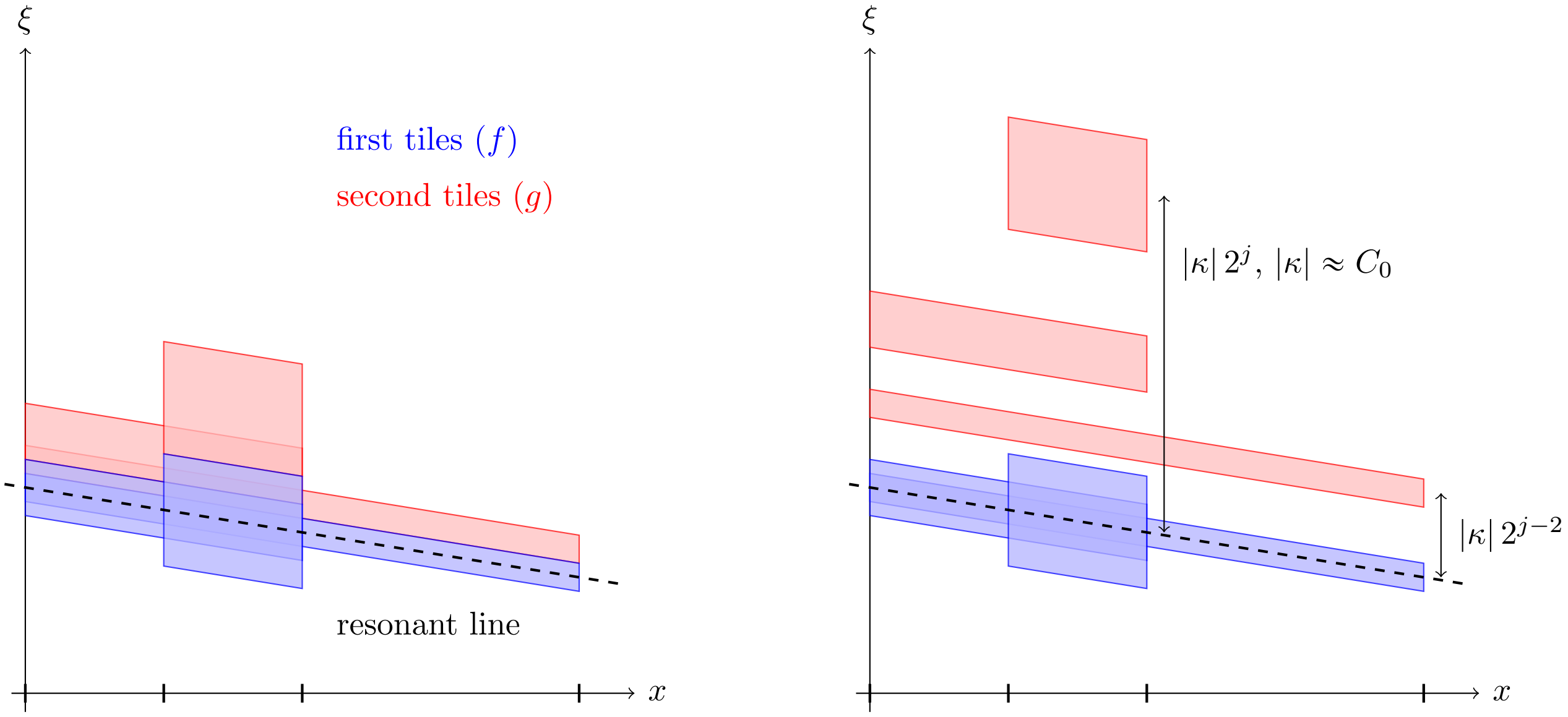
\begin{figure}[H]
\centering
\begin{tikzpicture}[xscale=0.74,yscale=1.0]
\begin{scope}
\draw[->] (-0.2,0)--(8.8,0) node[right]{\footnotesize $x$};
\draw[->] (0,-0.2)--(0,6.9) node[above]{\footnotesize $\xi$};
\fill[red!25,draw=red,opacity=0.75] (0,2.35)--(8,1.39)--(8,1.69)--(0,2.65)--cycle;
\fill[red!25,draw=red,opacity=0.75] (0,2.5)--(4,2.02)--(4,2.62)--(0,3.1)--cycle;
\fill[red!25,draw=red,opacity=0.75] (2,2.56)--(4,2.32)--(4,3.52)--(2,3.76)--cycle;
\fill[blue!30,draw=blue,opacity=0.75] (0,2.05)--(8,1.09)--(8,1.39)--(0,2.35)--cycle;
\fill[blue!30,draw=blue,opacity=0.75] (0,1.9)--(4,1.42)--(4,2.02)--(0,2.5)--cycle;
\fill[blue!30,draw=blue,opacity=0.75] (2,1.36)--(4,1.12)--(4,2.32)--(2,2.56)--cycle;
\draw[dashed,thick] (-0.3,2.236)--(8.6,1.168);
\node[anchor=west] at (4.3,0.75){\footnotesize resonant line};
\draw[thick] (0,-0.1)--(0,0.1); \draw[thick] (2,-0.1)--(2,0.1); \draw[thick] (4,-0.1)--(4,0.1); \draw[thick] (8,-0.1)--(8,0.1);
\node[blue,anchor=west] at (4.3,5.9){\footnotesize first tiles ($f$)};
\node[red,anchor=west] at (4.3,5.3){\footnotesize second tiles ($g$)};
\node at (4.2,-0.9){\small (a) the raw model: neighboring tiles};
\end{scope}
\begin{scope}[xshift=12.2cm]
\draw[->] (-0.2,0)--(8.8,0) node[right]{\footnotesize $x$};
\draw[->] (0,-0.2)--(0,6.9) node[above]{\footnotesize $\xi$};
\fill[red!25,draw=red,opacity=0.75] (0,2.95)--(8,1.99)--(8,2.29)--(0,3.25)--cycle;
\fill[red!25,draw=red,opacity=0.75] (0,3.7)--(4,3.22)--(4,3.82)--(0,4.3)--cycle;
\fill[red!25,draw=red,opacity=0.75] (2,4.96)--(4,4.72)--(4,5.92)--(2,6.16)--cycle;
\fill[blue!30,draw=blue,opacity=0.75] (0,2.05)--(8,1.09)--(8,1.39)--(0,2.35)--cycle;
\fill[blue!30,draw=blue,opacity=0.75] (0,1.9)--(4,1.42)--(4,2.02)--(0,2.5)--cycle;
\fill[blue!30,draw=blue,opacity=0.75] (2,1.36)--(4,1.12)--(4,2.32)--(2,2.56)--cycle;
\draw[dashed,thick] (-0.3,2.236)--(8.6,1.168);
\draw[<->] (4.25,1.72)--(4.25,5.32); \node[anchor=west] at (4.3,4.6){\footnotesize $|\kappa|\,2^{j}$, $|\kappa|\approx C_0$};
\draw[<->] (8.25,1.24)--(8.25,2.14); \node[anchor=west] at (8.3,1.7){\footnotesize $|\kappa|\,2^{j-2}$};
\draw[thick] (0,-0.1)--(0,0.1); \draw[thick] (2,-0.1)--(2,0.1); \draw[thick] (4,-0.1)--(4,0.1); \draw[thick] (8,-0.1)--(8,0.1);
\node at (4.2,-0.9){\small (b) the refined model: separated tiles};
\end{scope}
\end{tikzpicture}
\caption{\small How the tiles are organized along a line of the time-frequency plane (three consecutive scales over nested intervals are displayed; the tiles are parallelograms of area one, of height $2^j$ over an interval of length $2^{-j}$). (a) In the raw model the second tile of a triple is a neighbor of the first one at \emph{every} scale (here the neighbor above it, a representative allowed by \textsf{(T5)}): the second tiles of the different scales overlap, exactly as the first ones do, and a pair of chirps living on the dashed line is seen by all the $\approx\frac n6$ scales of the annulus; this produces the logarithmic loss \eqref{logloss}. (b) In the refined model the second tile sits at the distance $|\kappa|2^j$, $|\kappa|\approx C_0$, from the first one; since the height $2^j$ changes with the scale, the second tiles of the different scales no longer accumulate around a common line. This is the rank one lacunarity of the bilinear Hilbert transform theory. The third tiles (not displayed) behave like the second ones.}\label{figdirfinal}
\end{figure}

\medskip
\noindent\textsf{The diagnosis.} In the raw model the first two tiles of a triple are neighbors \emph{at every scale}; thus, along a line of the time-frequency plane, the tiles of the first slot \emph{and} those of the second slot of all the scales $j\in\J_n$ are stacked around the same line (Figure \ref{figdirfinal} (a)). In the language of the bilinear Hilbert transform theory, the raw model organizes its triples in trees that are \emph{overlapping in all three slots}: there is no orthogonality between the scales, and their contributions simply add up. For the classical bilinear Hilbert transform the summation over the scales is possible because the symbol $\sgn(\xi-\eta)$ is decomposed into Whitney squares relative to the singular line $\xi=\eta$: at the scale $2^j$ the two input frequencies are \emph{separated} by $\approx 2^j$, and this separation---the rank one \emph{lacunarity} of \cite{LT97}, \cite{LT99}, \cite{MTT02}---makes any tree overlapping in one slot lacunary in the other two. In our setting the decomposition \eqref{1overt} is performed on the \emph{kernel} side, and the pieces $\rho_j$ carry the information that the two input frequencies are different only in the weak form of a \emph{cancellation}: the symbol $\hat\rho\big(2^{-j}(\xi-\eta)\big)$ vanishes on the line $\xi=\eta$, yet it is not supported away from it. A positive model can exploit the \emph{support} of a symbol but not its cancellation. Therefore, the principle behind our approach is that \emph{the quadratic computation \eqref{keydeclnl3} is enough; what has to change is the place where the separation is imposed: in the signed kernel, before taking absolute values}. This requires two modifications, both of them minimal in the sense that the tiles, the wave-packets and the admissibility of the raw model are left untouched.

\subsection{The first modification: the separation is placed in the signed kernel}\label{annular}

The remedy is to \emph{re-sum} the dyadic pieces of the Hilbert kernel in such a way that the separation becomes a property of the \emph{support} of the symbol of each piece, while keeping the spatial localization at the scale $2^{-j}$. This is possible because the kernel $\frac1t$ is homogeneous: it has many dyadic decompositions, and we choose one whose generator has its Fourier transform supported in a large annulus. We use the large constant $C_0$ also as \emph{separation constant}.

\begin{lemma}\label{annkernel} There exists an odd, real valued $\sigma\in\s(\R)$ with
\begin{equation}\label{sigmasupp}
\supp\hat{\sigma}\subseteq\{C_0\leq|\zeta|\leq4C_0\}\qquad\textrm{and}\qquad \sum_{j\in\Z}\sigma_j(t)=\pv\frac{1}{t}\,,\qquad \sigma_j(t):=2^j\sigma(2^jt)\,.
\end{equation}
Moreover, setting $\delta:=\rho-\sigma$, the function
\begin{equation}\label{Ddef}
D(t):=\sum_{s\geq0}2^s\delta(2^st)=-\sum_{s<0}2^s\delta(2^st)\qquad (t\neq0)
\end{equation}
is odd, smooth on $\R$, with Schwartz decay at infinity, and for any integers $j_1\leq j_2$ one has the telescoping identity
\begin{equation}\label{telescoping}
\sum_{j=j_1}^{j_2}\big(\rho_j-\sigma_j\big)=D_{j_1}-D_{j_2+1}\,,\qquad D_j(t):=2^jD(2^jt)\,.
\end{equation}
\end{lemma}

\begin{proof} Let $\Theta\in C_0^\infty(\R)$ be even, with $\Theta=1$ on $\{|\zeta|\leq C_0\}$ and $\supp\Theta\subseteq\{|\zeta|\leq2C_0\}$, and define
$$\hat{\sigma}(\zeta):=-i\pi\,\sgn(\zeta)\,\Big[\Theta\Big(\frac{\zeta}{2}\Big)-\Theta(\zeta)\Big]\,.$$
Since $\sgn$ is constant on each component of the support of the bracket, $\hat{\sigma}\in C_0^\infty(\R)$ is odd and purely imaginary, hence $\sigma$ is a real, odd Schwartz function, and \eqref{sigmasupp} holds since $\sum_{j\in\Z}\hat{\sigma}(2^{-j}\zeta)=-i\pi\sgn(\zeta)\sum_{j}\big[\Theta(2^{-j-1}\zeta)-\Theta(2^{-j}\zeta)\big]=-i\pi\sgn(\zeta)$ for $\zeta\neq0$, which is the Fourier transform of $\pv\frac1t$. Next, $\sum_{j\in\Z}\delta_j(t)=0$ for $t\neq0$, which gives the two expressions in \eqref{Ddef}. The first expression exhibits the Schwartz decay of $D$ at infinity (for $|t|\geq1$ each term is $O(2^{s}(2^s|t|)^{-M})$), while the second one, being a sum of smooth terms whose $k$-th derivatives are $O(2^{s(k+1)})$, $s<0$, exhibits the smoothness of $D$ at zero. Finally, $\sum_{j=j_1}^{j_2}\delta_j=\sum_{s\geq j_1}\delta_s-\sum_{s\geq j_2+1}\delta_s$ and $\sum_{s\geq j}\delta_s(t)=\sum_{s\geq0}2^{j+s}\delta(2^{j+s}t)=D_j(t)$, which is \eqref{telescoping}.
\end{proof}

The piece $\sigma_j$ is still a kernel at the spatial scale $2^{-j}$---up to Schwartz tails---but its symbol $\hat\sigma\big(2^{-j}(\xi-\eta)\big)$ now lives where $C_0\leq 2^{-j}|\xi-\eta|\leq4C_0$, that is, where the two input frequencies are separated by $\approx C_0$ tile heights. Applying \eqref{telescoping} to the scales $j\in\J_n$ in \eqref{S+fhybn}---an interval of integers, which we may assume to be non-empty---we obtain, at fixed $n$,
\begin{equation}\label{sigmadec}
\L^{S}_{H,+,n}=\sum_{j\in\J_n}\L^{\sigma}_{j,m}\,+\,\L^{D}_{n}\,,
\end{equation}
where $\L^{\sigma}_{j,m}$ is defined as $\L_{j,m}$ in \eqref{S+fhyb} with $\sigma_j$ in place of $\rho_j$, while the \emph{endpoint term} is
\begin{equation}\label{endpoint}
\L^{D}_{n}(f,g,h):=\iint_{\R^2} f_{n}(x-t)\,g_{n}(x+t+t^2)\,\overline{h_{n}(x)}\,\big[D_{\min\J_n}(t)-D_{\max\J_n+1}(t)\big]\,dt\,dx\,.
\end{equation}
We notice that:
\begin{itemize}
\item \emph{the price of the first modification is of the type that the analysis of the raw model already controls}: the endpoint term is dominated by two positive single scale terms, living at the first and at the last spatial scale of the annulus, and Lemma \ref{onescalesum} applies (the telescoping is performed inside each frequency annulus, which is why we work with the product-annular convention);
\item \emph{the separation repairs the model}: with $\sigma_j$ in place of $\rho_j$, the correlation (iii) of Section \ref{direct} becomes $u_1-u=\kappa$ with $|\kappa|\approx C_0$, that is, the feature \textsf{(T5)} is replaced by a \emph{separation} of $\approx C_0$ tile heights between the first two tiles. Along a line of the time-frequency plane the second tiles of the scales $j\in\J_n$ now sit at the distances $\approx C_02^j$ from that line (Figure \ref{figdirfinal} (b)): since the height $2^j$ changes with the scale, they no longer accumulate around it. In particular, for the resonant triple \eqref{reschirp} the first two coefficients of a tri-tile can no longer be simultaneously large. This is the \emph{lacunarity} that provides the orthogonality between the scales.
\end{itemize}

\begin{observation}[\textsf{Two kernels: size of the separation}]\label{obssep} One cannot work with $\sigma$ from the very beginning: \emph{no generator} of a dyadic decomposition of $\frac1t$ has \emph{both}:
\begin{itemize}
\item a compact physical support---on which the analysis of the curvature is built, and 
\item a Fourier support away from zero---which is what a positive model needs. 
\end{itemize}
The telescoping identity \eqref{telescoping} lets us use each kernel where it is needed, at the sole price of the endpoint term \eqref{endpoint}. As for the size of the separation, what matters is \emph{its ratio to the frequency width of the wave-packets}: lacunarity requires the second packet to stay on a \emph{fixed side} of the first central line after all the uncertainties in the position of the tiles are accounted for (Lemma \ref{rankone}), so that the largeness of $C_0$ is a normalization, not an additional mechanism.
\end{observation}

\subsection{The second modification: the trade-off between spatial curvature and chirp modulation is made exact}\label{native}

We must make sure that the separation, now carried by the \emph{exact} Fourier support of $\hat\sigma\big(2^{-j}(\xi-\eta)\big)$, survives Step 1 of Section \ref{direct}. In the raw model the relation \eqref{dirfreeze} is only approximate: this is harmless for a positive model, but an approximate treatment of a \emph{signed} factor does not preserve the support of the symbol, and moreover the kernel $\sigma_j$, unlike $\rho_j$, is not supported in $\{|t|\approx 2^{-j}\}$. The remedy is to cut the bands by multipliers whose \emph{convolution kernels} are spatially compactly supported: the heuristic \eqref{dirfreeze} then becomes an identity.

Recall the Poisson summation formula: for any $F\in\s(\R)$ we have that 
$$\sum_{l\in\Z}F(u-l)=\sum_{s\in\Z}\hat{F}(2\pi s)e^{2\pi i su}\,.$$
Let now $0<\delta_0\leq\frac18$ be a small fixed number and let $\Phi\in\s(\R)$ be real and even with
\begin{equation}\label{varpi}
\supp\hat{\Phi}\subseteq(-\delta_0,\delta_0)\qquad\textrm{and}\qquad\hat{\Phi}=1\ \textrm{ on }\ (-\tfrac{\delta_0}{2},\tfrac{\delta_0}{2})\,.
\end{equation}
Since $\delta_0<2\pi$ the above implies the partition of unity
\begin{equation}\label{partition}
\sum_{l\in\Z}\Phi(u-l)=\hat{\Phi}(0)=1\qquad\forall\:u\in\R\,.
\end{equation}
At the curvature--modulation trade-off scale $2^{j+m}$ we define the \emph{band pieces} of $g$ by\footnote{Here and throughout the paper $D_x:=\frac{1}{i}\frac{d}{dx}$ and, for a bounded symbol $\mathfrak{m}$, we denote by $\mathfrak{m}(D_x)$ the Fourier multiplier operator defined by $\widehat{\mathfrak{m}(D_x)g}=\mathfrak{m}\,\hat{g}$.}
\begin{equation}\label{nativewin}
g_{j,l}:=\Phi\Big(\frac{D_x}{2^{j+m}}-l\Big)g_n\,,\qquad\textit{i.e.}\qquad \widehat{g_{j,l}}(\eta)=\Phi\Big(\frac{\eta}{2^{j+m}}-l\Big)\hat{g}_n(\eta)\,.
\end{equation}
Thus $g_n=\sum_{l\in\Z}g_{j,l}$, each $g_{j,l}$ is a smooth frequency localization of $g_n$ at the scale $2^{j+m}$ around the band center $l\,2^{j+m}$---the analogue of $g*\check{\phi}^{\,l}_{j+m}$ in \cite[(3.36)]{GL22}---and, in contrast with the bands $g^{\,l}$ of the raw model, the compact support now sits in the convolution kernel:
\begin{equation}\label{kernelwin}
g_{j,l}(x)=\int_{\R}2^{j+m}\,e^{i\,l\,2^{j+m}(x-y)}\,\check{\Phi}\big(2^{j+m}(x-y)\big)\,g_n(y)\,dy\,,\qquad \check{\Phi}(s):=\frac{1}{2\pi}\int_{\R}\Phi(v)e^{ivs}\,dv\,,
\end{equation}
with $\supp\check{\Phi}\subseteq[-\delta_0,\delta_0]$.
The following exact identity is the reason for this choice.

\begin{lemma}[\textsf{Exact argument curvature--chirp modulation identity}]\label{alias} For every $t,y\in\R$ one has
\begin{equation}\label{aliasid}
\sum_{l\in\Z}e^{i\,l\,2^{j+m}t^2}\,g_{j,l}(y)=\sum_{s\in\Z}\hat{\Phi}\big(2^{j+m}t^2+2\pi s\big)\,g_n\Big(y+t^2+\frac{2\pi s}{2^{j+m}}\Big)\,.
\end{equation}
Consequently:
\begin{itemize}
\item[(a)] if $2^{j+m}t^2\leq\frac{\delta_0}{2}$, \textit{i.e.} if $2^j|t|\leq\big(\frac{\delta_0}{2}\big)^{\frac12}2^{\frac{j-m}{2}}$, then the left hand side of \eqref{aliasid} is \emph{exactly} $g_n(y+t^2)$;

\item[(b)] for any $t$ there is at most one $s\in\Z$ with $\hat{\Phi}(2^{j+m}t^2+2\pi s)\neq0$, and for it the residual translation obeys $\big|t^2+\frac{2\pi s}{2^{j+m}}\big|\leq\frac{\delta_0}{2^{j+m}}\leq 2^{-j}$.
\end{itemize}
\end{lemma}

\begin{proof} The multiplier of the left hand side of \eqref{aliasid} is $\eta\mapsto\sum_le^{i\,l\,2^{j+m}t^2}\Phi\big(\frac{\eta}{2^{j+m}}-l\big)$. Dividing it by $e^{i\eta t^2}$ we obtain, with $v=\frac{\eta}{2^{j+m}}$, the function $\sum_{l}e^{-i(v-l)2^{j+m}t^2}\Phi(v-l)=\sum_lF(v-l)$ with $F(w):=e^{-i2^{j+m}t^2w}\Phi(w)$, which is periodic of period one in $v$. By Poisson summation, $\sum_lF(v-l)=\sum_s\hat{F}(2\pi s)e^{2\pi isv}$ and $\hat{F}(2\pi s)=\hat{\Phi}(2^{j+m}t^2+2\pi s)$. Hence
$$\sum_{l\in\Z}e^{i\,l\,2^{j+m}t^2}\Phi\Big(\frac{\eta}{2^{j+m}}-l\Big)=\sum_{s\in\Z}\hat{\Phi}\big(2^{j+m}t^2+2\pi s\big)\,e^{i\eta\left(t^2+\frac{2\pi s}{2^{j+m}}\right)}\,,$$
and \eqref{aliasid} follows by applying this to $\hat{g}_n(\eta)e^{i\eta y}$ and integrating in $\eta$. Items (a) and (b) follow from \eqref{varpi} since $\delta_0<\pi$.
\end{proof}

Item (a) is the rigorous form of the heuristic \eqref{dirfreeze}: on the range $|t|\lesssim 2^{-\frac{j+m}{2}}$---which contains the bulk $|t|\lesssim 2^{-j}$ of the kernel with a large margin when $j-m$ is large---the trade-off between the curvature in the argument of $g$ and the quadratic modulations at the band centers is an identity. Applying \eqref{aliasid} with $y=x+t$ inside $\L^{\sigma}_{j,m}$ we obtain the decomposition
\begin{equation}\label{frozen}
\L^{\sigma}_{j,m}=\sum_{l\in\Z}\L^{\sigma}_{j,m,l}\,+\,\L^{err}_{j,m}\,,\qquad \L^{\sigma}_{j,m,l}(f,g,h):=\iint_{\R^2} f_{n}(x-t)\,e^{i\,l\,2^{j+m}t^2}\,g_{j,l}(x+t)\,\overline{h_{n}(x)}\,\sigma_j(t)\,dt\,dx\,,
\end{equation}
where the \emph{linearization error} $\L^{err}_{j,m}$ is the form with kernel $\sigma_j(t)$ and inputs $f_n(x-t)$, $\overline{h_n(x)}$ and
$$g_n(x+t+t^2)-\sum_{s\in\Z}\hat{\Phi}\big(2^{j+m}t^2+2\pi s\big)\,g_n\Big(x+t+t^2+\frac{2\pi s}{2^{j+m}}\Big)\,,$$
which, by Lemma \ref{alias} (a), is supported in the region $2^j|t|\gtrsim 2^{\frac{j-m}{2}}$; there the Schwartz tails of $\sigma_j$ provide an arbitrary gain $2^{-M\frac{j-m}{2}}$. We call $\L^{\sigma}_{j,m,l}$ the \emph{linearized form}: the argument $x+t$ of its second input is linear in $t$, the curvature term $t^2$ having been exchanged, exactly, for the quadratic modulation $e^{i\,l\,2^{j+m}t^2}$ attached to the band center $l\,2^{j+m}$. Since $\supp\hat{g}_n\subseteq\{2^{n-2}\leq|\eta|\leq2^{n+2}\}$, only the bands with $l\sim2^j$ need to be kept in the main term, the complementary ones being negligible (Section \ref{onescale}).

\subsection{The price of the two modifications and the outcome}\label{onescale}

None of the remainders produced by the two modifications requires more than the single scale analysis of Section \ref{achieves} or Lemma \ref{negl}:
\begin{itemize}
\item \textsf{The tails in the physical variable.} The kernels $\sigma_j$ and $D_j$ are concentrated in $\{|t|\lesssim2^{-j}\}$ but, unlike $\rho_j$,
they are not compactly supported: they have Schwartz tails. However, their parts supported in $\{|t|\geq c_0\}$ are, together with all their moments, $O(2^{-Mj})$, hence the corresponding forms are as in Lemma \ref{negl}, at the frequency scale $2^{n+C}$ and with $\ep\lesssim2^{-Mj}$ (each normalized derivative of the multiplier costs at most $2^n\leq2^{3j}$). The same applies to the corresponding parts of the linearized forms $\sum_l\L^\sigma_{j,m,l}$, and hence of the linearization error. Since $\sum_n\sum_{j\in\J_n}2^{-Mj}<\infty$, these terms are negligible, and in what follows all the remainders are restricted to $\{|t|\leq c_0\}$.

\item \textsf{The tails in $l$.} For $l\not\sim2^j$ the linearized form $\L^\sigma_{j,m,l}$ has the multiplier
$$\Phi\Big(\frac{\eta}{2^{j+m}}-l\Big)\,\phi\Big(\frac{\eta}{2^n}\Big)\int_\R e^{-i(\xi-\eta)t}\,e^{i\,l\,2^{j+m}t^2}\,\sigma_j(t)\,dt\,,$$
times the cut-offs of the first and third inputs. Each normalized derivative costs at most $2^{j+m}\leq2^{2j}$, and the product of the first two factors, with its normalized derivatives of any fixed order, is $O_M((2^j+|l|)^{-M})$; thus, summing over $l\not\sim 2^j$, we obtain again a form as in Lemma \ref{negl} with $\ep\lesssim2^{-Mj}$.

\item \textsf{The endpoint term \eqref{endpoint}.} It is bounded by the sum of two forms as in \eqref{onescaleform}, with $j_n=\min\J_n$ and $j_n=\max\J_n+1$ respectively, and with the argument functions \eqref{positions}, $\tau(t)=t^2$; Lemma \ref{onescalesum} applies.
\item \textsf{The linearization error.} Fix $i:=j-m\geq1$; then $n=3j-i$, so that to each annulus there corresponds at most one scale. By Lemma \ref{alias}, on its support $\{2^j|t|\gtrsim2^{\frac{j-m}{2}}\}$ the linearization error is bounded by the sum of two forms as in \eqref{onescaleform}, with the kernels $2^{-Mi}\,2^{j}\big(1+2^j|t|\big)^{-M}$ and with the argument functions \eqref{positions}, where $\tau(t)=t^2$ or $\tau(t)=t^2+\frac{2\pi s(t)}{2^{j+m}}$, $s(t)$ being the unique index in Lemma \ref{alias} (b); here on $\{|t|\leq R\,2^{-j}\}$ there are $O(1+2^{-(j-m)}R^2)=O(R^2)$ values of the index $s$, and $|\tau'(t)|=2|t|$ on each of the intervals on which $s(\cdot)$ is constant. Lemma \ref{onescalesum} applies uniformly in $i$, and the factor $2^{-Mi}$ allows us to sum over $i\geq1$.
\end{itemize}
All the resulting restricted type estimates hold with the major subset \eqref{majorsubset}, and thus they may be added to those of the main term. Consequently, at each frequency annulus we have
\begin{equation}\label{outcome}
\L^S_{H,+,n}=\sum_{j\in\J_n}\ \sum_{l\sim2^j}\L^\sigma_{j,m,l}\ +\ \big\{\textrm{endpoint term}\,+\,\textrm{linearization errors}\,+\,\textrm{tails}\big\}\,,
\end{equation}
where the terms in the bracket have just been controlled. In Section \ref{model} we shall see that, after factoring out the quadratic chirps of Step 2, each linearized form $\L^\sigma_{j,m,l}$ is a ``flat'' bilinear Hilbert type form whose symbol $\hat\sigma\big(2^{-j}(\xi-\eta)\big)$ is supported at the distance $\approx C_02^j$ from the line $\xi=\eta$, and that Step 3 then produces the \emph{refined model} \eqref{mainrmonhybsep}. This model inherits from the raw one its wave-packets, its tiles and its admissibility, while the first two tiles of each of its tri-tiles are \emph{separated} by $\approx C_0$ tile heights; consequently its tiles organize into trees that are \emph{lacunary} in two of the three slots, which makes it \emph{absolutely summable} (Theorem \ref{mainmodel}). One point has no counterpart in the classical theory: the tiles of the different scales entering a tree have \emph{different slopes}, since the band centers $l\,2^{j+m}$ depend on $j$; this is addressed in Section \ref{tritiles}.

\section{Treatment of $\L^{S}_{H,+}$, II: the refined model---a quadratic wave-packet discretization with separation}\label{model}

Throughout this section we fix $n$, $j\in\J_n$ (hence $m=n-2j<j$) and $l\sim 2^j$, and we focus our attention on the linearized form $\L^{\sigma}_{j,m,l}$ in \eqref{frozen}. Our goal is to construct the \emph{refined model} announced in Section \ref{twomod}, that is, a quadratic wave-packet discretized model for it which follows the quadratic computation \eqref{keydeclnl3}, but now keeps track of the separation carried by $\sigma_j$. The main result of this section is:

\begin{proposition}[\textsf{The refined model: quadratic wave-packet discretization with separation}]\label{quaddecwvsep} Let $n\in\N$, $j\in\J_n$ and $m=n-2j$. Then the sum of the linearized forms admits the following discretized wave-packet model majorant:
\begin{equation}\label{quaddecsep}
\Big|\sum_{l\sim2^j}\L^{\sigma}_{j,m,l}(f,g,h)\Big|\lesssim \sum_{d\in\Z}\frac{C_M}{(1+|d|)^{M}}\sum_{\substack{\kappa\in\K\\l\sim2^j\\ r\in\Z}}\sum_{u\in U_{j,m}(r,l,d)} 2^{\frac{j}{2}}\,
\left|\left\langle f_n, \v_{r,u+\kappa,l}^{j,m} \right\rangle\right|\,
\left|\left\langle g_n, \psi_{r,u,l}^{j,m}\right\rangle\right|\,
\left|\left\langle h_n, \v_{r,2u+\kappa,2l}^{j,m} \right\rangle\right|\,,
\end{equation}
where here
\begin{itemize}
\item $\K:=\{\kappa\in\Z\,:\,C_0-3\leq|\kappa|\leq4C_0+3\}$ is the set of \emph{separation parameters} selected by the kernel $\sigma_j$;

\item the admissible intercepts form the set
\begin{equation}\label{rlud}
U_{j,m}(r,l,d):=\big(2^{m-j}lr+2^m(l+d)+[0,2^m)\big)\cap\Z\,,
\end{equation}
so that $U_{j,m}(r,l,0)$ is precisely the set of the intercepts allowed by the admissibility condition \eqref{rlu} of the raw model;

\item $\v^{j,m}_{r,u,l}$ is the quadratic wave-packet \eqref{propwave}, where $\v$ is a Schwartz function with $\supp\hat{\v}\subseteq\{|\zeta|\leq 8\}$, subject to the convention below;

\item for the second wave-packet we use $\psi^{j,m}_{r,u,l}:=(1+|d|)^M\tilde{\v}^{j,m}_{r,u,l}$ where here the \emph{modified} packet $\tilde{\v}^{j,m}_{r,u,l}:=\Phi\big(\frac{D_x}{2^{j+m}}-l\big)\v^{j,m}_{r,u,l}$ has the \emph{same} quadratic phase and the same physical interval, and a slightly modified amplitude $\v^{[P]}$ in place of $\v$---see Lemma \ref{modwin} below. 
\end{itemize}
Consequently, by \eqref{outcome}, at each annulus $n$ the form $\L^S_{H,+,n}$ is bounded by the sum over $j\in\J_n$ of the right hand side of \eqref{quaddecsep}, up to the remainders controlled in Section \ref{onescale}.
\end{proposition}

\noindent\textsf{Convention (the bounded family of amplitudes).} We refer to the function $\v$ in \eqref{propwave} as the \emph{amplitude} of the wave-packet. In \eqref{quaddecsep}, and in all the models below, the amplitude is allowed to depend on the tile and on a set of auxiliary parameters produced by the discretization below (Fourier and spatial translation indices, and the sampling parameters $\vartheta\in[0,1]^3$ of \eqref{sampled}), in such a way that $\supp\hat\v\subseteq\{|\zeta|\leq8\}$ and that every Schwartz seminorm of $\v$ is bounded, uniformly in $\vartheta$, by a fixed power of the translation indices; the right hand side of \eqref{quaddecsep} is then summed against rapidly decaying weights in these indices and averaged over $\vartheta$. Since all the estimates that follow depend only on finitely many Schwartz seminorms of the amplitudes, they are uniform in these parameters up to a polynomial loss that is absorbed by the above weights; for this reason we do not display them.

\subsection{The quadratic calculation, with separation}\label{dechirp}

Put
\begin{equation}\label{ql}
q_l(x):=-l\,2^{j+m-1}x^2\,,
\end{equation}
and notice that $q_l$ is \emph{exactly} the quadratic phase of the packets $\v^{j,m}_{r,u,l}$ in \eqref{propwave}, while $q_{2l}=2q_l$ is the quadratic phase of $\v^{j,m}_{r,u,2l}$. The quadratic identity
\begin{equation}\label{quadid}
q_l(x-t)+q_l(x+t)-2q_l(x)=-l\,2^{j+m}t^2
\end{equation}
is the content of the nonlinear phase computation \eqref{keydeclnl3} once the curvature term has been traded for the quadratic modulation $e^{i\,l\,2^{j+m}t^2}$: there are no higher order terms. Define the three \emph{modulated inputs}
\begin{equation}\label{dechirped}
F_l:=e^{-iq_l}f_n\,,\qquad G_l:=e^{-iq_l}g_{j,l}\,,\qquad H_l:=e^{-2iq_l}h_n\,.
\end{equation}
By \eqref{quadid}, $e^{i\,l\,2^{j+m}t^2}=e^{-iq_l(x-t)}e^{-iq_l(x+t)}e^{2iq_l(x)}$, and hence the linearized form becomes the \emph{flat} form
\begin{equation}\label{flat}
\L^{\sigma}_{j,m,l}(f,g,h)=\iint_{\R^2}F_l(x-t)\,G_l(x+t)\,\overline{H_l(x)}\,\sigma_j(t)\,dt\,dx=\iint_{\R^2}\hat{F}_l(\xi)\,\hat{G}_l(\eta)\,\overline{\hat{H}_l(\xi+\eta)}\,\hat{\sigma}\big(2^{-j}(\xi-\eta)\big)\,d\xi\,d\eta\,.
\end{equation}
The three quadratic factors have been removed and what is left is the flat annular kernel $\sigma_j$ acting on the modulated inputs. By \eqref{sigmasupp} the multiplier of \eqref{flat} is supported in the strip
\begin{equation}\label{strip}
\mathcal{S}_j:=\Big\{(\xi,\eta)\in\R^2\,:\,C_0\leq 2^{-j}|\xi-\eta|\leq4C_0\Big\}\,,
\end{equation}
that is, where \emph{the difference of the two intercepts has size $\approx C_02^j$}: \eqref{strip} is a separation condition between the (parallel) central lines of the first two packets (Figure \ref{figstrip}).

\figneeds{377pt}{figstrip}
\begin{figure}[H]
\centering
\begin{tikzpicture}[xscale=0.9,yscale=2.1]
\draw[->] (-4.8,0)--(4.8,0) node[right] {$\zeta$};
\fill[gray!45] (0,0) -- plot[domain=0:1.7,samples=40] (\x,{1.9*\x*exp(-2.2*\x*\x)}) -- (1.7,0) -- cycle;
\fill[gray!45] (0,0) -- plot[domain=0:1.7,samples=40] (-\x,{1.9*\x*exp(-2.2*\x*\x)}) -- (-1.7,0) -- cycle;
\node[above] at (0,0.58) {\footnotesize $|\hat\rho|$};
\fill[blue!35] (1.5,-0.3) rectangle (4.4,-0.12); \fill[blue!35] (-4.4,-0.3) rectangle (-1.5,-0.12);
\node[below] at (3,-0.3) {\footnotesize $\supp\hat\sigma$};
\draw (1.5,-0.08)--(1.5,0.08) node[above] {\footnotesize $C_0$}; \draw (4.4,-0.08)--(4.4,0.08) node[above]{\footnotesize $4C_0$};
\node at (0,-1.5) {\small (a) the two dyadic decompositions of $\pv\frac1t$};
\end{tikzpicture}
\hfill
\begin{tikzpicture}[scale=0.78]
\draw[->] (0,0)--(8.6,0) node[right]{$\xi$};
\draw[->] (0,0)--(0,8.6) node[above]{$\eta$};
\draw[dashed] (0,0)--(8.3,8.3) node[right]{\footnotesize $\xi=\eta$};
\foreach \k in {0,...,6}{ \draw[gray,fill=gray!35] (\k+1,\k) rectangle (\k+2,\k+1); \draw[gray,fill=gray!35] (\k,\k+1) rectangle (\k+1,\k+2);}
\fill[blue!15,opacity=0.8] (3,0)--(8,5)--(8,3)--(5,0)--cycle;
\fill[blue!15,opacity=0.8] (0,3)--(5,8)--(3,8)--(0,5)--cycle;
\foreach \k in {0,...,4}{ \draw[blue,thick] (\k+3,\k) rectangle (\k+4,\k+1); \draw[blue,thick] (\k,\k+3) rectangle (\k+1,\k+4);}
\draw[<->] (7.4,4.4)--(7.4,7.4); \node[right] at (7.4,5.5){\footnotesize $\approx C_02^j$};
\draw[<->] (0.5,5.1)--(0.5,6.0); \node[right] at (0.55,5.55){\footnotesize $2^j$};
\node at (4.3,-1.3) {\small (b) the strip $\mathcal S_j$ and its Whitney squares};
\end{tikzpicture}
\caption{\small The separation is placed in the signed kernel. (a) On the Fourier side $\hat\rho$ is concentrated near the origin---where it vanishes, $\rho$ being odd---while $\hat\sigma$ is supported in the large annulus $\{C_0\leq|\zeta|\leq4C_0\}$; both families $\{\rho_j\}$, $\{\sigma_j\}$ sum to $\pv\frac1t$. (b) In the $(\xi,\eta)$-plane of the frequencies of the first two modulated inputs, the multiplier $\hat\rho(2^{-j}(\xi-\eta))$ is concentrated on the squares near the diagonal (gray; these are the neighboring tiles of the raw model), while $\hat\sigma(2^{-j}(\xi-\eta))$ lives on the strip $\mathcal S_j$, covered by Whitney squares of side $2^j$ (blue) at distance $\approx C_0$ tile heights from the diagonal. The band cut-off $\Phi(\frac{\eta}{2^{j+m}}-l)$ only displaces the intercepts by $O(\delta_0 2^j)$ and does not close the gap.}\label{figstrip}
\end{figure}

\subsection{Whitney squares and the product of three projections}\label{whitney}

Choose the cutoffs $\psi,\tilde\psi,\tilde\psi_3$ below real valued. Let $\psi\in C_0^\infty(\R)$ with $\supp\psi\subseteq[-1,2]$ and $\sum_{k\in\Z}\psi(\zeta-k)=1$, and let $\tilde{\psi}\in C_0^\infty(\R)$, $\supp\tilde\psi\subseteq[-2,3]$, with $\tilde{\psi}=1$ on $[-1,2]$. Cover the strip $\mathcal{S}_j$ by the squares $2^j\big([u_1,u_1+1)\times[u,u+1)\big)$, $u_1,u\in\Z$, of side $2^j$: if $\supp\psi(\frac{\xi}{2^j}-u_1)\psi(\frac{\eta}{2^j}-u)\cap\mathcal{S}_j\neq\emptyset$ then $u_1-u=:\kappa\in\K$. Writing
\begin{equation}\label{mu}
m_{u_1,u}(\xi,\eta):=\hat{\sigma}\big(2^{-j}(\xi-\eta)\big)\,\psi\Big(\frac{\xi}{2^j}-u_1\Big)\psi\Big(\frac{\eta}{2^j}-u\Big)\,,
\end{equation}
we have $\hat{\sigma}(2^{-j}(\xi-\eta))=\sum_{u\in\Z}\sum_{\kappa\in\K}m_{u+\kappa,u}(\xi,\eta)$. Now $m_{u_1,u}$ is a smooth function of $(\frac{\xi}{2^j}-u_1,\frac{\eta}{2^j}-u)$ supported in $[-1,2]^2$ with derivative bounds uniform in $(u_1,u)$; expanding it in Fourier series on $[-2,3]^2$ we obtain
\begin{equation}\label{fourierexp}
m_{u_1,u}(\xi,\eta)=\sum_{k=(k_1,k_2)\in\Z^2}c_{k}\,e^{\frac{2\pi i}{5}\left(k_1\frac{\xi}{2^j}+k_2\frac{\eta}{2^j}\right)}\,\tilde{\psi}\Big(\frac{\xi}{2^j}-u_1\Big)\tilde{\psi}\Big(\frac{\eta}{2^j}-u\Big)\,,\qquad |c_{k}|\lesssim_M(1+|k|)^{-M}\,,
\end{equation}
with the coefficients having arbitrary decay in the Fourier indices $k$, uniformly in $(u_1,u)$. Finally, since on the support of $\tilde{\psi}(\frac{\xi}{2^j}-u_1)\tilde{\psi}(\frac{\eta}{2^j}-u)$ one has $\frac{\xi+\eta}{2^j}\in[u_1+u-4,u_1+u+6]$, we may insert a third cut-off $\tilde{\psi}_3\big(\frac{\xi+\eta}{2^j}-u_1-u\big)$, with $\tilde{\psi}_3\in C_0^\infty(\R)$, $\supp\tilde\psi_3\subseteq[-5,7]$ and $\tilde{\psi}_3=1$ on $[-4,6]$, which is thus equal to one on the sum of the first two supports. Denoting by $\Pi^{u}:=\tilde{\psi}\big(\frac{D_x}{2^j}-u\big)$ (and $\Pi^{u}_3$ accordingly) the corresponding projections---whose intercept bands have width $O(2^j)$ and centers $u_12^j$, $u2^j$ and $(u_1+u)2^j$---we deduce from \eqref{flat}--\eqref{fourierexp} the \emph{exact} representation
\begin{equation}\label{threeproj}
\L^{\sigma}_{j,m,l}(f,g,h)=\sum_{u\in\Z}\sum_{\kappa\in\K}\sum_{k\in\Z^2}c_k\int_{\R}\big(\Pi^{u+\kappa}F_l\big)\Big(x+\frac{2\pi k_1}{5\cdot2^{j}}\Big)\,\big(\Pi^{u}G_l\big)\Big(x+\frac{2\pi k_2}{5\cdot2^{j}}\Big)\,\overline{\big(\Pi^{2u+\kappa}_3H_l\big)(x)}\,dx\,.
\end{equation}
Each term of \eqref{threeproj} is a product of three projections with intercept bands of width $O(2^j)$ and centers $(u+\kappa)2^j$, $u2^j$ and $(2u+\kappa)2^j$; the translations by $O(|k|2^{-j})$ will be absorbed in the amplitudes of the wave-packets.

\subsection{Discretization: from the product of three projections to quadratic wave-packets}\label{sampling}

We now discretize each term of \eqref{threeproj}. Choose $\v_0\in\s(\R)$ with $\hat{\v}_0\in C_0^\infty$, $\supp\hat{\v}_0\subseteq[-8,8]$ and $|\hat{\v}_0|=1$ on $[-7,7]$, and for $c\in\Z$, $y\in\R$ put
\begin{equation}\label{gabor}
\v_{y,c}(x):=2^{\frac j2}\v_0\big(2^j(x-y)\big)e^{ic2^jx}\,.
\end{equation}

\begin{lemma}[\textsf{Gabor reproducing formula}]\label{gaborlemma} Let $F\in L^2(\R)$ with $\supp\hat{F}\subseteq 2^j[c-7,c+7]$. Then
\begin{equation}\label{resolution}
F=2^j\int_{\R}\langle F,\v_{y,c}\rangle\,\v_{y,c}\,dy=\int_0^1\sum_{r\in\Z}\langle F,\v_{(r+\vartheta)2^{-j},c}\rangle\,\v_{(r+\vartheta)2^{-j},c}\,d\vartheta\,.
\end{equation}
\end{lemma}

\begin{proof} With $\Gamma(w):=\int_{\R}\v_0(w+w')\overline{\v_0(w')}\,dw'$ we have $\hat{\Gamma}=|\hat{\v}_0|^2=1$ on $[-7,7]$, hence $F=F*\Gamma^{c}_j$ with $\Gamma^c_j(w):=2^j\Gamma(2^jw)e^{ic2^jw}$; unfolding the definition of $\Gamma$ gives the first identity in \eqref{resolution}, and the second one is the change of variable $y=(r+\vartheta)2^{-j}$.
\end{proof}

We apply Lemma \ref{gaborlemma} to the three factors of a term in \eqref{threeproj}, with $c=u+\kappa$, $c=u$ and $c=2u+\kappa$ respectively (recall that the corresponding Fourier supports are $2^j(c+[-2,3])$ for the first two factors and $2^j(c+[-5,7])$ for the third one, and that a translation does not change the Fourier support). The integral in \eqref{threeproj} becomes
\begin{align}\label{sampled}
&\int_{[0,1]^3}\sum_{r_1,r,r_2\in\Z}\big\langle \tau^{k_1}\Pi^{u+\kappa}F_l,\v_{(r_1+\vartheta_1)2^{-j},u+\kappa}\big\rangle\,\big\langle \tau^{k_2}\Pi^{u}G_l,\v_{(r+\vartheta)2^{-j},u}\big\rangle\,\overline{\big\langle \Pi^{2u+\kappa}_3H_l,\v_{(r_2+\vartheta_2)2^{-j},2u+\kappa}\big\rangle}\nonumber\\
&\qquad\qquad\qquad\times\Big(\int_{\R}\v_{(r_1+\vartheta_1)2^{-j},u+\kappa}(x)\,\v_{(r+\vartheta)2^{-j},u}(x)\,\overline{\v_{(r_2+\vartheta_2)2^{-j},2u+\kappa}(x)}\,dx\Big)\;d\vartheta_1\,d\vartheta\,d\vartheta_2\,,
\end{align}
where $\tau^{k_i}F:=F\big(\cdot+\frac{2\pi k_i}{5\cdot2^{j}}\big)$. Since the three central frequencies add up exactly, $(u+\kappa)+u=2u+\kappa$, the inner integral equals
$$2^{\frac{3j}{2}}\int_{\R}\v_0(2^jx-r_1-\vartheta_1)\,\v_0(2^jx-r-\vartheta)\,\overline{\v_0(2^jx-r_2-\vartheta_2)}\,dx=2^{\frac j2}\,O_M\big((1+|r_1-r|+|r_2-r|)^{-M}\big)\,,$$
which is the factor $2^{\frac j2}$ of the raw model together with the spatial correlations $r_1=r+O(1)$, $r_2=r+O(1)$ of \eqref{keydeclnl3}, here with a Schwartz decay in the spatial translation indices $\varrho:=(r_1-r,\,r_2-r)$.

It remains to move the projections and the translations onto the packets and to \emph{restore the quadratics}. For the first slot, since $\Pi^{u+\kappa}$ is self-adjoint and commutes with translations,
$$\big\langle \tau^{k_1}\Pi^{u+\kappa}F_l,\v_{(r_1+\vartheta_1)2^{-j},u+\kappa}\big\rangle=\big\langle F_l,\,\Pi^{u+\kappa}\tau^{-k_1}\v_{(r_1+\vartheta_1)2^{-j},u+\kappa}\big\rangle=e^{i\theta}\,\big\langle F_l,\,2^{\frac j2}\v(2^j\cdot-r)\,e^{i(u+\kappa)2^j\,\cdot}\big\rangle\,,$$
with $\theta\in\R$ and with the amplitude $\v:=\big[\tilde\psi(D_x)\v_0\big]\big(\cdot-\varrho_1-\vartheta_1-\frac{2\pi k_1}{5}\big)$, which obeys our convention; the third slot is similar, with $\tilde\psi_3$ in place of $\tilde\psi$. Then, by \eqref{dechirped} and \eqref{propwave},
\begin{equation}\label{restore}
\big\langle F_l,2^{\frac j2}\v(2^j\cdot-r)e^{iu_12^j\cdot}\big\rangle=\big\langle f_n,\v^{j,m}_{r,u_1,l}\big\rangle\,,\qquad \big\langle H_l,2^{\frac j2}\v(2^j\cdot-r)e^{iu_22^j\cdot}\big\rangle=\big\langle h_n,\v^{j,m}_{r,u_2,2l}\big\rangle\,,
\end{equation}
that is, the coefficients are those of \emph{quadratic wave-packets with slopes $-l\,2^{j+m}$ and $-l\,2^{j+m+1}$ on the same physical interval} $I=[r2^{-j},(r+1)2^{-j})$. In the same way, the second slot gives the coefficient $\big\langle g_{j,l},\v^{j,m}_{r,u,l}\big\rangle$, with an amplitude obeying our convention. In contrast with the first and third slots, here the input is the band piece $g_{j,l}=\Phi\big(\frac{D_x}{2^{j+m}}-l\big)g_n$ and not $g_n$ itself; we now move this last projection onto the packet.

\subsection{The second projection moved onto the packet}\label{secondproj}

\begin{lemma}[\textsf{Modified amplitude}]\label{modwin} Let $l\sim2^j$ and let $P=P_{j,m}(r,u,l)$ denote the tile of the wave-packet $\v^{j,m}_{r,u,l}$---the parallelogram of Figure \ref{figpacket}, with the physical interval $I_P=[r2^{-j},(r+1)2^{-j})$ and the central line $\ell_P(x)=u2^j-l\,2^{j+m}x$. Set $x_r:=r2^{-j}=\inf I_P$, $p_2:=\ell_P(x_r)=u2^j-l\,2^{j+m}x_r$ and
\begin{equation}\label{mismatch}
d:=\Big\lfloor\frac{p_2}{2^{j+m}}\Big\rfloor-l\in\Z\qquad\textrm{(the \emph{mismatch index})}\,.
\end{equation}
Then $\langle g_{j,l},\v^{j,m}_{r,u,l}\rangle=\langle g_n,\tilde{\v}^{j,m}_{r,u,l}\rangle$ where
\begin{equation}\label{modpacket}
\tilde{\v}^{j,m}_{r,u,l}(x):=\Phi\Big(\frac{D_x}{2^{j+m}}-l\Big)\v^{j,m}_{r,u,l}(x)=2^{\frac j2}\,\v^{[P]}(2^jx-r)\,e^{iu2^jx}\,e^{iq_l(x)}\,,
\end{equation}
with the modified amplitude given, in the normalized variable $y=2^jx-r$, by
\begin{equation}\label{modwindow}
\v^{[P]}(y):=\int_{\R}\check{\Phi}(s)\,e^{-i(\frac{p_2}{2^{j+m}}-l)s}\,e^{i\,l2^{-j}ys}\,e^{-i\frac{l}{2^{j+m+1}}s^2}\,\v\big(y-2^{-m}s\big)\,ds\,.
\end{equation}
In particular:
\begin{itemize}
\item[(a)] since $|s|\leq\delta_0$, $|l|2^{-j}\in[\frac18,8]$ and $|l|2^{-(j+m)}\leq2^{3-m}$, the function $\v^{[P]}$ belongs to a bounded family of Schwartz functions, with $\supp\widehat{\v^{[P]}}\subseteq[-8-8\delta_0,8+8\delta_0]$: the extra intercept frequencies are at most $C\delta_02^j$ and \emph{the frequency gaps selected by \eqref{strip} persist};

\item[(b)] integration by parts in $s$ gives, in every rescaled Schwartz seminorm,
\begin{equation}\label{ddecay}
\|\v^{[P]}\|_{\s_M}\lesssim_M(1+|d|)^{-M}\,;
\end{equation}

\item[(c)] $d=0$ if and only if $u\in U_{j,m}(r,l,0)$, which is precisely the admissibility condition \eqref{rlu}; in general $d$ is the index of the set $U_{j,m}(r,l,d)$ in \eqref{rlud} containing $u$.
\end{itemize}
\end{lemma}

\begin{proof} Since $\Phi$ is real and even, the multiplier $\Phi(\frac{\eta}{2^{j+m}}-l)$ is self-adjoint, and by \eqref{kernelwin}, with $s=2^{j+m}(x-y)$, we have $\tilde{\v}_P(x)=\int_{\R}\check{\Phi}(s)\,e^{ils}\,\v_P\big(x-\frac{s}{2^{j+m}}\big)\,ds$. Inserting the \emph{exact} expansion $q_l\big(x-\frac{s}{2^{j+m}}\big)=q_l(x)+lxs-\frac{l}{2^{j+m+1}}s^2$ and collecting the linear phases in $s$, which add up to $-\big[\big(\frac{p_2}{2^{j+m}}-l\big)-l2^{-j}y\big]s$, we obtain \eqref{modpacket}--\eqref{modwindow}. In \eqref{modwindow} the factor $e^{i\,l2^{-j}ys}$, with $|l2^{-j}s|\leq8\delta_0$, shifts the Fourier support of $\v$ by at most $8\delta_0$, which gives (a); the factor $e^{-i(\frac{p_2}{2^{j+m}}-l)s}$ has a frequency in $[d,d+1)$ in $s$, while the remaining factors are smooth in $s$, with derivatives growing at most polynomially in $y$; thus, for $|d|\geq2$, $M$ integrations by parts against the compactly supported $\check{\Phi}$ give (b), the polynomial growth being absorbed by the decay of $\v$; finally, $p_2-l\,2^{j+m}=u2^j-l2^mr-l\,2^{j+m}$ lies in $[d\,2^{j+m},(d+1)2^{j+m})$ if and only if $u\in2^{m-j}lr+2^m(l+d)+[0,2^m)$, which is (c).
\end{proof}

\subsection{Conclusion of the proof of Proposition \ref{quaddecwvsep}}\label{conclprop}

Putting together \eqref{flat}, \eqref{threeproj}, \eqref{sampled}, \eqref{restore} and Lemma \ref{modwin}, we have bounded $|\L^\sigma_{j,m,l}(f,g,h)|$ by a positive sum of individual packet products in which the three central lines, measured at $x_r$, have the values $p_1=p_2+\kappa2^j$, $p_2$ and $p_3=p_1+p_2$, and the second packet carries the factor $(1+|d|)^{-M}$, with $d$ its mismatch index. Organizing the sum according to the value of $d$, \textit{i.e.} according to the sets \eqref{rlud}, and summing over $l\sim2^j$ we obtain \eqref{quaddecsep}; the last assertion of Proposition \ref{quaddecwvsep} is just \eqref{outcome}.

Since the remainders in \eqref{outcome} were treated in Section \ref{onescale}, from now on we focus on the following global discretized model majorant, to which we refer as \emph{the refined model}:
\begin{align}\label{mainrmonhybsep}
\tilde{\L}^{S}_{H,+}(f,g,h):=\sum_{d\in\Z}\frac{1}{(1+|d|)^{M}}\sum_{{m\in\N}\atop{j>m,\,j\geq C_0}}\,\sum_{l\sim2^j}\,\sum_{\kappa\in\K}\,\sum_{r\in\Z}\sum_{u\in U_{j,m}(r,l,d)}&2^{\frac{j}{2}}\,
\left|\left\langle f_{m+2j}, \v_{r,u+\kappa,l}^{j,m} \right\rangle\right|\nonumber\\
&\times\left|\left\langle g_{m+2j}, \psi_{r,u,l}^{j,m}\right\rangle\right|\,\left|\left\langle h_{m+2j}, \v_{r,2u+\kappa,2l}^{j,m} \right\rangle\right|\,.
\end{align}
Theorem \ref{main1hybr} is now a consequence of the following

\begin{theorem}\label{mainmodel} The refined model \eqref{mainrmonhybsep} is absolutely summable: for every $s\in\{1,2,3\}$ and $\vec\a\in\mathcal{R}_s$ it obeys the restricted type estimate \eqref{rwtdef} with the major subset \eqref{majorsubset}, with constants uniform on compact subsets of $\mathcal{R}_s$ and uniform in the finite truncations of the parameters.
\end{theorem}

\section{Treatment of $\L^{S}_{H,+}$, III: A local quadratic chirp modulated BHT analysis}\label{tritiles}

\subsection{Tiles and tri-tiles of the refined model}\label{tritilesdef}

To each quadratic wave-packet $\v^{j,m}_{r,u,l}$ we associate the tile $P\equiv P_{j,m}(r,u,l)=[\ell_P,I_P]$: the area one parallelogram obtained by taking the vertical $2^{j-1}$-neighborhood of the \emph{central line}
\begin{equation}\label{centP}
\ell_P(x):=u2^j-l\,2^{j+m}x
\end{equation}
over the dyadic interval $I_P:=[r2^{-j},(r+1)2^{-j})$; this is the relational time-frequency portrait of \cite{Lie09,Lie20}. All the tiles $P_{j,m}(r,u,l)$ with the same $l$ have the same slope $-l\,2^{j+m}$, and the \emph{intercept} of $P$ at the left endpoint $x_r=\inf I_P$ is $\ell_P(x_r)$.  The admissible intercepts are organized in the sets $U_{j,m}(r,l,d)$ in \eqref{rlud}, $d\in\Z$. Accordingly, following the refined model \eqref{mainrmonhybsep}, we consider the \emph{tri-tiles}
\begin{equation}\label{tritile}
\vec{P}=\vec{P}_{j,m}(r,u,l,\kappa):=(P^1,P^2,P^3)\,,\qquad \begin{cases} P^1=P_{j,m}(r,u+\kappa,l)\,,\\ P^2=P_{j,m}(r,u,l)\,,\\ P^3=P_{j,m}(r,2u+\kappa,2l)\,,\end{cases}
\end{equation}
\figneeds{380pt}{figtritile}
\begin{figure}[H]
\centering
\begin{tikzpicture}[xscale=1.3,yscale=1.12]
\draw[->] (-1.35,0)--(7.2,0) node[right]{$x$};
\draw[->] (-1.35,0)--(-1.35,7.0) node[above]{$\xi$};
\draw[thick] (2,-0.12)--(2,0.12); \draw[thick] (4,-0.12)--(4,0.12);
\node[below] at (2,-0.12){\footnotesize $x_r$}; \node[below] at (4,-0.12){\footnotesize $x_r+2^{-j}$};
\node[below] at (3,-0.45){\footnotesize $I_{\vec P}$};
\draw[dotted] (2,0)--(2,6.85);
\fill[blue!25,draw=blue,thick] (2,1.4)--(4,0.4)--(4,1)--(2,2)--cycle;
\draw[blue,dashed] (2,1.7)--(4.8,0.3);
\node[blue,left] at (2,1.7){\footnotesize $p_2$};
\node[blue] at (5.3,0.78){\footnotesize $P^2$};
\fill[blue!25,draw=blue,thick] (2,3.8)--(4,2.8)--(4,3.4)--(2,4.4)--cycle;
\draw[blue,dashed] (2,4.1)--(4.8,2.7);
\node[blue,left] at (2,4.1){\footnotesize $p_1$};
\node[blue] at (4.95,3.25){\footnotesize $P^1$};
\fill[red!20,draw=red,thick] (2,6.1)--(4,4.1)--(4,4.7)--(2,6.7)--cycle;
\draw[red,dashed] (2,6.4)--(4.5,3.9);
\node[red,left] at (2,6.4){\footnotesize $p_3=p_1+p_2$};
\node[red] at (4.55,4.65){\footnotesize $P^3$};
\draw[<->] (1.3,1.7)--(1.3,4.1); \node[left] at (1.3,2.9){\footnotesize $\kappa2^j\approx C_0 2^j$};
\draw[<->] (4.3,0.4)--(4.3,1); \node[right] at (4.3,0.7){\footnotesize $2^j$};
\node[align=left,anchor=west] at (5.4,6){\footnotesize slopes: $-l2^{j+m},\,-l2^{j+m},\,-l2^{j+m+1}$};
\end{tikzpicture}
\caption{\small A tri-tile $\vec P=(P^1,P^2,P^3)$ of the refined model: three quadratic parallelograms of height $2^j$ over the \emph{same} physical interval $I_{\vec P}$, with slopes $-l\,2^{j+m},-l\,2^{j+m},-l\,2^{j+m+1}$. Measured at $x_r$ the intercepts add up, $p_3=p_1+p_2$, and the two input intercepts are separated by $\kappa2^j$ with $|\kappa|\approx C_0$. The second intercept sits in the band $(l+d)2^{j+m}+[0,2^{j+m})$; $d=0$ is the admissibility condition \eqref{rlu} and the other values of $d$ carry the decay $(1+|d|)^{-M}$.}\label{figtritile}
\end{figure}
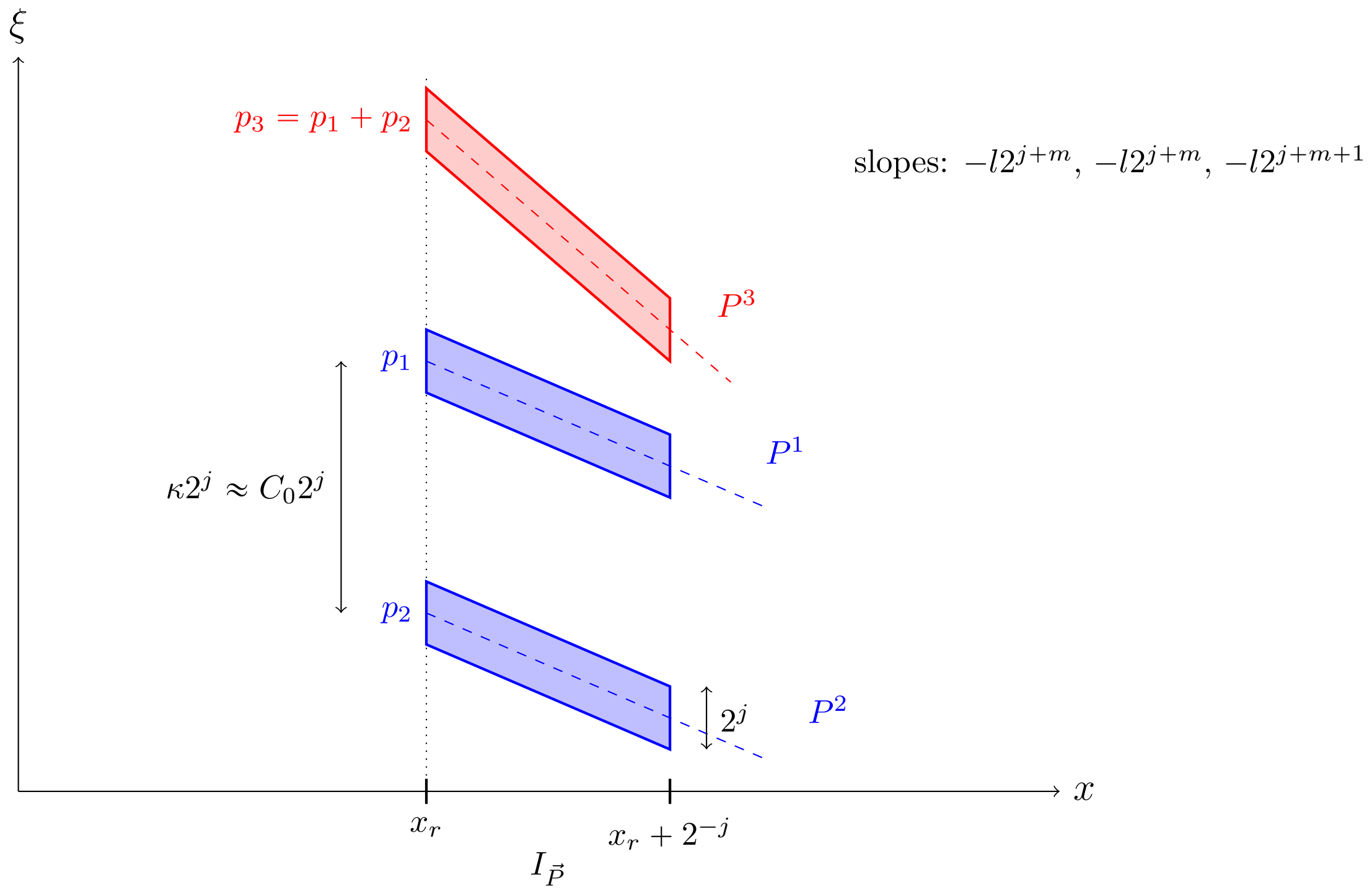
\noindent with $\kappa\in\K$, and the families
\begin{equation}\label{totjms}
\vec{\P}^{\,l,\kappa,d}_{j,m}:=\big\{\vec{P}_{j,m}(r,u,l,\kappa)\big\}_{r\in\Z,\,u\in U_{j,m}(r,l,d)}\,,\qquad \vec{\P}^{\,d}_{j,m}:=\bigcup_{l\sim2^j}\bigcup_{\kappa\in\K}\vec{\P}^{\,l,\kappa,d}_{j,m}\,,\qquad \vec{\P}^{\,d}:=\bigcup_{m\in\N}\ \bigcup_{j>m,\,j\geq C_0}\vec{\P}^{\,d}_{j,m}\,.
\end{equation}
Here the tri-tiles are \emph{labelled} by their parameters $(j,m,r,u,l,\kappa)$: tri-tiles consisting of the same parallelograms but arising from different pairs $(j,m)$, hence from different annuli, are distinct. With the obvious correspondences (the second packet being the normalized modified one, $\v_{P^2}\equiv\psi^{j,m}_{r,u,l}=(1+|d|)^M\tilde{\v}^{j,m}_{r,u,l}$, and $n=n(\vec P)=m+2j$ denoting the annulus of $\vec P$) the model \eqref{mainrmonhybsep} takes the tri-tile form
\begin{equation}\label{mainrmonhybtrit}
\tilde{\L}^{S}_{H,+}(\vec{f})=\sum_{d\in\Z}\frac{1}{(1+|d|)^M}\sum_{\vec{P}\in\vec{\P}^{\,d}}\frac{1}{|I_{\vec{P}}|^{\frac12}}\prod_{i=1}^3\left|\left\langle (f_i)_{n}, \v_{P^i} \right\rangle\right|\,,\qquad \vec{f}=(f_1,f_2,f_3)=(f,g,h)\,.
\end{equation}

\begin{observation}\label{obstri} Let $\vec{P}=\vec{P}_{j,m}(r,u,l,\kappa)\in\vec{\P}^{\,d}_{j,m}$ and let $p_i:=\ell_{P^i}(x_r)$ be the three intercepts at $x_r$. Then:
\begin{itemize}
\item[i)] the three tiles share the physical interval $I_{\vec{P}}:=I_{P^1}=I_{P^2}=I_{P^3}$ of length $2^{-j}$;
\item[ii)] the slopes are $-\mathfrak{s}_il\,2^{j+m}$, with the \emph{slope factors} $(\mathfrak{s}_1,\mathfrak{s}_2,\mathfrak{s}_3)=(1,1,2)$;
\item[iii)] the intercepts obey the \emph{sum relation} and the \emph{separation}
\begin{equation}\label{sumsep}
p_3=p_1+p_2\qquad\textrm{and}\qquad p_1-p_2=\kappa2^j\,,\quad C_0-3\leq|\kappa|\leq4C_0+3\,;
\end{equation}
\item[iv)] $p_2\in (l+d)2^{j+m}+[0,2^{j+m})$, \textit{i.e.} the second intercept sits in the $d$-th band of width $2^{j+m}$ above the band center $l\,2^{j+m}$.
\end{itemize}
\end{observation}

A tree built directly out of the tiles of \eqref{mainrmonhybtrit} (Figure \ref{figtritile}) would contain tiles with \emph{different} slopes. The point of this section is that the tiles may be grouped so that within each group a \emph{common} slope can be used, at a cost which is geometric in the scale separation.

\subsection{The across-scale grouping}\label{hgrouping}

Fix the annulus $n$ and let
\begin{equation}\label{HB0}
J:=\Big\lfloor\frac n3\Big\rfloor+1\,,
\end{equation}
so that $J\leq j$ for every $j\in\J_n$. Since $3J>n$ and $2J\leq n$ (recall that $n\geq2j\geq2C_0$) we have the two relations that govern this section:
\begin{equation}\label{keyrel}
2^{n-3J}\leq1\qquad\textrm{and}\qquad 2^{n-2J}\geq1\,,
\end{equation}
and moreover, for $j\in\J_n$, since $J\leq j$ and $m\geq0$,
\begin{equation}\label{B0h}
2^{-j}\leq 2^{-J}\,,\qquad 2^{j+m}=2^{n-j}\leq 2^{n-J}\,,\qquad 2^{j}\leq 2^{j+m}\,.
\end{equation}

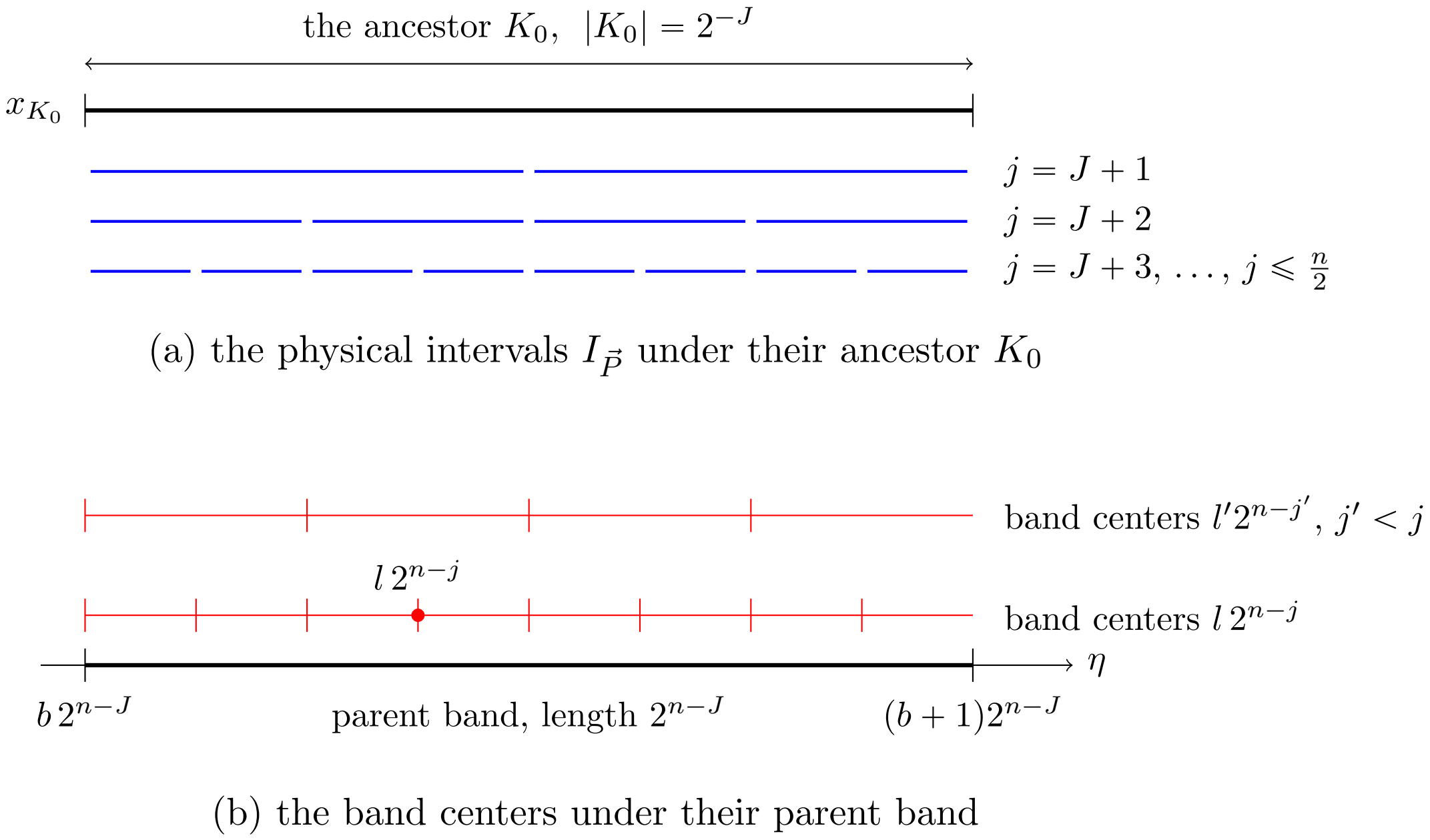
\begin{figure}[H]
\centering
\begin{tikzpicture}[scale=1.1]
\begin{scope}
\draw[very thick] (0,0)--(8,0); \draw (0,-0.15)--(0,0.15); \draw (8,-0.15)--(8,0.15);
\draw[<->] (0,0.42)--(8,0.42); \node[above] at (4,0.45){\footnotesize the ancestor $K_0$,\ \ $|K_0|=2^{-J}$};
\node[left] at (-0.05,0){\footnotesize $x_{K_0}$};
\foreach \x in {0,4} {\draw[blue,thick] (\x+0.05,-0.55)--(\x+3.95,-0.55);}
\foreach \x in {0,2,4,6} {\draw[blue,thick] (\x+0.05,-1.0)--(\x+1.95,-1.0);}
\foreach \x in {0,1,...,7} {\draw[blue,thick] (\x+0.05,-1.45)--(\x+0.95,-1.45);}
\node[right] at (8.15,-0.55){\footnotesize $j=J+1$}; \node[right] at (8.15,-1.0){\footnotesize $j=J+2$}; \node[right] at (8.15,-1.45){\footnotesize $j=J+3$,\ \dots,\ $j\leq\frac n2$};
\node at (4.6,-2.2){\small (a) the physical intervals $I_{\vec P}$ under their ancestor $K_0$};
\end{scope}
\begin{scope}[yshift=-5.0cm]
\draw[->] (-0.4,0)--(8.9,0) node[right]{\footnotesize $\eta$};
\draw[very thick] (0,0)--(8,0); \draw (0,-0.15)--(0,0.15); \draw (8,-0.15)--(8,0.15);
\node[below] at (0,-0.15){\footnotesize $b\,2^{n-J}$}; \node[below] at (8,-0.15){\footnotesize $(b+1)2^{n-J}$};
\node[below] at (4,-0.15){\footnotesize parent band, length $2^{n-J}$};
\foreach \x in {0,1,...,7} {\draw[red] (\x,0.3)--(\x,0.6);} \draw[red] (0,0.45)--(8,0.45);
\foreach \x in {0,2,4,6} {\draw[red] (\x,1.2)--(\x,1.5);} \draw[red] (0,1.35)--(8,1.35);
\node[right] at (8.15,0.45){\footnotesize band centers $l\,2^{n-j}$}; \node[right] at (8.15,1.35){\footnotesize band centers $l'2^{n-j'}$, $j'<j$};
\fill[red] (3,0.45) circle (0.06); \node[above] at (3,0.55){\footnotesize $l\,2^{n-j}$};
\node at (4.6,-1.35){\small (b) the band centers under their parent band};
\end{scope}
\end{tikzpicture}
\caption{\small The across-scale grouping at a fixed annulus $n$. (a) The physical intervals of all the hybrid scales $j\in\J_n$ are grouped under their dyadic ancestors $K_0$ of length $2^{-J}$, $J=\lfloor\frac n3\rfloor+1$. (b) The band centers $l\,2^{j+m}=l\,2^{n-j}$ of all these scales are grouped under parent bands of length $2^{n-J}$, whose left endpoints $b\,2^{n-J}$ belong to every lattice of band centers. A group $(n,K_0,b,d)$ collects the tri-tiles with $I_{\vec P}\subseteq K_0$ and band center in the parent band of index $b$.}\label{figgroup}
\end{figure}

We group (Figure \ref{figgroup}):
\begin{itemize}
\item the physical intervals $I_{\vec{P}}$, $|I_{\vec{P}}|=2^{-j}\leq 2^{-J}$, under their dyadic \emph{ancestors} $K_0$ of length $2^{-J}$; we write $x_{K_0}:=\inf K_0$;

\item the frequency bands $[l\,2^{j+m},(l+1)2^{j+m})$ under their \emph{parent bands} $[b\,2^{n-J},(b+1)2^{n-J})$, $b\in\Z$, of length $2^{n-J}$; this is possible since all the lengths are powers of two and $2^{j+m}\leq 2^{n-J}$. Explicitly, since $2^{j+m}=2^{n-j}$, the band of index $l$ at the scale $j$ belongs to the parent band of index $b=\lfloor 2^{-(j-J)}l\rfloor$. We notice that the left endpoint $b\,2^{n-J}$ of a parent band belongs to each of the lattices of band centers $\{l\,2^{j+m}\}_{l\in\Z}$, $j\in\J_n$, and that $|b|\,2^{n-J}\lesssim 2^n$ for the relevant $b$'s (those with $l\,2^{j+m}\in[b\,2^{n-J},(b+1)2^{n-J})$ for some $l\sim2^j$), so that there are $O(2^{J})$ relevant parent bands per annulus.
\end{itemize}
\figneeds{-9650pt}{figgroup}

For $d\in\Z$ fixed, we denote by
\begin{equation}\label{group}
\vec{\P}(n,K_0,b,d):=\Big\{\vec{P}\in\bigcup_{j\in\J_n}\vec{\P}^{\,d}_{j,n-2j}\,:\,I_{\vec{P}}\subseteq K_0\,,\ l\,2^{j+m}\in[b\,2^{n-J},(b+1)2^{n-J})\Big\}
\end{equation}
the corresponding \emph{group} of tri-tiles. This grouping is only used for the forest (size and energy) estimates; the refined model \eqref{mainrmonhybtrit} itself uses only the curvature--modulation trade-off scale $2^{j+m}$ and the slopes $-l\,2^{j+m}$ given by the band centers.

\subsection{Reference packets and the comparison lemma}\label{reference}

\begin{figure}[H]
\centering
\begin{tikzpicture}[scale=1.4]
\draw[->] (0,0)--(8.0,0) node[right]{$x$}; \draw[->] (0,0)--(0,4.5) node[above]{$\xi$};
\draw[thick] (1.5,-0.1)--(1.5,0.1); \draw[thick] (5.5,-0.1)--(5.5,0.1);
\node[below] at (1.5,-0.1){\footnotesize $x_r$}; \node[below] at (5.5,-0.1){\footnotesize $x_r+2^{-j}$};
\draw[<->] (1.5,-0.75)--(5.5,-0.75); \node[below] at (3.5,-0.75){\footnotesize $I_{\vec P}$};
\draw[dotted] (1.5,0)--(1.5,3.0); \draw[dotted] (5.5,0)--(5.5,1.2);
\fill[blue!18] (1.5,3.0)--(5.5,1.2)--(5.5,1.9)--(1.5,3.7)--cycle;
\draw[blue,thick] (1.5,3.0)--(5.5,1.2)--(5.5,1.9)--(1.5,3.7)--cycle;
\draw[blue,dashed] (1.5,3.35)--(5.5,1.55);
\draw[red,thick,densely dashed] (1.5,3.0)--(5.5,1.75)--(5.5,2.45)--(1.5,3.7)--cycle;
\draw[red,dashed] (1.5,3.35)--(5.5,2.1);
\draw[dotted] (0,3.35)--(1.5,3.35); \fill (1.5,3.35) circle (1.6pt); \node[left] at (0,3.35){\footnotesize $p_i$};
\draw[<->] (1.22,3.0)--(1.22,3.7); \node[left] at (1.2,2.85){\footnotesize $2^j$};
\draw[<->] (5.72,1.55)--(5.72,2.1); \node[right] at (5.76,1.82){\footnotesize $\lesssim2^{-2(j-J)}\cdot2^j$};
\node[red,right] at (5.6,2.75){\footnotesize reference packet: slope $-\mathfrak{s}_ib\,2^{n-J}$};
\node[blue,right] at (5.6,0.95){\footnotesize intrinsic packet: slope $-\mathfrak{s}_il\,2^{j+m}$};
\end{tikzpicture}
\caption{\small Intrinsic versus reference packet inside a group $(n,K_0,b,d)$. The intrinsic packet (blue) carries the slope $-\mathfrak{s}_il\,2^{j+m}$ of its own tile; the reference packet (red, dashed) carries the common slope $-\mathfrak{s}_ib\,2^{n-J}$ of the group, and it has the same amplitude, and the same value $\theta_i$ and first derivative $p_i$ of the phase at $x_r$: the two central lines start from the same point. The difference of the two phases is \emph{exactly} the quadratic $\frac{\mathfrak{s}_i}{2}(b\,2^{n-J}-l\,2^{j+m})(x-x_r)^2$, of size $\leq 2^{n-J-2j}\leq 2^{-2(j-J)}$ on $I_{\vec P}$; thus across $I_{\vec P}$ the two central lines drift apart by $O(2^{-2(j-J)})$ tile heights, a cost which is geometric in the scale separation $j-J$.}\label{figcompare}
\end{figure}
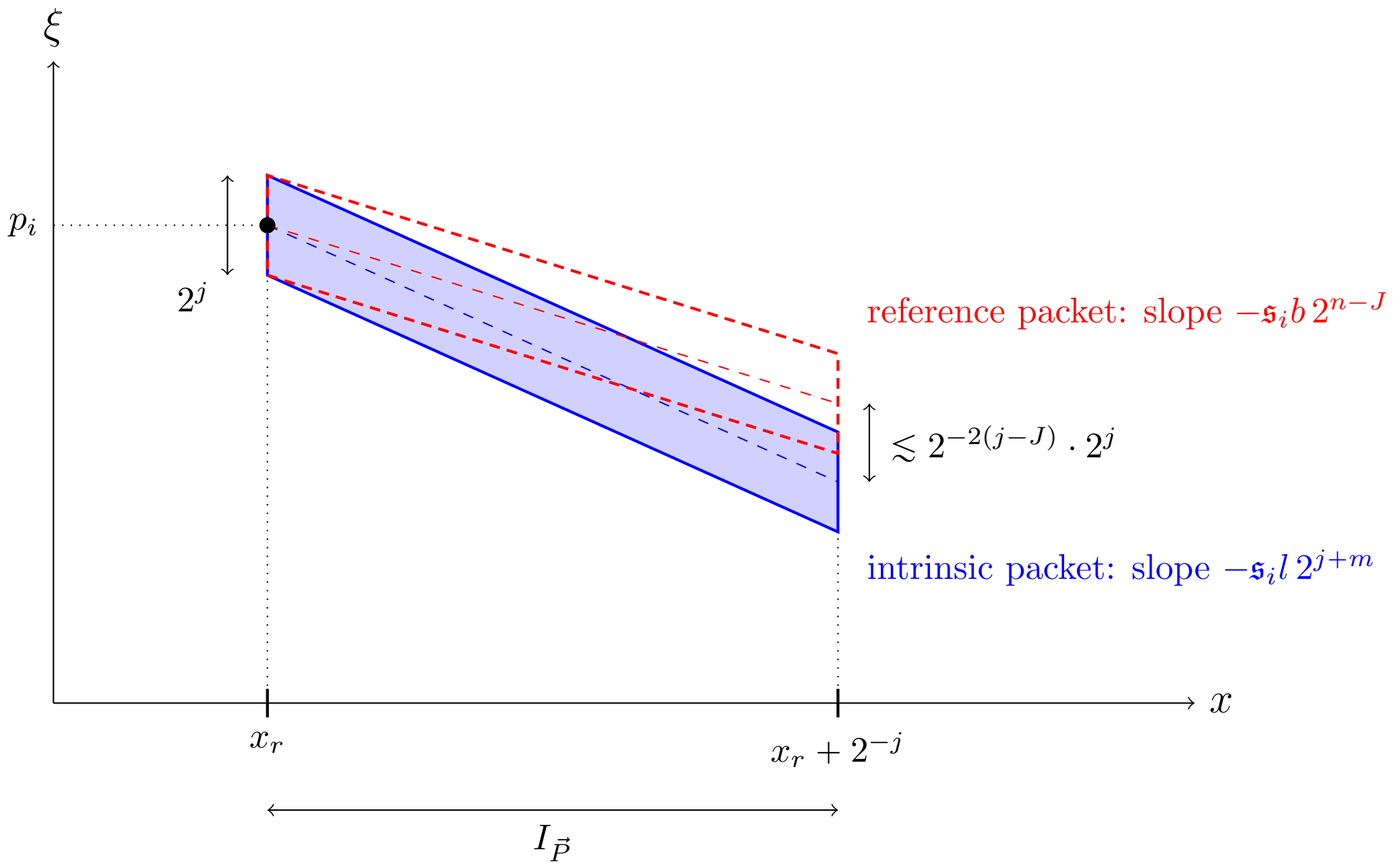

Fix a group $\vec{\P}(n,K_0,b,d)$ and $\vec{P}$ in it. The wave-packets $\v_{P^i}$ of the refined model \eqref{mainrmonhybtrit} carry the slopes $-\mathfrak{s}_il\,2^{j+m}$ of their own tiles, which vary with the scale and with the band; in order to distinguish them from the reference packets introduced below, we shall refer to them as the \emph{intrinsic} packets. Expanding the phase of $\v_{P^i}$ around $x_r$ we have, exactly,
\begin{equation}\label{phaseexp}
u_i2^jx-\mathfrak{s}_il\,2^{j+m-1}x^2=\theta_i+p_i(x-x_r)-\mathfrak{s}_il\,2^{j+m-1}(x-x_r)^2\,,\qquad \theta_i\in\R\,,
\end{equation}
so that $\v_{P^i}(x)=e^{i\theta_i}2^{\frac j2}\v^{(i)}(2^jx-r)e^{i[p_i(x-x_r)-\mathfrak{s}_il\,2^{j+m-1}(x-x_r)^2]}$, with $\v^{(i)}$ the amplitude of the $i$-th slot (the normalized modified amplitude $(1+|d|)^M\v^{[P]}$ in the second slot). We define the \emph{reference packet} of $P^i$ by replacing the quadratic curvature $-\mathfrak{s}_il\,2^{j+m}$ by the common curvature $-\mathfrak{s}_ib\,2^{n-J}$, \emph{preserving the value and the first derivative of the phase at $x_r$} and leaving the amplitude unchanged:
\begin{equation}\label{refpacket}
\v^{\rm ref}_{P^i}(x):=e^{i\theta_i}2^{\frac j2}\v^{(i)}(2^jx-r)\,e^{i[p_i(x-x_r)-\mathfrak{s}_ib\,2^{n-J-1}(x-x_r)^2]}\,.
\end{equation}
This compares two quadratic wave-packets of the same form (the curvature $-\mathfrak{s}_ib\,2^{n-J}$ is again of the form $-\mathfrak{s}_{i}l'2^{j+m}$, with $l'=b\,2^{j-J}\in\Z$, while the linear frequency of the reference packet is a real number, not necessarily in $2^j\Z$): the slope of the reference packet is the one given by the left endpoint of the parent band (Figure \ref{figcompare}).

\figneeds{-9999pt}{figcompare}

\begin{lemma}[\textsf{Comparison lemma}]\label{complemma} With the above notation, there exists a Schwartz function $\Psi^{(i)}_{P}$, belonging to a bounded family of Schwartz functions (uniformly in all the parameters; see the Convention in Section \ref{model}), such that
\begin{equation}\label{compid}
\v_{P^i}-\v^{\rm ref}_{P^i}=2^{-2(j-J)}\,e^{i\theta_i}2^{\frac j2}\Psi^{(i)}_{P}(2^jx-r)\,e^{i[p_i(x-x_r)-\mathfrak{s}_ib\,2^{n-J-1}(x-x_r)^2]}\,.
\end{equation}
\end{lemma}

\begin{proof} The difference of the two phases is exactly $\frac{\mathfrak{s}_i}{2}(b\,2^{n-J}-l\,2^{j+m})(x-x_r)^2$, with no higher order terms. In the normalized variable $y=2^jx-r$ this is $\epsilon_Py^2$ with $|\epsilon_P|=\frac{\mathfrak{s}_i}{2}|l\,2^{j+m}-b\,2^{n-J}|\,2^{-2j}\leq 2^{n-J-2j}=2^{n-3J}\cdot2^{-2(j-J)}\leq 2^{-2(j-J)}$ by \eqref{keyrel}, since $|l\,2^{j+m}-b\,2^{n-J}|\leq 2^{n-J}$. Expanding $e^{i\epsilon_Py^2}-1=i\epsilon_Py^2\int_0^1e^{i\theta\epsilon_Py^2}d\theta$ we obtain \eqref{compid} with $\Psi^{(i)}_P(y):=2^{2(j-J)}\epsilon_P\,i\,y^2\int_0^1e^{i\theta\epsilon_Py^2}d\theta\,\v^{(i)}(y)$, whose derivatives are bounded by polynomials in $y$ times the derivatives of $\v^{(i)}$, uniformly since $|\epsilon_P|\leq1$. The polynomial factors are absorbed by the Schwartz decay of $\v^{(i)}$.
\end{proof}

Thus, in every rescaled Schwartz seminorm, the comparison costs at most
\begin{equation}\label{compcost}
|l\,2^{j+m}-b\,2^{n-J}|\,2^{-2j}\leq 2^{n-J-2j}\leq 2^{-2(j-J)}\,,
\end{equation}
which is geometric in the scale separation $j-J$.

\subsection{The reference group: a family of quadratic parallelograms with a common slope}\label{refgroup}

Removing from all the reference packets of the group the common quadratic phase centered at the left endpoint of $K_0$, we get
\begin{equation}\label{dechirpref}
e^{i\,\mathfrak{s}_ib\,2^{n-J-1}(x-x_{K_0})^2}\,\v^{\rm ref}_{P^i}(x)=e^{i\theta_i'}\,2^{\frac j2}\v^{(i)}(2^jx-r)\,e^{i\,p^{\rm ref}_i(x-x_r)}\,,\qquad p^{\rm ref}_i:=p_i+\mathfrak{s}_ib\,2^{n-J}(x_r-x_{K_0})\,,
\end{equation}
an ordinary Gabor wave-packet on the interval $I_{\vec{P}}$ with frequency $p^{\rm ref}_i$. The reference intercepts obey the same sum relation and the same gap, since $\mathfrak{s}_3=\mathfrak{s}_1+\mathfrak{s}_2$ and $\mathfrak{s}_1=\mathfrak{s}_2$:
\begin{equation}\label{sumsepref}
p_3^{\rm ref}=p_1^{\rm ref}+p_2^{\rm ref}\,,\qquad p_1^{\rm ref}-p_2^{\rm ref}=\kappa2^j\,;
\end{equation}
and they lie within $C(1+|d|)2^{n-J}$ of $\mathfrak{s}_ib\,2^{n-J}$, since $|p_2-l\,2^{j+m}|\leq(1+|d|)2^{j+m}$, $|l\,2^{j+m}-b\,2^{n-J}|\leq 2^{n-J}$, $|\kappa|2^j\lesssim C_0\,2^{j+m}\leq C_0\,2^{n-J}$ and $|b\,2^{n-J}(x_r-x_{K_0})|\leq|b|\,2^{n-2J}\lesssim 2^{n-J}$. Consequently, the reference group $\vec{\P}(n,K_0,b,d)$ becomes a family of ordinary tri-tiles $\vec{Q}=(Q^1,Q^2,Q^3)$, $Q^i=I_{\vec P}\times\o_i$, over the dyadic intervals $I_{\vec P}\subseteq K_0$ of lengths $2^{-j}\in[2^{-n/2},2^{-J}]$, with frequency intervals $\o_i$ of length $\approx 2^j$ around $p^{\rm ref}_i$. In the language of parallelogram tiles: the tiles of the group are quadratic parallelograms \emph{with a common slope $-\mathfrak{s}_ib\,2^{n-J}$}, and the removal of the common quadratic phase acts on the time-frequency plane as the \emph{shear}
\begin{equation}\label{shear}
(x,\xi)\ \longmapsto\ \big(x,\ \xi+\mathfrak{s}_ib\,2^{n-J}(x-x_{K_0})\big)\,,
\end{equation}
which maps these parallelograms onto the rectangles $Q^i$ and does not move anything in the physical variable.

\subsubsection*{Rank one in the reference group: the mechanism} 
\begin{figure}[H]
\centering
\begin{tikzpicture}[xscale=0.68,yscale=0.64]
\begin{scope}
\draw[->] (0,2)--(8.7,2) node[right]{\footnotesize $x$}; \draw[->] (0,2)--(0,9.9) node[above]{\footnotesize $\xi$};
\draw[thick] (0,1.85)--(0,2.15); \draw[thick] (8,1.85)--(8,2.15); \node[below] at (4,1.8){\footnotesize $I_{\T}\subseteq K_0$};
\begin{scope}[yshift=1.06cm,yslant=-0.22]
\fill[blue!30,draw=blue] (0,3.75) rectangle (4,4.25);
\fill[blue!30,draw=blue] (4,3.75) rectangle (8,4.25);
\fill[blue!30,draw=blue] (0,3.5) rectangle (2,4.5);
\fill[blue!30,draw=blue] (4,3.5) rectangle (6,4.5);
\fill[blue!30,draw=blue] (1,3.0) rectangle (2,5.0);
\fill[blue!30,draw=blue] (6,3.0) rectangle (7,5.0);
\fill[blue!75!black,fill opacity=0.55,draw=blue!60!black] (0,3.875) rectangle (8,4.125);
\draw[dashed,thick] (-0.3,4)--(8.5,4);
\end{scope}
\node[right] at (8.45,3.25){\footnotesize $\ell^{1}_{\T}$};
\node[anchor=west] at (2.9,7.9){\footnotesize the first tiles are stacked};
\node[anchor=west] at (2.9,7.2){\footnotesize along the top line $\ell^1_\T$};
\node at (4.3,0.5){\small (a) slot $1$: overlapping};
\end{scope}
\begin{scope}[xshift=11.6cm]
\draw[->] (0,2)--(8.7,2) node[right]{\footnotesize $x$}; \draw[->] (0,2)--(0,9.9) node[above]{\footnotesize $\xi$};
\draw[thick] (0,1.85)--(0,2.15); \draw[thick] (8,1.85)--(8,2.15); \node[below] at (4,1.8){\footnotesize $I_{\T}$};
\begin{scope}[yshift=1.06cm,yslant=-0.22]
\fill[blue!30,draw=blue] (0,3.75) rectangle (4,4.25);
\fill[blue!30,draw=blue] (4,3.75) rectangle (8,4.25);
\fill[blue!30,draw=blue] (0,4.5) rectangle (2,5.5);
\fill[blue!30,draw=blue] (4,4.5) rectangle (6,5.5);
\fill[blue!30,draw=blue] (1,6.0) rectangle (2,8.0);
\fill[blue!30,draw=blue] (6,6.0) rectangle (7,8.0);
\fill[blue!75!black,fill opacity=0.55,draw=blue!60!black] (0,3.375) rectangle (8,3.625);
\draw[dashed,thick] (-0.3,3.5)--(8.5,3.5);
\draw[<->] (7.3,3.5)--(7.3,6.0); \draw[dotted] (7,6.0)--(7.45,6.0);
\end{scope}
\node[right] at (8.45,2.75){\footnotesize $\ell^{2}_{\T}$};
\node[anchor=west] at (7.45,5.65){\footnotesize $\approx C_02^j$};
\node[anchor=west] at (2.6,9.4){\footnotesize the second tiles are pushed away from $\ell^2_\T$};
\node[anchor=west] at (2.6,8.7){\footnotesize by $\approx C_0$ tile heights, on a fixed side};
\node at (4.3,0.5){\small (b) slot $2$: lacunary};
\end{scope}
\end{tikzpicture}
\caption{\small A tree of the reference group in the physical variables: quadratic parallelograms of a common slope ($-\mathfrak{s}_1b\,2^{n-J}=-\mathfrak{s}_2b\,2^{n-J}$ in the first two slots). (a) The first tiles of the tri-tiles of a tree which is overlapping in the slot $1$ are stacked along a common line, the top line $\ell^1_\T$. (b) The second tiles of the \emph{same} tri-tiles: since $p_2=p_1-\kappa2^j$ with $|\kappa|\approx C_0$, each of them, the top excepted, lies at the distance $\approx C_02^j$ from the top line $\ell^2_\T$, on a fixed side of it; the shorter the interval, the taller the tile and the further away it is pushed, so that the tiles of different scales occupy disjoint strips: the tree is lacunary in the slot $2$. The same tree after removing the common quadratic phase is displayed in Figure \ref{figtreeflat}.}\label{figtree}
\end{figure}
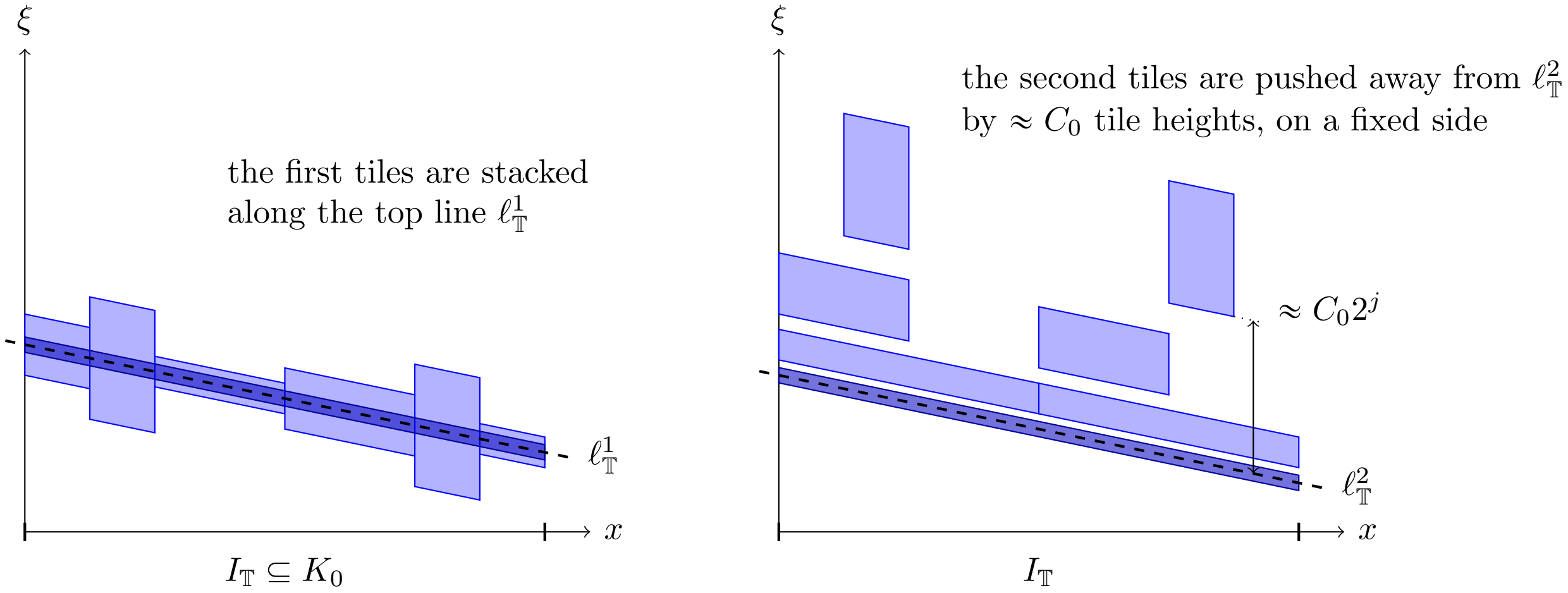

The three tiles of a tri-tile are rigidly linked: by \eqref{sumsepref}, once the physical interval and \emph{one} of the three reference intercepts are known, the other two are determined, up to the finitely many values of $\kappa\in\K$; in the terminology of \cite{MTT02}, the reference group is a family of \emph{rank one}. Combined with the separation, this has a simple geometric consequence, which is the heart of the forest estimates below (the precise definitions are given in Section \ref{treesec}). Suppose that a family of tri-tiles of the group with the same value of $\kappa$, living at different scales over a common interval, has its \emph{first} tiles stacked along a common line of slope $-\mathfrak{s}_1b\,2^{n-J}$---a tree \emph{overlapping in the slot $1$}, Figure \ref{figtree} (a). Then, by the separation $p_1^{\rm ref}-p_2^{\rm ref}=\kappa2^j$, the second tile of each of these tri-tiles lies at the distance $\approx C_02^j$ from the corresponding line of the second slot, always \emph{on the same side} of it; since this distance is proportional to the height $2^j$ of the tile, the second tiles of \emph{different scales} occupy pairwise disjoint strips of the time-frequency plane (Figure \ref{figtree} (b)): the tree is \emph{lacunary in the slot $2$}. By the sum relation the same happens in the third slot, and the roles of the three slots may be permuted. In short: \emph{a tree which is overlapping in one slot is lacunary in the other two}. This is the \emph{rank one lacunarity} of \cite{LT97,LT99,MTT02}, and it is precisely the feature that the raw model was lacking (Figure \ref{figdirfinal}): once the common quadratic phase is removed, the reference packets attached to a lacunary slot of the tri-tiles of different scales of a tree have disjoint frequency supports, and the summation over the scales sharing a frequency annulus is governed by a square function, not by a sum of absolute values.

\figneeds{327pt}{figtree}

\subsection{Trees, size and energy: the classical notions, after removing the common chirp}\label{treesec}

The classical theory of the bilinear Hilbert transform \cite{LT97,LT99,MTT02} is a theory of \emph{rectangular} tiles and of Gabor wave-packets; none of its notions is available, as it stands, for the parallelogram tiles and the quadratic wave-packets of the refined model, whose slopes vary with the scale and with the band. Inside a reference group, however, all the slopes of a given slot coincide, and a \emph{single} operation---the multiplication by the conjugate of the common chirp, which acts on the time-frequency plane as the shear \eqref{shear}---transforms simultaneously all the parallelograms of that slot into rectangles and all the reference packets into Gabor packets. This operation is unitary on $L^2$, it does not move anything in the physical variable and it does not change the absolute value of a function; hence it preserves the physical intervals, the inclusions between tiles, the local averages of $|F|$ and the coefficients,
\begin{equation}\label{coeffinv}
\big\langle F,\v^{\rm ref}_{P^i}\big\rangle=\big\langle e^{i\,\mathfrak{s}_ib\,2^{n-J-1}(\cdot-x_{K_0})^2}F,\ e^{i\,\mathfrak{s}_ib\,2^{n-J-1}(\cdot-x_{K_0})^2}\v^{\rm ref}_{P^i}\big\rangle\,.
\end{equation}
Accordingly, this section is governed by the following principle: \emph{every notion of the classical theory is transported to the reference group through the removal of the common chirp: a statement about the parallelograms $P^i$ of the group is, by definition, the corresponding classical statement about the rectangles $Q^i$.} No argument of the classical theory has to be modified: this is the purpose of the groups, which are only put together at the very end, through the square sum of their energies (Section \ref{groupenergy}). Throughout this section we fix a group $\vec{\P}(n,K_0,b,d)$.

\subsubsection*{The tiles after removing the chirp} For a tri-tile $\vec P$ of the group, living at the scale $j$, and for $i\in\{1,2,3\}$ we set
\begin{equation}\label{Qtile}
\o_{P^i}:=p_i^{\rm ref}+\big[-10\cdot2^j,\,10\cdot2^j\big]\,,\qquad Q^i:=I_{\vec P}\times\o_{P^i}\,,\qquad \vec Q:=(Q^1,Q^2,Q^3)\,;
\end{equation}
when no confusion arises we write $\o_i$ for $\o_{P^i}$. By \eqref{dechirpref} and by our convention on the amplitudes, $\o_{P^i}$ contains the Fourier support of the reference packet of $P^i$ after the removal of the common quadratic phase (this includes the small enlargement in Lemma \ref{modwin} (a)). In the physical variables, $Q^i$ is the image under the shear \eqref{shear} of the parallelogram of slope $-\mathfrak{s}_ib\,2^{n-J}$ over $I_{\vec P}$ which is centered on the central line of the reference packet and has the height $20\cdot2^j$. Since from now on only these parallelograms are used, we continue to denote them by $P^i$. For an interval $\o$ and $c>0$ we denote by $c\,\o$ the interval with the same center and $c$ times its length.

\begin{definition}[\textsf{Order relations}]\label{deforder} Let $Q=I\times\o$ and $Q'=I'\times\o'$ be two rectangles as in \eqref{Qtile}, belonging to the same slot. Following \cite[Definition 4.5]{MTT04}, and with the notation used there, we write:
\begin{itemize}
\item $Q'\leq Q$ (\emph{tight order}) if $Q'=Q$, or if $I'\subsetneq I$ and $3\o\subseteq3\o'$;
\item $Q'\lesssim Q$ (\emph{broad order}) if $I'\subseteq I$ and $\lambda\o\subseteq\lambda\o'$, where $\lambda$ is a fixed dilation factor, large compared with the separation (one may take $\lambda=C_0$).
\end{itemize}
For two tiles $P^i$, $P'^i$ of the $i$-th slot of the group we write $P'^i\leq P^i$, respectively $P'^i\lesssim P^i$, if the corresponding relation holds for the rectangles $Q'^i$, $Q^i$. Between tiles the symbol $\lesssim$ always stands for the broad order; no confusion with the inequality sign $A\lesssim B$ between numbers can arise.
\end{definition}

\figneeds{380pt}{figorder}
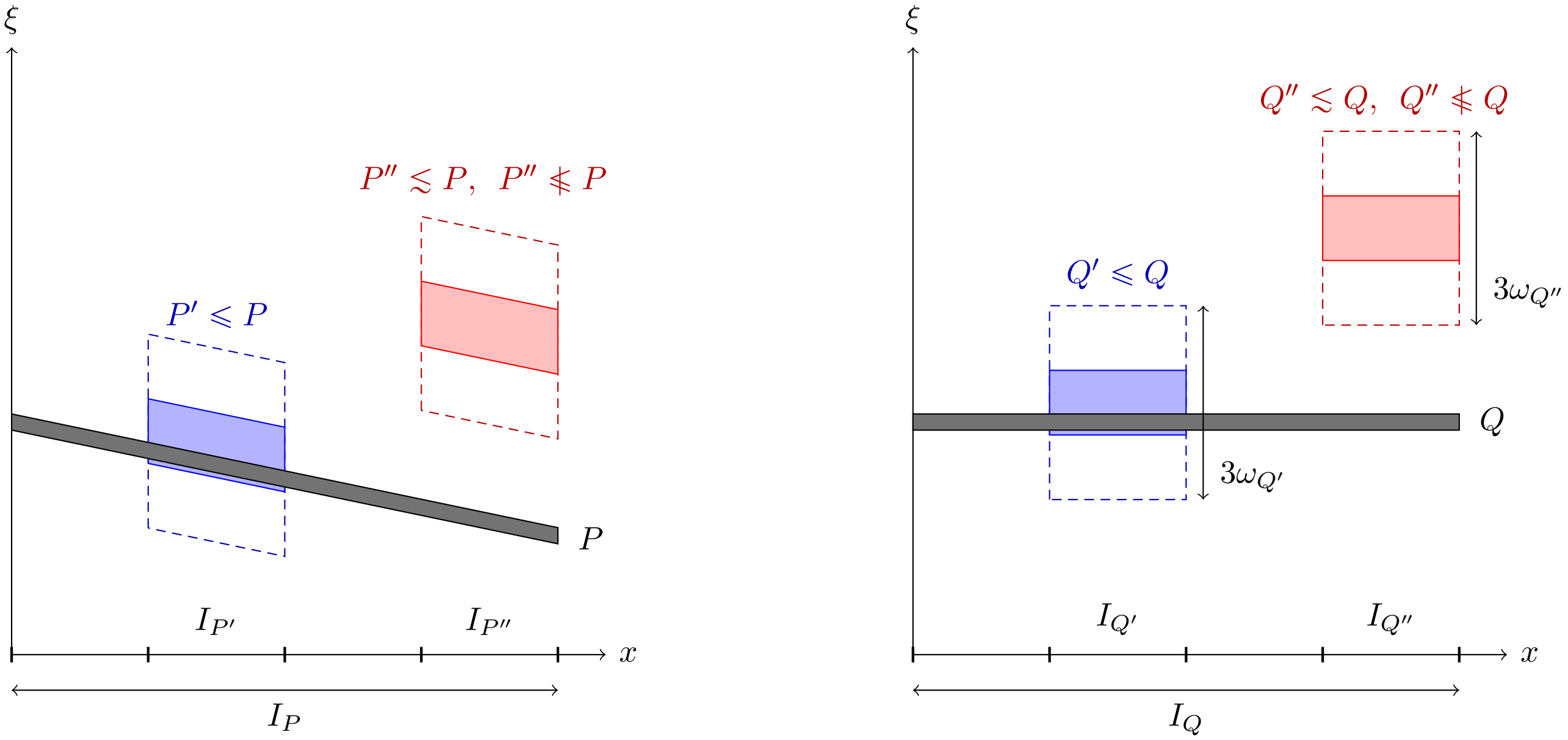
\begin{figure}[H]
\centering
\begin{tikzpicture}[xscale=0.74,yscale=0.7]
\begin{scope}
\draw[->] (0,0)--(8.7,0) node[right]{\footnotesize $x$}; \draw[->] (0,0)--(0,9.4) node[above]{\footnotesize $\xi$};
\begin{scope}[yshift=0.6cm,yslant=-0.22]
\draw[blue!70!black,densely dashed] (2,1.8) rectangle (4,4.8);
\draw[red!70!black,densely dashed] (6,4.5) rectangle (8,7.5);
\fill[blue!30,draw=blue] (2,2.8) rectangle (4,3.8);
\fill[red!25,draw=red] (6,5.5) rectangle (8,6.5);
\fill[black!55,draw=black] (0,2.875) rectangle (8,3.125);
\end{scope}
\draw[thick] (0,-0.12)--(0,0.12); \draw[thick] (2,-0.12)--(2,0.12); \draw[thick] (4,-0.12)--(4,0.12); \draw[thick] (6,-0.12)--(6,0.12); \draw[thick] (8,-0.12)--(8,0.12);
\draw[<->] (0,-0.55)--(8,-0.55); \node[below] at (4,-0.55){\footnotesize $I_P$};
\node[above] at (3,0.1){\footnotesize $I_{P'}$}; \node[above] at (7,0.1){\footnotesize $I_{P''}$};
\node[anchor=west] at (8.1,1.8){\footnotesize $P$};
\node[blue!70!black,anchor=south] at (3,4.85){\footnotesize $P'\leq P$};
\node[red!70!black,anchor=south] at (6.9,6.9){\footnotesize $P''\lesssim P$,\ \ $P''\nleq P$};
\node at (4.3,-1.7){\small (a) physical variables: common slope};
\end{scope}
\begin{scope}[xshift=13.2cm]
\draw[->] (0,0)--(8.7,0) node[right]{\footnotesize $x$}; \draw[->] (0,0)--(0,9.4) node[above]{\footnotesize $\xi$};
\begin{scope}[yshift=0.6cm]
\draw[blue!70!black,densely dashed] (2,1.8) rectangle (4,4.8);
\draw[red!70!black,densely dashed] (6,4.5) rectangle (8,7.5);
\fill[blue!30,draw=blue] (2,2.8) rectangle (4,3.8);
\fill[red!25,draw=red] (6,5.5) rectangle (8,6.5);
\fill[black!55,draw=black] (0,2.875) rectangle (8,3.125);
\draw[<->] (4.25,1.8)--(4.25,4.8); \node[anchor=west] at (4.3,2.15){\footnotesize $3\o_{Q'}$};
\draw[<->] (8.25,4.5)--(8.25,7.5); \node[anchor=west] at (8.3,5.0){\footnotesize $3\o_{Q''}$};
\end{scope}
\draw[thick] (0,-0.12)--(0,0.12); \draw[thick] (2,-0.12)--(2,0.12); \draw[thick] (4,-0.12)--(4,0.12); \draw[thick] (6,-0.12)--(6,0.12); \draw[thick] (8,-0.12)--(8,0.12);
\draw[<->] (0,-0.55)--(8,-0.55); \node[below] at (4,-0.55){\footnotesize $I_Q$};
\node[above] at (3,0.1){\footnotesize $I_{Q'}$}; \node[above] at (7,0.1){\footnotesize $I_{Q''}$};
\node[anchor=west] at (8.1,3.6){\footnotesize $Q$};
\node[blue!70!black,anchor=south] at (3,5.45){\footnotesize $Q'\leq Q$};
\node[red!70!black,anchor=south] at (6.9,8.15){\footnotesize $Q''\lesssim Q$,\ \ $Q''\nleq Q$};
\node at (4.3,-1.7){\small (b) after removing the common chirp};
\end{scope}
\end{tikzpicture}
\caption{\small The order relations of Definition \ref{deforder}, in their two equivalent formulations. (a) In the physical variables the tiles are parallelograms of a common slope, and the order is of the type introduced in \cite[Definition 3]{Lie09}, formulated through the \emph{lines} shared by the tiles; the dashed contours are the three-fold dilates of the taller tiles $P'$ and $P''$. (b) The shear \eqref{shear} maps the same tiles onto the rectangles $Q$, $Q'$, $Q''$, and the order becomes the one of \cite[Definition 4.5]{MTT04}, formulated through the \emph{frequency intervals}. Here $P'\leq P$, \textit{i.e.} $3\o_Q\subseteq3\o_{Q'}$, while $P''\nleq P$ but $P''\lesssim P$, \textit{i.e.} $\lambda\o_Q\subseteq\lambda\o_{Q''}$ (the $\lambda$-fold dilates are not displayed).}\label{figorder}
\end{figure}

In the physical variables (Figure \ref{figorder}) these relations are of the same nature as the order between \emph{parallelogram} tiles introduced in \cite[Definition 3]{Lie09}, which is formulated through the lines crossing both vertical edges of a tile: since the shear \eqref{shear} maps lines to lines, the inclusion $c\,\o\subseteq c\,\o'$, $c\in\{3,\lambda\}$, states precisely that every such line of the $c$-fold (vertical) dilate of $P$ is, over $I'$, a line of the $c$-fold dilate of $P'$.

\begin{definition}[\textsf{Trees; overlapping and lacunary slots}]\label{deftree} Let $i\in\{1,2,3\}$ and let $\vec P_\T$ be a tri-tile of the group. An \emph{$i$-tree with top $\vec P_\T$} is a collection $\T$ of tri-tiles of the group such that
\begin{equation}\label{treedef}
P^i\leq P^i_\T\qquad\textrm{for every }\vec P\in\T\,.
\end{equation}
We write $I_\T:=I_{\vec P_\T}$ for the \emph{top interval} and $\xi^k_\T$, $k\in\{1,2,3\}$, for the centers of the three frequency intervals of the top (the \emph{top frequencies}). A \emph{tree} is an $i$-tree for some $i$; singletons are allowed, and a tree need not contain its top. An $i$-tree is said to be \emph{overlapping in the slot $i$}, and a tree is said to be \emph{lacunary in the slot $k$} if it is an $i$-tree for some $i\neq k$.
\end{definition}

\figneeds{344pt}{figtreeflat}
\begin{figure}[H]
\centering
\begin{tikzpicture}[scale=0.77]
\begin{scope}
\draw[->] (0,2)--(8.6,2) node[right]{\footnotesize $x$}; \draw[->] (0,2)--(0,9.0) node[above]{\footnotesize $\xi$};
\draw[dashed,thick] (-0.3,4)--(8.3,4) node[right]{\footnotesize $\xi^1_{\T}$};
\fill[blue!30,draw=blue] (0,3.75) rectangle (4,4.25);
\fill[blue!30,draw=blue] (4,3.75) rectangle (8,4.25);
\fill[blue!30,draw=blue] (0,3.5) rectangle (2,4.5);
\fill[blue!30,draw=blue] (4,3.5) rectangle (6,4.5);
\fill[blue!30,draw=blue] (1,3.0) rectangle (2,5.0);
\fill[blue!30,draw=blue] (6,3.0) rectangle (7,5.0);
\fill[blue!75!black,fill opacity=0.55,draw=blue!60!black] (0,3.875) rectangle (8,4.125);
\draw[dashed,thick] (-0.3,4)--(8.3,4);
\draw[thick] (0,1.85)--(0,2.15); \draw[thick] (8,1.85)--(8,2.15); \node[below] at (4,1.8){\footnotesize $I_{\T}\subseteq K_0$};
\node at (4.3,0.5){\small (a) slot $1$: an overlapping $1$-tree};
\end{scope}
\begin{scope}[xshift=11.6cm]
\draw[->] (0,2)--(8.6,2) node[right]{\footnotesize $x$}; \draw[->] (0,2)--(0,9.0) node[above]{\footnotesize $\xi$};
\fill[blue!30,draw=blue] (0,3.75) rectangle (4,4.25);
\fill[blue!30,draw=blue] (4,3.75) rectangle (8,4.25);
\fill[blue!30,draw=blue] (0,4.5) rectangle (2,5.5);
\fill[blue!30,draw=blue] (4,4.5) rectangle (6,5.5);
\fill[blue!30,draw=blue] (1,6.0) rectangle (2,8.0);
\fill[blue!30,draw=blue] (6,6.0) rectangle (7,8.0);
\fill[blue!75!black,fill opacity=0.55,draw=blue!60!black] (0,3.375) rectangle (8,3.625);
\draw[dashed,thick] (-0.3,3.5)--(8.3,3.5) node[right]{\footnotesize $\xi^2_{\T}$};
\draw[<->] (7.3,3.5)--(7.3,6.0); \draw[dotted] (7,6.0)--(7.45,6.0);
\node[anchor=west] at (7.45,5.1){\footnotesize $\approx C_02^j$};
\draw[thick] (0,1.85)--(0,2.15); \draw[thick] (8,1.85)--(8,2.15); \node[below] at (4,1.8){\footnotesize $I_{\T}$};
\node at (4.3,0.5){\small (b) slot $2$: the same tree is lacunary};
\end{scope}
\end{tikzpicture}
\caption{\small The tree of Figure \ref{figtree} after removing the common quadratic phase, \textit{i.e.} after multiplication by $e^{i\,\mathfrak{s}_ib\,2^{n-J-1}(x-x_{K_0})^2}$: the parallelograms have become the rectangles $Q^i=I_{\vec P}\times\o_i$, $|\o_i|\approx|I_{\vec P}|^{-1}$, and the top lines the top frequencies $\xi^i_\T$. (a) In an overlapping $1$-tree all the dilates $3\o_1$ contain $\xi^1_\T$ (in the picture so do the intervals $\o_1$). (b) Since $p_2=p_1-\kappa2^j$ with $|\kappa|\approx C_0$, the intervals $\o_2$ of the strict descendants lie at distance $\approx C_0|\o_2|$ on a fixed side of $\xi^2_\T$: those of different scales are disjoint and the corresponding packets are \emph{exactly orthogonal}. This is the rank one lacunarity behind the fixed-slope tree, size and energy estimates inside each group.}\label{figtreeflat}
\end{figure}
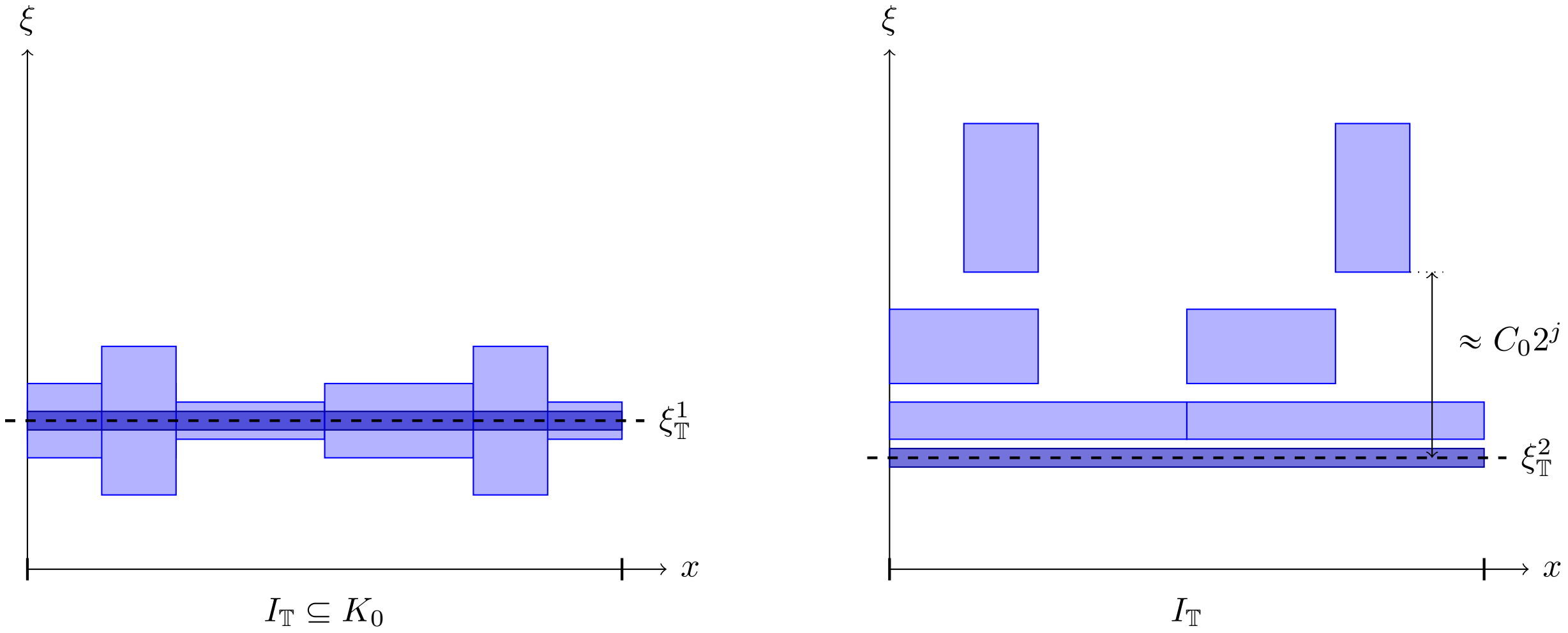

In the physical variables \eqref{treedef} states that the $i$-th tiles of the tri-tiles of an $i$-tree are stacked along the \emph{top line} $\ell^i_\T$---the central line of the $i$-th tile of the top---as in Figure \ref{figtree} (a), which, after removing the chirp, becomes Figure \ref{figtreeflat} (a); the word ``lacunary'' is justified by Lemma \ref{rankone} below.

\begin{definition}[\textsf{Strongly disjoint trees; forests}]\label{defforest} Let $i\in\{1,2,3\}$. Two trees $\T$ and $\T'$ are \emph{strongly $i$-disjoint} if:
\begin{itemize}
\item[(a)] they have no common tile in the slot $i$, \textit{i.e.} $P^i\neq P'^i$ for all $\vec P\in\T$ and $\vec P'\in\T'$;
\item[(b)] whenever $\vec P\in\T$ and $\vec P'\in\T'$ are such that $2\o_{P^i}\cap2\o_{P'^i}\neq\emptyset$, one has $I_{\vec P'}\cap I_\T=\emptyset$, and similarly with the roles of $\T$ and $\T'$ interchanged.
\end{itemize}
An \emph{$i$-forest} is a finite collection $\F$ of trees, all of them lacunary in the slot $i$, which are pairwise strongly $i$-disjoint.
\end{definition}

This is \cite[Definition 5.2]{MTT04}: the $i$-th tiles of two trees of an $i$-forest, even after doubling their heights, occupy disjoint regions of the time-frequency plane, which is the geometric source of the almost orthogonality between the trees of a forest.

\begin{definition}[\textsf{Size and energy}]\label{defsize} Let $\mathcal{Q}$ be a finite collection of tri-tiles of the group, $i\in\{1,2,3\}$ and $F\in L^2(\R)$. The \emph{size} and the \emph{energy} of $F$ in the slot $i$, relative to $\mathcal{Q}$, are
\begin{equation}\label{sizeenergy}
\operatorname{size}_i(\mathcal{Q};F):=\sup_{\T}\Big(\frac{1}{|I_\T|}\sum_{\vec P\in\T}\big|\langle F,\v^{\rm ref}_{P^i}\rangle\big|^2\Big)^{\frac12},\qquad
\operatorname{energy}_i(\mathcal{Q};F):=\sup_{\nu\in\Z}\,\sup_{\F}\,2^{\nu}\Big(\sum_{\T\in\F}|I_\T|\Big)^{\frac12},
\end{equation}
where the first supremum is taken over the trees $\T\subseteq\mathcal{Q}$ which are lacunary in the slot $i$, and the last one over the $i$-forests $\F$ of trees in $\mathcal{Q}$ such that $\big(\frac{1}{|I_\T|}\sum_{\vec P\in\T}|\langle F,\v^{\rm ref}_{P^i}\rangle|^2\big)^{1/2}\geq2^{\nu}$ for each $\T\in\F$, while the same quantity is at most $2^{\nu+1}$ for every tree $\T'\subseteq\T\in\F$.
\end{definition}

By \eqref{coeffinv}, these are the notions of size and of (modified) energy of \cite[Definitions 6.1 and 6.2]{MTT04}---in the energy only trees lacunary in the slot under consideration are admitted, as in the selection algorithm in the proof of \cite[Proposition 6.5]{MTT04}---applied to the function $e^{i\,\mathfrak{s}_ib\,2^{n-J-1}(\cdot-x_{K_0})^2}F$, to the rectangles $Q^i$ and to the Gabor packets \eqref{dechirpref}.

\subsubsection*{The reductions: rank one and sparseness} The classical theory applies to the families which have \emph{rank one} and are \emph{sparse} in the sense of \cite[Section 4]{MTT04}; for the reference group these properties hold after finitely many splittings, which we now record. We assume from now on that $C_0\geq2^{10}$.

\begin{lemma}[\textsf{Rank one}]\label{rankone} Split the scales $j$ into finitely many residue classes modulo a fixed integer, and the tri-tiles according to the value of $\kappa\in\K$. Then, within each of the resulting subfamilies of the group, the following hold for any two tri-tiles $\vec P$, $\vec P'$ with $|I_{\vec P'}|=2^{-j'}<|I_{\vec P}|$ and any $i\in\{1,2,3\}$ such that $P'^i\leq P^i$:
\begin{itemize}
\item[(i)] $P'^k\lesssim P^k$ for all $k\in\{1,2,3\}$;
\item[(ii)] if $k\neq i$, then $P'^k\nleq P^k$; more precisely, the interval $\o_{P'^k}$ lies at a distance $\approx C_02^{j'}\approx C_0|\o_{P'^k}|$ from the center of $\o_{P^k}$, on a side of it which depends only on $i$, $k$ and on the sign of $\kappa$.
\end{itemize}
Consequently, if $\T$ is an $i$-tree of one of these subfamilies, with its top in the same subfamily, and $k\neq i$, then the frequency intervals $\o_{P^k}$ of the tri-tiles of $\T$ living at different scales are pairwise disjoint, and---the top excepted---they all lie on the same side of the top frequency $\xi^k_\T$.
\end{lemma}

\begin{proof} Let $2^{-j}=|I_{\vec P}|$; by the splitting of the scales, $2^{j}\leq2^{-N}2^{j'}$ with $N$ a fixed integer, as large as we wish. We take $i=1$, the other cases being similar. The relation $3\o_{P^1}\subseteq3\o_{P'^1}$ gives $|p'^{\,\rm ref}_1-p^{\rm ref}_1|\leq30\cdot2^{j'}$, and then \eqref{sumsepref}, with the same $\kappa$ for both tri-tiles, gives
$$p'^{\,\rm ref}_2-p^{\rm ref}_2=-\kappa\,(2^{j'}-2^{j})+\theta_2\,2^{j'}\,,\qquad p'^{\,\rm ref}_3-p^{\rm ref}_3=-\kappa\,(2^{j'}-2^{j})+\theta_3\,2^{j'}\,,\qquad|\theta_2|\leq30\,,\ |\theta_3|\leq60\,.$$
Since $2^9\leq|\kappa|\leq 2^3C_0$ while the intervals $\o_{P'^k}$ have half-length $10\cdot2^{j'}$, the first term dominates: for $N\geq3$ every $\xi\in\o_{P'^k}$, $k\in\{2,3\}$, satisfies $\frac{|\kappa|}{2}2^{j'}\leq-{\rm sgn}(\kappa)\,(\xi-p^{\rm ref}_k)\leq2|\kappa|2^{j'}$. This gives (ii), and also (i) since $\lambda\geq C_0$. For the last assertion we apply this to $\vec P=\vec P_\T$: the intervals $\o_{P'^k}$ of two tri-tiles of $\T$ living at the scales $j'<j''$ are contained in two regions of the above form, which are disjoint because $2^{j''}\geq2^3\,2^{j'}$, and neither of which meets $\o_{P^k_\T}$.
\end{proof}

\noindent\textsf{Sparseness and the unit-area convention.} For a fixed spatial cell $I_{\vec P}$ and a fixed frequency $\xi_0$ in one slot, the condition $\xi_0\in\o_i$ together with the gap and the sum relations determines $p_2$ up to $O(2^j)$; the mismatch index $d$ then determines $l$ up to $O(1)$ choices, because $l+d=\lfloor p_2/2^{j+m}\rfloor$ and $2^j\leq 2^{j+m}$ (recall Observation \ref{obstri} iv)); with $l$ fixed, there are $O(1)$ choices of $u$. Thus the bands $\o_{P^i}$ may be put inside the concentric $\frac{9}{10}$-dilates of intervals of a fixed dyadic length $L\,2^j$ in finitely many shifted grids (the margin required of the Fourier support of a wave-packet in \cite[Definition 4.7]{MTT04}), with $L$ an absolute constant and $C_0\gg L$. Fix the grid shifts and the differences of the rounded indices $v_1-v_2$ and $v_3-2v_2$; these have only finitely many possibilities by the sum relation and the gap. Each rounded band then determines the other two at that scale. The multiplicity at the same spatial cell is bounded by the preceding count. Coloring these multiplicities, and splitting the grid cubes and scales into sparse subfamilies as in \cite[Section 4]{MTT04}, gives the usual rank one family: the rounding moves the frequency centers by $O(L\,2^j)$, so that, as $C_0\gg L$, the proof of Lemma \ref{rankone} applies to the rounded bands as well (with the sparseness constant large compared with the dilation factor $\lambda$; in \cite{MTT04} these are $10^9$ and $10^7$, and only their relative size matters). For the unit-area convention of the forest lemma use the leftmost dyadic subinterval of $I_{\vec P}$ of length $2^{-j}/L$ as its auxiliary label (take $L$ a fixed dyadic integer). In each sparse family the order relations, the trees and their tops, the sizes and the energies are all formed with these labels. A packet adapted to $I_{\vec P}$ is adapted to its label with constants depending only on $L$; the two spatial averages are comparable and the two normalizations differ by $L^{1/2}$. Thus the forest estimate below controls the sum with its original intervals, without requiring that its auxiliary trees coincide with trees of the original intervals. All top intervals still lie inside $K_0$. For a union of several of these finitely many sparse families, the sizes and the energies in \eqref{forestbd} stand for the maxima over the families.

\subsubsection*{The forest estimate} With the above definitions and reductions, the tree estimate, the size selection algorithm and the energy lemma of \cite{LT97,LT99,MTT02} apply to the group $\vec{\P}(n,K_0,b,d)$ in their \emph{fixed-slope case}, with the reference packets \eqref{refpacket} in place of the Gabor packets. Indeed, in each slot the common quadratic factor cancels in the inner products $\langle\v^{\rm ref}_{P^i},\v^{\rm ref}_{P'^i}\rangle$, which are therefore the inner products of ordinary Gabor packets whose Fourier transforms are compactly supported: packets with disjoint intercept bands are \emph{exactly orthogonal}, and the remaining inner products have Schwartz spatial tails. We summarize the outcome:

\begin{proposition}[\textsf{Forest estimate in a reference group}]\label{forest} Let $\mathcal{Q}$ be a collection of tri-tiles of the group $\vec{\P}(n,K_0,b,d)$---in particular the whole group, which is finite---and let $F_1,F_2,F_3\in L^2(\R)$. Then for any $\theta_1,\theta_2,\theta_3\in(0,1)$ with $\theta_1+\theta_2+\theta_3=1$ one has
\begin{equation}\label{forestbd}
\sum_{\vec{P}\in\mathcal{Q}}\frac{1}{|I_{\vec{P}}|^{\frac12}}\prod_{i=1}^3\big|\langle F_i,\v^{\rm ref}_{P^i}\rangle\big|\lesssim\prod_{i=1}^3\operatorname{size}_i(\mathcal{Q};F_i)^{\theta_i}\,\operatorname{energy}_i(\mathcal{Q};F_i)^{1-\theta_i}\,,
\end{equation}
where moreover
\begin{equation}\label{sizeenergybd}
\operatorname{size}_i(\mathcal{Q};F_i)\lesssim_D\sup_{\vec P\in\mathcal{Q}}\Av_D(F_i)(I_{\vec P})\,,\qquad \operatorname{energy}_i(\mathcal{Q};F_i)\lesssim\|F_i\|_{L^2}\,,
\end{equation}
for every $D\geq1$, with $\Av_D$ as in \eqref{avgdef}.
\end{proposition}

For the assertion in precisely this form see \cite[Proposition 6.5 and Lemmas 6.7--6.8]{MTT04}, after removing the common quadratic phase and the finite splittings above. The proof of the size bound there uses the localized weak $(1,1)$ square-function estimate with the weighted $L^1$ norm of the input, hence also gives \eqref{sizeenergybd} for general $F_i$. The combinatorial estimate applies to absolute values because the sizes and the energies depend only on coefficient magnitudes. In the language of the physical variable, this is an application of the tree proof to ordinary dyadic intervals and to quadratic parallelograms with a common slope within each group.

\subsection{Summation of the group energies}\label{groupenergy}

For this step only, we insert in slot $i$ a smooth Fourier cut-off $\mathcal{P}^{(i)}_b$ equal to one on the reference intercept band, \textit{i.e.} on the interval of radius $C(1+|d|)2^{n-J}$ centered at $\mathfrak{s}_ib\,2^{n-J}$, and supported in twice this interval. It acts \emph{after} removing the reference quadratic and is a device for the energy estimate, not a change to the physical input bands in the model: by \eqref{dechirpref} and by the above location of the reference intercepts, for every $\vec{P}$ in the group
\begin{equation}\label{insertP}
\big\langle F_i,\v^{\rm ref}_{P^i}\big\rangle=\Big\langle\mathcal{P}^{(i)}_b\Big(e^{i\,\mathfrak{s}_ib\,2^{n-J-1}(\cdot-x_{K_0})^2}F_i\Big),\,e^{i\,\mathfrak{s}_ib\,2^{n-J-1}(\cdot-x_{K_0})^2}\v^{\rm ref}_{P^i}\Big\rangle\,.
\end{equation}
Next we localize an annular input $F_i$ by a smooth partition of unity $\{\chi_{K_0+s}\}_{s\in\Z}$ at the scale $2^{-J}$, $\chi_{K_0+s}(x)=\chi\big(2^J(x-x_{K_0})-s\big)$, and keep each shift $s$ fixed for the estimate. By \eqref{insertP} and the energy bound in \eqref{sizeenergybd}, the relevant energy of the group $\vec{\P}(n,K_0,b,d)$---and of each of its subcollections---in slot $i$ with input $\chi_{K_0+s}F_i$ is bounded by
\begin{equation}\label{relenergy}
\mathcal{E}^{(i)}_{n,K_0,b,s}:=\Big\|\mathcal{P}^{(i)}_b\Big(e^{i\,\mathfrak{s}_ib\,2^{n-J-1}(\cdot-x_{K_0})^2}\,\chi_{K_0+s}F_i\Big)\Big\|_{L^2}\,.
\end{equation}

\begin{lemma}[\textsf{Square sum of the group energies}]\label{sqsum} Fix $n$, $K_0$, $s$ and $i$. Then
\begin{equation}\label{sqsumbd}
\sum_{b}\big(\mathcal{E}^{(i)}_{n,K_0,b,s}\big)^2\lesssim\big(1+|d|\big)^{C}\,\big(1+|s|\big)\,\|\chi_{K_0+s}F_i\|_{L^2}^2\,.
\end{equation}
\end{lemma}

\begin{proof} Assume first that $(1+|s|)2^{-J}\leq c$ is small. We use an enlarged cut-off $\tilde{\chi}_{K_0+s}$, equal to one on $\supp\chi_{K_0+s}$, and consider the operator $T:u\mapsto\big(T_bu\big)_b$, $T_bu:=\mathcal{P}^{(i)}_b\big(e^{i\,\mathfrak{s}_ib\,2^{n-J-1}(\cdot-x_{K_0})^2}\tilde{\chi}_{K_0+s}u\big)$, whose inputs are the functions $u=\chi_{K_0+s}F_i$. The $TT^*$ entry between the parent bands $b$ and $b'$ has, apart from the two cut-offs $\mathcal{P}^{(i)}_b(\xi)$, $\mathcal{P}^{(i)}_{b'}(\eta)$, the Fourier kernel
\begin{equation}\label{TTkernel}
\mathcal{T}_{b,b'}(\xi,\eta):=\int_{\R}\tilde{\chi}_{K_0+s}(x)^2\,e^{i\left[(\eta-\xi)x+\mathfrak{s}_i(b-b')2^{n-J-1}(x-x_{K_0})^2\right]}\,dx\,.
\end{equation}
When $|b-b'|\gg1+|d|$, $\xi$ and $\eta$ lie near $\mathfrak{s}_ib\,2^{n-J}$ and $\mathfrak{s}_ib'2^{n-J}$ respectively (within $2C(1+|d|)2^{n-J}$), and the derivative of the phase, $(\eta-\xi)+\mathfrak{s}_i(b-b')2^{n-J}(x-x_{K_0})$, has magnitude $\gtrsim 2^{n-J}|b-b'|$ since $|x-x_{K_0}|\lesssim(1+|s|)2^{-J}\leq c$ is small. Integration by parts at the scale $2^{-J}$ bounds the kernel by $C_M2^{-J}(1+2^{n-2J}|b-b'|)^{-M}$. Applying Schur's test first in the frequency intervals, whose widths are $O((1+|d|)2^{n-J})$, and then in $b'$, and using $2^{n-2J}\geq1$ from \eqref{keyrel},
$$\sup_b\sum_{|b-b'|\gg1+|d|}(1+|d|)2^{n-J}\cdot C_M2^{-J}\big(1+2^{n-2J}|b-b'|\big)^{-M}\lesssim(1+|d|)\sum_{k\neq0}2^{n-2J}\big(1+2^{n-2J}|k|\big)^{-M}\lesssim1+|d|\,,$$
which proves the square-sum bound for the far pairs. For the near pairs $|b-b'|\lesssim1+|d|$ we use the $L^2$ operator norm of each entry (which is $O(1)$) and their bounded count $O(1+|d|)$. If $(1+|s|)2^{-J}\geq c$, there are $O(2^{J})=O(1+|s|)$ relevant parent bands $b$ and each term is bounded by $\|\chi_{K_0+s}F_i\|_2^2$, so the crude bound suffices, with the polynomial cost in $s$ displayed in \eqref{sqsumbd}.
\end{proof}

Summing over $K_0$ at fixed $s$ uses the bounded overlap of the shifted cut-offs, $\sum_{K_0}\|\chi_{K_0+s}F_i\|_2^2\lesssim\|F_i\|_2^2$, and summing over $n$ uses the annular Plancherel estimate \eqref{annplanch}. Thus
\begin{equation}\label{energysum}
\sum_{n}\sum_{K_0}\sum_{b}\big(\mathcal{E}^{(i)}_{n,K_0,b,s}\big)^2\lesssim(1+|d|)^C(1+|s|)\,\|f_i\|_{L^2}^2\,:
\end{equation}
\emph{the energies have a square sum}, up to the polynomial costs just listed.

For the sizes no auxiliary projection is needed. Indeed, on the support of $\chi_{K_0+s}$ one has $\dist(x,I_{\vec P})\gtrsim(|s|-2)2^{-J}\geq(|s|-2)|I_{\vec P}|$ for every $I_{\vec P}\subseteq K_0$, while the annular projections \eqref{annproj} have kernels at the scale $2^{-n}\leq|I_{\vec P}|$; thus, by \eqref{sizeenergybd} applied with a higher weight order,
\begin{equation}\label{sizebd}
\operatorname{size}_i\big(\vec{\P}(n,K_0,b,d);\,\chi_{K_0+s}(f_i)_n\big)\lesssim_{M,D}(1+|s|)^{-M}\sup_{\vec P\in\vec{\P}(n,K_0,b,d)}\Av_D(f_i)(I_{\vec P})\,,
\end{equation}
and the same bound holds for every subcollection of the group, with the supremum taken over its tri-tiles.

\subsection{The quadratic comparison error}\label{comperror}

We now return from the reference packets to the intrinsic packets, that is, to the refined model \eqref{mainrmonhybtrit}. By Lemma \ref{complemma}, for each tile $P^i$ of a tri-tile $\vec P$ at the scale $j$ we have
\begin{equation}\label{compsplit}
\big|\langle F,\v_{P^i}\rangle\big|\leq\big|\langle F,\v^{\rm ref}_{P^i}\rangle\big|+2^{-2(j-J)}\,\big|\langle F,\Psi_{P^i}\rangle\big|\,,
\end{equation}
where $\Psi_{P^i}$, the \emph{normalized difference packet}, is obtained from the reference packet \eqref{refpacket} by replacing its amplitude $\v^{(i)}$ with the amplitude $\Psi^{(i)}_P$ of Lemma \ref{complemma}. Expanding the product of the three coefficients in \eqref{mainrmonhybtrit}, the refined model is bounded by its \emph{reference model}---in which all three coefficients are taken against the reference packets, and which is treated in Section \ref{restricted}---plus seven \emph{comparison terms}, in each of which at least one slot carries a normalized difference packet together with the factor $2^{-2(j-J)}$. The difference amplitudes $\Psi^{(i)}_P$ are uniformly Schwartz but need not have compact Fourier support, so that no exact orthogonality across the scales is available for them. However, because of the geometric gain, none is needed: we estimate the comparison terms \emph{one scale at a time}, by means of the following

\begin{lemma}[\textsf{One-scale Bessel inequality}]\label{bessellemma} Fix $n$, $j\in\J_n$, $d\in\Z$, $\kappa\in\K$ and a slot $i$, and for each tri-tile $\vec P\in\bigcup_{l\sim2^j}\vec{\P}^{\,l,\kappa,d}_{j,m}$ let $\psi_P$ be either the intrinsic packet $\v_{P^i}$, or the reference packet $\v^{\rm ref}_{P^i}$, or the normalized difference packet $\Psi_{P^i}$. Then, for every dyadic interval $I$ of length $2^{-j}$ and every $D\geq1$,
\begin{equation}\label{bessel}
\sum_{\vec{P}\,:\,I_{\vec P}=I}\big|\langle F,\psi_P\rangle\big|^2\lesssim_D\int_\R|F|^2\,\ci_I^{D}\qquad\textrm{and}\qquad\sup_{\vec{P}\,:\,I_{\vec P}=I}\frac{|\langle F,\psi_P\rangle|}{|I|^{\frac12}}\lesssim_D\Av_D(F)(I)\,.
\end{equation}
\end{lemma}

\begin{proof} The second estimate is immediate. For the first one, absorbing a smooth weight comparable to $\ci_I^{-D/2}$ in the amplitudes, it is enough to prove the unweighted Bessel inequality, and by Schur's test this follows once we show that for two tri-tiles $\vec P,\vec P'$ with $I_{\vec P}=I_{\vec P'}=I$ one has
\begin{equation}\label{gram}
\big|\langle\psi_P,\psi_{P'}\rangle\big|\lesssim_M\big(1+2^{-j}|p_2-p_2'|\big)^{-M}\,,
\end{equation}
since, for $r,d,\kappa$ fixed, every half-open frequency interval of length $2^j$ contains only $O(1)$ intercepts $p_2$: it meets at most two of the bands $(l+d)2^{j+m}+[0,2^{j+m})$ because $2^{j+m}\geq 2^j$, and within each such band the intercepts $p_2=u2^j-l2^mr$ are $2^j$-separated. In order to see \eqref{gram}, we pass to the variable $y=2^jx-r$, in which the product of the two phases is $e^{i(\mathfrak{a}y-\mathfrak{b}y^2)}$ with
$$\mathfrak{a}=2^{-j}(p_i-p_i')\in\{2^{-j}(p_2-p_2'),\,2^{1-j}(p_2-p_2')\}\qquad\textrm{and}\qquad\mathfrak{b}=\frac{\mathfrak{s}_i}{2}\,(A-A')\,2^{-2j}\,.$$
Here $A$ and $A'$ are the curvatures of the two packets $\psi_P$ and $\psi_{P'}$: $l\,2^{j+m}$ for an intrinsic packet and $b\,2^{n-J}$---with $b$ the index of the parent band---for a reference or normalized difference packet, independently in the two slots; hence $|A-A'|\leq |l-l'|2^{j+m}+2^{n-J}$.
Since $|l-l'|2^{j+m}\leq|p_2-p_2'|+2^{j+m}$ and the differences between the band centers $l\,2^{j+m}$, $l'2^{j+m}$ and the left endpoints of their respective parent bands belong to $[0,2^{n-J})$, by \eqref{small} and \eqref{compcost} we have $|\mathfrak{b}|\lesssim2^{-j}|\mathfrak{a}|+1$. If $|\mathfrak{a}|\lesssim1$ there is nothing to prove. Otherwise we split the integral by means of a smooth cut-off adapted to the region $|y|\leq\frac{|\mathfrak{a}|}{4|\mathfrak{b}|}$ (no splitting is needed if $\mathfrak{b}=0$): on this region the derivative of the phase is at least $\frac{|\mathfrak{a}|}{2}$ in modulus and each integration by parts gains a factor $|\mathfrak{a}|^{-1}+|\mathfrak{b}||\mathfrak{a}|^{-2}\lesssim|\mathfrak{a}|^{-1}$, while on the complementary region one has $|y|\gtrsim\min\{2^j,|\mathfrak{a}|\}\gtrsim|\mathfrak{a}|^{\frac12}$---recall that $|\mathfrak{a}|\lesssim 2^{j+m}\leq2^{2j}$---and the Schwartz decay of the amplitudes applies.
\end{proof}

We notice that the value of $\kappa$ plays no role in the above proof; in particular, Lemma \ref{bessellemma} applies as well to the triples of the raw model \eqref{oldmodel}, as claimed in Observation \ref{onescaleobs}.

Fix now $n$, $j\in\J_n$, $d$ and $\kappa$. By Lemma \ref{bessellemma} (with weight order $2D$ for its square estimate) and Cauchy--Schwarz, for any choice of the packets $\psi^i_P\in\{\v_{P^i},\v^{\rm ref}_{P^i},\Psi_{P^i}\}$ and for any choice of the slot $i_0$ we have
\begin{equation}\label{packetonescale}
\sum_{\vec{P}\in\bigcup_{l\sim 2^j}\vec{\P}^{\,l,\kappa,d}_{j,m}}\frac{1}{|I_{\vec P}|^{\frac12}}\prod_{i=1}^3\big|\langle F_i,\psi^i_{P}\rangle\big|\lesssim\sum_{|I|=2^{-j}}\Av_D(F_{i_0})(I)\,\big\|F_{i_1}\,\ci_I^{D}\big\|_{L^2}\,\big\|F_{i_2}\,\ci_I^{D}\big\|_{L^2}\,.
\end{equation}
This is---up to the harmless replacement of $\mathbf{1}_{5I}$ by the weight $\ci_I^{D}$, for which $\sum_{|I|=2^{-j}}\|F\ci_I^D\|_2^2\lesssim\|F\|_2^2$---the estimate \eqref{onescaleloc}. Consequently, fixing $i:=j-J\geq0$, so that to each annulus $n$ there corresponds one spatial scale, the argument in the proof of Lemma \ref{onescalesum} shows that the sum over $n$ of the comparison terms is of restricted type $\vec\a$ for every $\vec\a\in\mathcal{R}_s$, with the major subset \eqref{majorsubset} and with the constant $\lesssim2^{-2i}$, uniformly in $d$. Summing over $i\geq0$, over $\kappa\in\K$ and then over $d\in\Z$ with the weights $(1+|d|)^{-M}$, we conclude that \emph{the difference between the refined model \eqref{mainrmonhybtrit} and its reference model obeys the restricted type estimates of Theorem \ref{mainmodel}}. We stress that this step estimates packets with different slopes without assuming any orthogonality between tiles of different scales: only the reference packets will use the exact orthogonality.

\subsection{The restricted summation: end of the proof of Theorem \ref{mainmodel}}\label{restricted}

In view of Section \ref{comperror} it remains to treat the reference model. Let $E_1,E_2,E_3\subseteq\R$ be sets of finite measure, let $s_0\in\{1,2,3\}$ be the \emph{bad slot} and $E'_{s_0}=E_{s_0}\setminus\O$ the major subset \eqref{majorsubset}, and take $|f_i|\leq\mathbf{1}_{E_i}$ for $i\neq s_0$ and $|f_{s_0}|\leq\mathbf{1}_{E'_{s_0}}$. We proceed in several steps.

\medskip
\noindent\textsf{Step 1: fixing the parameters.} We fix the mismatch index $d$ and the auxiliary parameters $(k,\varrho,\vartheta)$ of the amplitudes. In each group $\vec{\P}(n,K_0,b,d)$ we write $|\langle(f_i)_n,\v^{\rm ref}_{P^i}\rangle|\leq\sum_{s_i\in\Z}|\langle\chi_{K_0+s_i}(f_i)_n,\v^{\rm ref}_{P^i}\rangle|$ and we also fix the three shifts $s_1,s_2,s_3$. Finally, we organize the tri-tiles according to their \emph{depth} $\b\geq0$, defined by $1+\frac{\dist(I_{\vec P},\O^c)}{|I_{\vec P}|}\approx2^{\b}$, and we fix $\b$.

\medskip
\noindent\textsf{Step 2: the sizes.} By \eqref{sizebd} and by the definition of $\O$, at the depth $\b$ the sizes of the good slots $i\neq s_0$ are bounded by $C(1+|s_i|)^{-M}\,2^{\b}\,\frac{|E_i|}{|E_{s_0}|}$ (we center the average at a nearby point of $\O^c$, where the maximal function is small), while the size of the bad slot is bounded by $C(1+|s_{s_0}|)^{-M}\,2^{-(D-1)\b}$ (the weight is integrated off $\O$, since $E'_{s_0}\cap\O=\emptyset$).

\medskip
\noindent\textsf{Step 3: the forest estimate and the summation over the groups.} We apply the forest estimate \eqref{forestbd} to the tri-tiles of depth $\b$ of each group, followed by H\"older's inequality over the groups $(n,K_0,b)$ with the exponents $\frac{2}{1-\theta_i}$ (notice that $\sum_i\frac{1-\theta_i}{2}=1$), and by the energy square sum \eqref{energysum}:
\begin{align}\label{finalsum}
\sum_{(n,K_0,b)}\prod_{i=1}^3\operatorname{size}_i^{\theta_i}\,\operatorname{energy}_i^{1-\theta_i}&\leq\prod_{i=1}^3\Big(\sup_{(n,K_0,b)}\operatorname{size}_i\Big)^{\theta_i}\Big(\sum_{(n,K_0,b)}\operatorname{energy}_i^2\Big)^{\frac{1-\theta_i}{2}}\nonumber\\
&\lesssim_{d,s}\ 2^{\b(1-\theta_{s_0})-(D-1)\b\theta_{s_0}}\,\prod_{i\neq s_0}|E_i|^{\frac{1+\theta_i}{2}}\,|E_{s_0}|^{-\frac{1-\theta_{s_0}}{2}}\,,
\end{align}
where we used $\sum_{i\neq s_0}\theta_i=1-\theta_{s_0}$ and $\|f_i\|_2\leq|E_i|^{\frac12}$, and where, taking the size decay in \eqref{sizebd} of order at least $M/\min_i\theta_i$, the implicit constant is bounded by $(1+|d|)^{C}\prod_i(1+|s_i|)^{C-M}$.

\medskip
\noindent\textsf{Step 4: the summation over the parameters.} Choosing $D$ with $(D-1)\theta_{s_0}>1-\theta_{s_0}$ we sum over the depths $\b\geq0$; then we sum over the shifts $s_1,s_2,s_3$, over $d$ with the weights $(1+|d|)^{-M}$, and over the auxiliary parameters of the amplitudes. The powers of the measures are $\frac{1+\theta_i}{2}$ in the good slots and $-\frac{1-\theta_{s_0}}{2}$ in the bad slot, exactly as in Proposition \ref{LiRWT}; thus the reference model is of restricted type $\vec\a$ for every $\vec\a\in\mathcal{R}_{s_0}$, with the major subset \eqref{majorsubset}.

\medskip
Together with the conclusion of Section \ref{comperror} this proves the absolute summability of the refined model \eqref{mainrmonhybtrit}, that is, Theorem \ref{mainmodel}. Adding the restricted type estimates for the remainders obtained in Section \ref{onescale}---all with the same major subset---we obtain the restricted type estimates of Theorem \ref{main1hybr}, and Lemma \ref{interpolemma} gives \eqref{mainrmonhyb} and its analogue for $\frac23<r<1$.

\begin{observation}[\textsf{Truncations}]\label{obstrunc} All the above estimates are uniform with respect to finite truncations: if only the scales $j\leq j_{max}$ are retained, then at each annulus $n$ the retained scales form a subinterval of $\J_n$, the telescoping identity \eqref{telescoping} is applied on this subinterval, and the resulting endpoint terms still have one spatial scale per annulus---see Observation \ref{onescaleobs}; the refined model is simply restricted to a subfamily of tri-tiles.
\end{observation}

\section{General $a$ and the exceptional value $a=-\frac12$}\label{amezzo}

\subsection{The modifications for a general $a\in\R\setminus\{0,-1\}$}\label{generala}

Sections \ref{TRplus}--\ref{tritiles} were written for $a=1$. For a general $a$ the curve is $\g(t)=at+t^2$, the frequency of $f$ is tied to $a$ times the frequency of $g$, and the frequency of $h$ to $(1+a)$ times that of $g$; $C_0=C_0(a)$ is taken large enough. The required changes are the following.

\begin{itemize}
\item[(G1)] \textsf{Section \ref{TRplus}.} In the single scale estimate the stationary phase is $-\frac{(\xi-a\eta)^2}{4\eta}$, the difference cut-off is $\phi(\frac{\xi-a\eta}{2^{j+m}})$, and the mixed derivative is \eqref{l2bdgen}, with leading factor $2a+1$; for $a\neq-\frac12$ Theorem \ref{ctrlLsmall} holds verbatim, with $j_0=j_0(a)$. The fixed band widths and interval enlargements below may depend on $a$. In Lemma \ref{bandlemma} the band pieces of $f$ and $h$ are centered at $al\,2^{j+m}$ and $(1+a)l\,2^{j+m}$, and in Lemma \ref{localcrude} the changes of variables have Jacobians $a+2t$ and $1+a+2t$, bounded away from zero for $|t|\leq2^{2-C_0}$ since $a\notin\{0,-1\}$. The frequency annuli of the three inputs at fixed $m-j$ are disjoint in $m$ after splitting into $O(1)$ residue classes, exactly as before.

\item[(G2)] \textsf{Sections \ref{twomod}--\ref{model}: the linearized form and the quadratic modulation.} The identity of Lemma \ref{alias} is unchanged, since it concerns only the translation by $t^2$ of the second input: $\L^\sigma_{j,m,l}(f,g,h)=\iint f_n(x-t)e^{i\,l\,2^{j+m}t^2}g_{j,l}(x+at)\overline{h_n(x)}\sigma_j(t)\,dt\,dx$. The quadratic identity \eqref{quadid} is replaced by
\begin{equation}\label{quadidgen}
q_1(x-t)+q_2(x+at)-q_3(x)=-l\,2^{j+m}t^2\,,\qquad q_i(x):=-\frac{c_i}{2}x^2\,,
\end{equation}
with $(c_1,c_2,c_3):=l\,2^{j+m+1}\big(\frac{1}{1+a},\,\frac{1}{a(1+a)},\,\frac{1}{a}\big)$, which is exact and has $c_3=c_1+c_2$ (compare the coefficients of $x^2$, $xt$ and $t^2$). The modulated inputs are $F_l=e^{-iq_1}f_n$, $G_l=e^{-iq_2}g_{j,l}$, $H_l=e^{-iq_3}h_n$, and the flat form \eqref{flat} has multiplier $\hat\sigma(2^{-j}(\xi-a\eta))$, supported in the strip $\{C_0\leq 2^{-j}|\xi-a\eta|\leq4C_0\}$. The Whitney squares of Section \ref{whitney} are taken relative to the line $\xi=a\eta$, and the third cut-off is centered at $u_1+u$ as before. The wave-packets of the tri-tile have the intrinsic slopes $-c_1,-c_2,-c_3$, in the ratio $a:1:(1+a)$, all on the same physical interval; the modified amplitude of Lemma \ref{modwin} is computed with $c_2$ in place of $l\,2^{j+m}$ (so that $\frac{c_2}{2^{2j+m}}=\frac{2l2^{-j}}{a(1+a)}=O_a(1)$ and $\frac{c_2}{2^{2(j+m)}}=O_a(2^{-m})$; accordingly, the constant $\delta_0=\delta_0(a)$ in \eqref{varpi} is taken so small that $16\,\delta_0\leq|a(1+a)|$, which keeps the frequency support of the modified amplitude inside $[-9,9]$, as in Lemma \ref{modwin} (a)), the mismatch index being $d=\lfloor\frac{p_2}{2^{j+m}}\rfloor-l$ with $p_2$ the intercept of the second packet at $x_r$.

\item[(G3)] \textsf{Section \ref{tritiles}: tri-tiles and groups.} The slopes are $-\mathfrak{s}_il\,2^{j+m}$ with $(\mathfrak{s}_1,\mathfrak{s}_2,\mathfrak{s}_3)=\big(\frac{2}{1+a},\frac{2}{a(1+a)},\frac2a\big)$, $\mathfrak{s}_3=\mathfrak{s}_1+\mathfrak{s}_2$; the sum relation $p_3=p_1+p_2$ and the separation $p_1-ap_2=2^j(u_1-au)$, $|u_1-au|\approx C_0$, replace \eqref{sumsep}. The grouping under physical ancestors and parent bands is unchanged, the reference packets have curvature $-\mathfrak{s}_ib\,2^{n-J}$, the comparison lemma holds with constants depending on $\max_i|\mathfrak{s}_i|$, and after removing the common quadratic phase the reference group is an ordinary rank one family with singular line $\xi=a\eta$, whose three coordinate projections are non-degenerate since $a\notin\{0,-1\}$ (see \cite[Section 4]{MTT04}). In order to index the separation by finitely many integers take $u_1=\lfloor au\rfloor+\kappa$: the true normalized gap is $\kappa-\{au\}$. Thus at fixed spatial interval and fixed one-coordinate band, the gap and sum determine $p_2$ to $O_a(2^j)$, and fixed mismatch $d$ determines $l$ to $O_a(1)$. This gives the same fixed-scale sparsity: the multiplicities are bounded, and after a finite coloring each tile of each slot belongs to a single tri-tile. As for Lemma \ref{rankone}, at a fixed $\kappa$ put $D:=p_1-ap_2=2^j(\kappa-\{au\})$, so that $(p_1,p_2,p_3)=p_2\,(a,1,1+a)+D\,(1,0,1)$, and likewise for the reference intercepts, since $\mathfrak{s}_1=a\,\mathfrak{s}_2$. If two tri-tiles living at the scales $j<j'$ satisfy $P'^i\leq P^i$, then, writing $\Delta$ for the difference between the corresponding quantities and $(e_1,e_2,e_3):=(a,1,1+a)$, we have $|\Delta p_i|\lesssim2^{j'}$, $\Delta D=\kappa(2^{j'}-2^j)+O(2^{j'})$ and, for $k\neq i$,
$$\Delta p_k=\frac{e_k}{e_i}\,\Delta p_i+\nu_{k,i}\,\Delta D\qquad\textrm{with}\qquad|\nu_{k,i}|=\frac{1}{|e_i|}\,.$$
Hence Lemma \ref{rankone} holds once the constants are chosen in this order: $C_0$ large depending on $a$ and on the rounding length $L$; then the dilation factor $\lambda$ of the broad order large depending on $a$ and $C_0$ (the choice $\lambda=C_0$ is specific to $a=1$); finally the scale separation and the sparseness constant large depending on $\lambda$. In the group energy estimate the frequency centers are $e_ib\,2^{n-J}$, where $(e_1,e_2,e_3)=(a,1,1+a)$, whereas the curvatures are $-\mathfrak{s}_ib\,2^{n-J}$. Indeed $p_2=l\,2^{j+m}+O((1+|d|)2^{j+m})$ implies $p_i^{\rm ref}=e_ib\,2^{n-J}+O_a((1+|d|)2^{n-J})$ by the gap, the sum and the removal of the common quadratic phase. Center the three group projections there; in the $TT^*$ argument take the small-patch threshold so that $|\mathfrak{s}_i(x-x_{K_0})|\leq|e_i|/4$. The far pairs of parent bands then have phase derivative $\gtrsim_a 2^{n-J}|b-b'|$ as before; the complementary spatial shifts have the same polynomial bound. The remaining forest and comparison estimates are unchanged, with constants depending on $a$.
\end{itemize}

\subsection{The exceptional value $a=-\frac12$: the affected range}\label{amezzolist}

For $a=-\frac12$ the second input sits, to first order, at the midpoint of the first and third inputs, which is reflected in the vanishing of the leading term of \eqref{l2bdgen}. The spatial dominant component $\L^S_{H,+}$ is not affected, since Sections \ref{twomod}--\ref{tritiles} use only $a\notin\{0,-1\}$. For the frequency dominant pieces with $m\geq2j$, Proposition \ref{cubicprop} and Sections \ref{grouping}--\ref{TRconcl}, run with $d=m-2j$ in place of $i=m-j$, give the restricted type estimates. What remains is the wedge $j\leq m<2j$. Here Proposition \ref{cubicprop} yields no decay, and the analysis of Sections \ref{twomod}--\ref{tritiles} is not available either. Indeed, the latter rests on the curvature--modulation trade-off \eqref{introtrade}, which requires the smallness condition \eqref{small}; on the wedge we have $m\geq j$, hence $2^{j+m}\cdot2^{-2j}=2^{m-j}\geq1$: at the frequency resolution $2^{j+m}$ the factor $e^{i(\eta-l\,2^{j+m})t^2}$ of Step 1 in Section \ref{direct} is no longer a harmless multiplier for $|t|\approx2^{-j}$. Equivalently, the exact identity of Lemma \ref{alias} (a) only covers the range $|t|\leq(\frac{\delta_0}{2})^{\frac12}2^{-\frac{j+m}{2}}\leq2^{-j-2}$, which does not meet the support of $\rho_j$. Consequently, for $a=-\frac12$ the proof of Theorem \ref{main1} is reduced to the bound for this wedge, Theorem \ref{excthm} below.

\headneeds{110pt}\subsection{The cubic transitional range at $a=-\frac12$: cubic wave-packets}\label{excsec}

Let $a=-\frac12$, $b=1$, so that $\g(t)=-\frac t2+t^2$. We treat the wedge
\begin{equation}\label{Lmid}
\L^{mid}:=\sum_{j\geq C_0}\ \sum_{j\leq m<2j}\L_{j,m}\,,\qquad\textit{i.e.}\qquad n=m+2j\in[3j,4j)\,,\quad j\in\J^{mid}_n:=\Big\{j\geq C_0\,:\,\frac n4<j\leq\frac n3\Big\}\,.
\end{equation}

\begin{theorem}\label{excthm} Let $a=-\frac12$. The form $\L^{mid}$ obeys, for every $s\in\{1,2,3\}$ and $\vec\a\in\mathcal{R}_s$, the restricted type estimate \eqref{rwtdef} with the major subset \eqref{majorsubset}, with constants uniform on compact subsets of $\mathcal{R}_s$ and uniform for finite truncations of \eqref{Lmid}. Consequently $\L^{mid}$ satisfies the conclusions of Lemma \ref{interpolemma}.
\end{theorem}

The proof follows, step by step, the scheme of Sections \ref{twomod}--\ref{tritiles}, with \emph{cubic} wave-packets---whose time-frequency portraits are neighborhoods of parabolic arcs---in place of the quadratic ones. As explained in the philosophical outlook of Section \ref{structure}, these wave-packets are produced by means of a local cubic chart, that is, through a mixture of the approaches \textsf{(I)} and \textsf{(II)}. The key ideas are outlined in the Appendix.

\section{Proof of Theorem \ref{main1}}\label{proofmain1}

Let $a\in\R\setminus\{0,-1\}$, $b\in\R\setminus\{0\}$ and $p,q,r$ as in Theorem \ref{main1}. By Observation \ref{Unifb} we may assume $b=1$.

\medskip
\noindent\textsf{Step 1: truncations.} For $N\in\N$ let $H_N(f,g)(x):=\sum_{|j|\leq N}\int_{\R}f(x-t)\,g(x+at+t^2)\,\rho_j(t)\,dt$. For Schwartz inputs these converge pointwise to the principal value \eqref{bht}: the truncated kernels $\sum_{|j|\leq N}\rho_j$ are odd, bounded by $\frac{C}{|t|}$ uniformly in $N$, and agree with $\frac1t$ on $2^{2-N}\leq|t|\leq2^{N-2}$. It is therefore enough to prove
\begin{equation}\label{HNbound}
\|H_N(f,g)\|_{L^r}\lesssim_{a,p,q}\|f\|_{L^p}\,\|g\|_{L^q}
\end{equation}
uniformly in $N$, for Schwartz $f,g$.

\medskip
\noindent\textsf{Step 2: the decomposition.} The form associated with $H_N$ is $\sum_{|j|\leq N}\L_j$, to which we apply the decompositions \eqref{nsing}, \eqref{keydec}, \eqref{formdefcSDec} and \eqref{S+dec}. The stationary pairs are organized into the forms $\L_{j,m}$ of Section \ref{Sstat}; in the frequency dominant regime their finitely many terms are estimated one at a time (see the footnote there). For the spatial dominant component---and, if $a=-\frac12$, for the wedge $j\leq m<2j$---we pass from the multiplier convention to the product-annular convention by means of Lemma \ref{prodannlemma}; the additional pieces produced by this passage are either pieces of $\L^{NS}$, estimated directly after Lemma \ref{prodannlemma}, or negligible in the sense of Lemma \ref{negl}.

\medskip
\noindent\textsf{Step 3: the bounds for the components.} When one input is bounded, first remove the entire negative spatial sum by Proposition \ref{inheritedbounds} and apply the decomposition only to the remaining scales. With this convention Proposition \ref{inheritedbounds} covers $\L^{NSI},\L^{LO},\L^{NS},\L^S_{NL},\L^S_{TR,-}$; the additional pieces of Step 2 are controlled as explained there; Theorem \ref{TRthm}, with (G1) of Section \ref{generala}, covers $\L^S_{TR,+}$ when $a\neq-\frac12$; Theorem \ref{main1hybr}, with (G2)--(G3), covers $\L^S_{H,+}$ for every $a$. For $a=-\frac12$ the component $\L^S_{TR,+}$ is split into the pieces with $m\geq2j$, covered by Proposition \ref{cubicprop} and Section \ref{TRconcl} (Section \ref{amezzolist}), and the wedge $j\leq m<2j$, covered by Theorem \ref{excthm}. Each of the resulting finitely many forms $\L^\star$ obeys, uniformly in $N$, $|\L^{\star}(f,g,h)|\lesssim_{a,p,q}\|f\|_{L^p}\|g\|_{L^q}\|h\|_{L^{r'}}$ if $1\leq r<\infty$, while for $\frac23<r<1$ the associated bilinear operator $T^\star$ satisfies $\|T^\star(f,g)\|_{L^r}\lesssim_{a,p,q}\|f\|_{L^p}\|g\|_{L^q}$ (Lemma \ref{interpolemma}).

\medskip
\noindent\textsf{Step 4: summation.} If $r\geq1$, adding the form bounds and using duality gives \eqref{HNbound}. If $\frac23<r<1$, $H_N=\sum_\star T^\star$ is a finite sum and $\|\sum_\star F_\star\|_{L^r}^r\leq\sum_\star\|F_\star\|_{L^r}^r$ gives \eqref{HNbound} again. Fatou's lemma yields \eqref{mainrmon} for Schwartz inputs and density extends it to all inputs with finite exponents. If $g\in L^\infty$, keep $f,h$ Schwartz and set $y=x+at+t^2$ in the form. The remaining factor $U_t(y)=f(y-(1+a)t-t^2)\overline{h(y-at-t^2)}$ satisfies $\|U_t-U_0\|_1=O(|t|)$ near zero and $\|U_t\|_1=O_M((1+|t|)^{-M})$ at infinity, since its two arguments are separated by $|t|$. Oddness therefore gives convergence of the truncated partial adjoints in $L^1_y$. Testing their limit against $g$ and using \eqref{HNbound} (first for bounded smooth compact approximations to $g$, bounded by $\|g\|_\infty$ and converging almost everywhere) gives the required bound by duality, since $r=p>1$. For $f\in L^\infty$ use $y=x-t$ instead: the two Schwartz factors are now separated by $|at+t^2|$ at infinity. Density in the finite exponent completes the bounded extension. This proves Theorem \ref{main1}. \qed

\section{Proof of Theorem \ref{main2}}\label{Maxoutline}

We present the proof as an outline which details only the modifications relative to the proof of Theorem \ref{main1}. The reductions follow the treatment of the maximal operators $M^{\a}_{a,b}$, $\a\neq2$, in \cite{GL22} (see also \cite{Lac00} for the classical bilinear maximal function), and the analysis is organized as for the bilinear Hilbert transform, along the dividing line between the frequency dominant and the spatial dominant regimes; in the latter the wave-packet analysis is replaced by the chart coordinate approach \textsf{(II)} of the philosophical outlook of Section \ref{structure}.

\subsection{Reductions}\label{maxred}

\noindent\textsf{Positivity and dyadic averages.} Since the kernel of $M^2_{a,b}$ is positive we may assume $f,g\geq0$, and we may assume $r<\infty$. Let $\urho\in C^\infty_0(\R)$ be non-negative and even, with $\supp\urho\subseteq\{\frac14<|t|<4\}$ and $\urho\geq1$ on $\{\frac12\leq|t|\leq 2\}$, and set $\urho_j(t):=2^j\urho(2^jt)$. If $2^{-j-1}<\ep\leq 2^{-j}$, then $\frac{1}{2\ep}\mathbf{1}_{[-\ep,\ep]}\lesssim\sum_{k\geq0}2^{-k}\,\urho_{j+k}$ almost everywhere, and hence
\begin{equation}\label{maxdyadic}
M^{2}_{a,b}(f,g)(x)\lesssim\sup_{j\in\Z}A_j(f,g)(x)\,,\qquad A_j(f,g)(x):=\int_{\R}f(x-t)\,g(x+at+bt^2)\,\urho_j(t)\,dt\,.
\end{equation}
By Observation \ref{Unifb} we take $b=1$.

\medskip
\noindent\textsf{Linearization.} Fix a measurable $j(\cdot):\R\to\Z$ and let $E_j:=\{x\,:\,j(x)=j\}$. It suffices to bound the linearized operator $x\mapsto A_{j(x)}(f,g)(x)$ uniformly in $j(\cdot)$, whose trilinear form is
\begin{equation}\label{maxlin}
\L^{M}(f,g,h):=\int_{\R}A_{j(x)}(f,g)(x)\,\overline{h(x)}\,dx=\sum_{j\in\Z}\uL_{j}(f,g,h_j)\,,\qquad h_j:=h\,\mathbf{1}_{E_j}\,,
\end{equation}
where $\uL_j$ is the form $\L_j$ of Section \ref{Phdepdec} with $\urho$ in place of $\rho$. Compared with \eqref{trilin} there are two new features: the kernel $\urho$ is even and non-negative (no mean zero), and the third input depends on the scale through the truncations $h_j$, which obey
\begin{equation}\label{truncprop}
|h_j|\leq|h|\,,\qquad h_j\,h_{j'}=0\quad(j\neq j')\,,\qquad \sum_{j\in\Z}|h_j|^2=|h|^2\,.
\end{equation}
Only the stationary part of the frequency dominant pieces (Section \ref{maxfreq}) is treated through this linearization: for it the bounds for $r\geq1$ follow by duality from form bounds, while for $\frac23<r<1$ one proves restricted type estimates with the major subset in each choice of bad variable, uniformly in $j(\cdot)$, and interpolates as in Lemma \ref{interpolemma}. All the other pieces are bounded directly, as maximal operators.

\subsection{The decomposition and the inherited components}\label{maxdec}

\noindent\textsf{The scales $j<C_0$.} With $s:=t+\frac a2$ the two input arguments are $x-s+\frac a2$ and $x+s^2-\frac{a^2}{4}$; for $j<C_0$ the bound $\urho_j\lesssim2^j$ and the support condition give an average over $|s|\leq C_{a,C_0}2^{-j}$. The supremum of these terms is controlled by the bilinear maximal function along the parabola applied to two translated inputs, bounded by \cite{LX16}; if one input is in $L^\infty$, the linear maximal inequality in the other input is used instead (parabolic averages are dominated by the Hardy--Littlewood maximal function after splitting $u=s^2$ dyadically).

\medskip
\noindent\textsf{The scales $j\geq C_0$: the frequency split.} Let
$$e:=\begin{cases}3\,, & a\neq-\frac12\,,\\ 4\,, & a=-\frac12\,,\end{cases}$$
let $\chi$ be a smooth even cut-off equal to one on $[-1,1]$ and supported in $[-2,2]$, and let $P_j$ be the Fourier projection with symbol $\chi(2^{-ej}\eta)$. For each $j\geq C_0$ we write $A_j(f,g)=A_j(f,P_jg)+A_j(f,(1-P_j)g)$. On the second term we use the phase decomposition of Section \ref{Reduction}; on the first term we keep the average itself. Thus
\begin{equation}\label{maxsplit}
\sup_{j\geq C_0}A_j(f,g)\leq\sup_{j\geq C_0}A_j(f,|P_jg|)+\sup_{j\geq C_0}\big|A_j(f,(1-P_j)g)\big|\,.
\end{equation} The threshold $2^{ej}$ is the frequency below which the curve $(t,at+t^2)$ cannot be distinguished, at the spatial scale $2^{-j}$, from a straight line in the exponential chart of Section \ref{maxspatial}: $n=ej$ corresponds to $m=(e-2)j$ in the notation of Section \ref{Sstat}, \textit{i.e.} to the dividing line $m=j$ (resp. $m=2j$ for $a=-\frac12$) of Sections \ref{TRplus} and \ref{cubicdecay}.

\subsection{The frequency dominant pieces: the changes in Section \ref{TRplus}}\label{maxfreq}

Consider the terms with second input $(1-P_j)g$ and insert the annular partition in $\eta$; the annulus $|\eta|\approx2^n$ occurs only for $n\geq ej-O(1)$, and we put $m:=n-2j\geq(e-2)j-O(1)$.

\noindent\textsf{Non-stationary part.} The stationary cut-offs cover a neighborhood of all possible critical points on the support of the rescaled kernel $\urho$, since $2^{-j}(\xi-a\eta)=2\cdot2^{-2j}\eta t$ at a critical point. On the complement, we combine the cut-offs with $|\xi-a\eta|\lesssim 2^{n-j}$ ($k=0$) and split the rest into $|\xi-a\eta|\approx2^{k+n-j}$, $k\geq1$. The derivative of the phase in the variable $2^jt$ has size $\gtrsim2^{m+k}$, while on a frequency square of side $\approx\max\{2^n,2^{k+n-j}\}$ each normalized frequency derivative of the multiplier costs at most a fixed power of $2^{m+\max\{j,k\}}$. Since $m\geq j-O(1)$, repeated integrations by parts show that each piece is a bilinear multiplier operator as in Lemma \ref{negl} with $\ep\lesssim_N2^{-N(m+k)}$; hence, by the kernel estimate in the proof of that lemma, it is pointwise dominated by $2^{-N(m+k)}\,Mf\cdot Mg$. Since for each $m$ there are $O(m)$ admissible scales $j$, the supremum in $j$ of the non-stationary part is bounded by $C\,Mf\cdot Mg$, which obeys the required bounds by H\"older's inequality and the maximal theorem.

\noindent\textsf{Stationary part.} Fix one of the finitely many terms of the forms $\L_{j,m}$ of Section \ref{Sstat} and group the pieces as in Section \ref{grouping}, now according to $d:=n-ej$, bounded below. The extra cut-off $1-\chi(2^d\eta/2^n)$ has uniform seminorms on the annulus and is identically one for large $d$, so it can be included in the smooth cut-offs. The single scale estimates (Theorem \ref{ctrlLsmall} for $a\neq-\frac12$, Proposition \ref{cubicprop} for $a=-\frac12$) use no oddness of the kernel and only the $L^\infty$ norm of the third input, with $\|h_j\|_\infty\leq\|h\|_\infty$: they give the gain $2^{-\ep d}$ for positive $d$ (the decaying parameter being $m-j=d$, resp. $m-2j=d$). For bounded nonpositive $d$ use the estimate without decay, by Cauchy--Schwarz in $x$ at fixed translations in the analogue of \eqref{bjmphys}; the projection kernels have uniformly bounded $L^1$ norms. For fixed $d$ the orthogonality of Proposition \ref{Lidecay} is used on the first two inputs, whose annular exponent is $n=ej+d$. In the restricted type estimate the averages of $h_j$ in Lemma \ref{localcrude} are dominated by those of $h$, so that the depth estimates in the proof of Proposition \ref{LiRWT} are unchanged, while in its final Plancherel step the bounded overlap of the bands on each annulus gives
$$\sum_{j}\sum_{l}\sum_{I}\big\|(h_j)^{\,l}_{j,m}\big\|^2_{L^2(20I)}\lesssim\sum_j\|h_j\|_2^2=\|h\|_2^2$$
by \eqref{truncprop}. The major subsets are therefore unchanged, uniformly in $j(\cdot)$ and $d$. The geometric mean of this estimate with the decaying one, as in Section \ref{TRconcl}, gives a summable gain in $d$, and Lemma \ref{interpolemma} gives the strong bounds for the linearized operators. For a finite set of scales one chooses $j(x)$ maximizing the modulus of the stationary output; monotone convergence passes to all scales.

\subsection{The spatial dominant pieces: the exponential chart replaces the wave-packet analysis}\label{maxspatial}

It remains to treat the averages $A_j(f,|P_jg|)$, $j\geq C_0$. Here we follow the chart coordinate approach \textsf{(II)} of the philosophical outlook of Section \ref{structure}: the exponential chart straightens the curve and, thanks to positivity, the error of this straightening is absorbed by a pointwise domination. Let $M$ be the Hardy--Littlewood maximal operator, and set
\begin{equation}\label{expchart}
c:=-\frac{2}{a(1+a)}\,,\qquad \Phi_k(x):=e^{c(x-k)}\quad(k\in\Z)\,,\qquad R(t):=e^{c(at+t^2)}-(1+a)+a\,e^{-ct}\,.
\end{equation}
A direct computation (Taylor expansion at $t=0$) gives
\begin{equation}\label{Rexp}
R(t)=\frac{4(2a+1)}{3a^2(1+a)^2}\,t^3+O_a(t^4)\,,\qquad\textrm{so that}\qquad R(t)=O_a(t^{e})\quad\textrm{for }|t|\leq1\,,
\end{equation}
with $e$ as above: the cubic coefficient vanishes exactly when $a=-\frac12$. Since $\Phi_k(x+at+t^2)=\Phi_k(x)\,e^{c(at+t^2)}$ and $\Phi_k(x-t)=\Phi_k(x)e^{-ct}$, we have the \emph{exact} identity
\begin{equation}\label{chartid}
\Phi_k(x+at+t^2)=(1+a)\,\Phi_k(x)-a\,\Phi_k(x-t)+\Phi_k(x)\,R(t)\,,
\end{equation}
valid for all $x,t$: in the coordinate $X=\Phi_k(x)$ the curve is a straight line up to the error $\Phi_k(x)R(t)$, whose ratio to $X$ is independent of $x$. This is the reason for choosing an exponential chart: a single coordinate serves all the scales $j\geq C_0$ simultaneously.

Fix $k$ and $x\in I_k:=[k,k+1)$. For $j\geq C_0$ and $t\in\supp\urho_j$ we have $|t|\leq2^{2-C_0}$, so that all the points $x-t$, $x+at+t^2$ lie in $3I_k$, where $\Phi_k$ is a diffeomorphism with Jacobian comparable to one. Define $\tilde x=\tilde x(x,t)\in 3I_k$---which exists, $C_0=C_0(a)$ being large---by $\Phi_k(\tilde x)=(1+a)\Phi_k(x)-a\Phi_k(x-t)$; by \eqref{chartid}--\eqref{Rexp}, $|\tilde x-(x+at+t^2)|\lesssim_a|R(t)|\lesssim 2^{-ej}$. Since the convolution kernel of $P_j$ is bounded by $C_N2^{ej}(1+2^{ej}|u|)^{-N}$, moving its center by $O(2^{-ej})$ and summing its spatial annuli gives
\begin{equation}\label{Pjdom}
|P_jg(x+at+t^2)|\lesssim_a Mg(\tilde x)\qquad (x\in I_k,\ t\in\supp\urho_j,\ j\geq C_0)\,.
\end{equation}
Put $X:=\Phi_k(x)$, $T:=X-\Phi_k(x-t)$, so that $\Phi_k(\tilde x)=X+aT$, $|T|\approx|t|$, and $|dT|=|\Phi_k'(x-t)|\,|dt|\approx_a|dt|$. With $F:=f\circ\Phi_k^{-1}$ and $G:=(Mg)\circ\Phi_k^{-1}$ on $\Phi_k(3I_k)$, extended by zero elsewhere, \eqref{Pjdom} gives
\begin{equation}\label{maxline}
\sup_{j\geq C_0}A_j(f,|P_jg|)(x)\lesssim_a\sup_{\delta>0}\frac{1}{2\delta}\int_{|T|\leq\delta}F(X-T)\,G(X+aT)\,dT=:\mathcal{M}_a(F,G)(X)\,,\qquad x\in I_k\,:
\end{equation}
\emph{in the exponential chart, the averages along the curve are dominated by the classical bilinear maximal averages along a line}, with the non-degenerate pair of slopes $(-1,a)$, $a\notin\{0,-1\}$. By the theorem of Lacey \cite[Theorem 1.1]{Lac00}---which covers the maximal averages of $|F(X-\alpha y)\,G(X-y)|$ for every $\alpha\notin\{0,1\}$, here $\alpha=-\frac1a$---the operator $\mathcal{M}_a$ maps $L^p\times L^q$ into $L^r$ for $\frac23<r\leq1$; for $r>1$ one uses H\"older's inequality in $T$ and the linear maximal inequality (with the direct supremum estimate for an input in $L^\infty$). Returning to the variable $x$ on $I_k$, with Jacobians comparable to one,
$$\Big\|\sup_{j\geq C_0}A_j(f,|P_jg|)\Big\|_{L^r(I_k)}\lesssim_{a,p,q}\|f\|_{L^p(3I_k)}\,\|Mg\|_{L^q(3I_k)}\,.$$
Summing the $r$-th powers over $k$ and applying H\"older's inequality in $k$ with the exponents $\frac pr$ and $\frac qr$ (recall $\frac1r=\frac1p+\frac1q$), we obtain the bound $\|f\|_{L^p}\|Mg\|_{L^q}\lesssim\|f\|_{L^p}\|g\|_{L^q}$ for finite $r$, with the obvious modification if $p=\infty$ or $q=\infty$. We notice that for $a=-\frac12$ it is precisely the vanishing of the cubic coefficient in \eqref{Rexp} that permits the cut-off at the frequency $2^{4j}$, matching the range $m\geq2j$ of Proposition \ref{cubicprop}.

\subsection{Conclusion}\label{maxconcl}

The estimates for $j<C_0$, the frequency dominant estimates and the chart estimate \eqref{maxline} bound $\sup_jA_j(f,g)$ in \eqref{maxdyadic} uniformly over finite sets of scales, for bounded compactly supported $f,g\geq0$. Since the averages $A_j$ are positive, \eqref{mainrmonmax} follows by monotone convergence, first in the set of scales and then along the truncations $\min(f,N)\mathbf{1}_{[-N,N]}$, $\min(g,N)\mathbf{1}_{[-N,N]}$ of general inputs $f,g\geq0$; the normalization of Section \ref{maxred} returns to an arbitrary $b\neq0$. This completes the proof of Theorem \ref{main2}, including the value $a=-\frac12$. \qed

\section*{Appendix. Cubic wave-packets: outline of the proof of Theorem \ref{excthm}}
\setcounter{equation}{0}\renewcommand{\theequation}{A.\arabic{equation}}

In this appendix we outline the proof of Theorem \ref{excthm}. In the terminology of the philosophical outlook of Section \ref{structure}, the argument is a \emph{mixture} of the two approaches described there. Following \textsf{(I)}, on the wedge $j\leq m<2j$ the quadratic wave-packets are replaced by \emph{cubic} ones. Following \textsf{(II)}, these are not constructed directly: they are obtained through a local, cubic \emph{chart coordinate}, in which they become ordinary Gabor packets. As a consequence, the proof runs parallel to Sections \ref{twomod}--\ref{tritiles}: each ingredient of the quadratic analysis has a cubic counterpart, recorded in Table \ref{tabdict}, and the steps \textsf{(C1)}--\textsf{(C5)} below follow the order of those sections. For each step we recall what was done in the quadratic case, we describe its cubic counterpart, and we point out what changes. We present only the key ideas, leaving the technical verifications---which are variants of those in Sections \ref{twomod}--\ref{tritiles}---to the reader. Throughout, $a=-\frac12$, $n=m+2j$ and, by Lemma \ref{prodannlemma}, the pieces of \eqref{Lmid} are taken in the product-annular form \eqref{prodann}.

\begin{table}[H]
\centering
\small
\renewcommand{\arraystretch}{1.28}
\setlength{\tabcolsep}{5pt}
\begin{tabular}{p{0.17\textwidth}p{0.37\textwidth}p{0.37\textwidth}}
\hline  
 & \raggedright\textsf{Quadratic case: $j>m$, $a\notin\{0,-1\}$} & \raggedright\textsf{Cubic case: $j\leq m<2j$, $a=-\frac12$}\tabularnewline
\hline
\raggedright Scales at the annulus $n$ & \raggedright $\frac n3<j\leq\frac n2$, so that $2^{n-3j}\leq1$ & \raggedright $\frac n4<j\leq\frac n3$, so that $2^{n-4j}\leq1\leq2^{n-3j}$\tabularnewline
\raggedright Key identity & \raggedright the quadratic identity \eqref{introquad}: the curvature is absorbed by quadratic chirps & \raggedright the cubic identity \eqref{cubicid}: in the chart $X=Q_3(x-\kappa)$ the curve becomes a straight line, up to fourth order terms\tabularnewline
\raggedright What makes it exact & \raggedright Lemma \ref{alias}: frequency bands with compactly supported kernels & \raggedright the reproducing formula \eqref{reproduce}: the bounded residual phase is kept\tabularnewline
\raggedright Separation & \raggedright re-summation of the dyadic pieces of $\frac1t$: the kernels $\sigma_j$ of Lemma \ref{annkernel} & \raggedright Littlewood--Paley decomposition of the summed signed kernel: the kernels $\sigma^{(n)}_k$ of (C2)\tabularnewline
\raggedright Its price & \raggedright endpoint terms and linearization errors (Section \ref{onescale}) & \raggedright even parts of the kernels and extreme scales $k\notin[J,n]$\tabularnewline
\raggedright Wave-packets and tiles & \raggedright Gabor packets times quadratic chirps \eqref{propwave}; parallelograms around central lines & \raggedright Gabor packets times cubic chirps \eqref{cubicpacket}; strips around central parabolas\tabularnewline
\raggedright Common structure at the annulus $n$ & \raggedright ancestors $K_0$ of length $2^{-\lfloor n/3\rfloor-1}$ and parent bands; reference packets of a common slope, via the comparison lemma & \raggedright patches $I_\kappa$ of length $2^{-\lfloor n/4\rfloor-1}$; packets of a common cubic phase, with no comparison lemma\tabularnewline
\raggedright Passage to rectangles & \raggedright removal of the common quadratic phase: the shear \eqref{shear} & \raggedright the chart $x\mapsto X$: the unitary map $U_\kappa$ of (C4)\tabularnewline
\raggedright Forest estimate and energies & \raggedright Proposition \ref{forest} in each reference group; $TT^*$ over the parent bands (Lemma \ref{sqsum}) & \raggedright Proposition \ref{forest} in each patch; Plancherel in the physical variable\tabularnewline
\hline
\end{tabular}
\vspace{5pt}
\caption{\small The dictionary between the quadratic wave-packet analysis of Sections \ref{twomod}--\ref{tritiles}, valid for every $a\notin\{0,-1\}$, and the cubic wave-packet analysis of the wedge $j\leq m<2j$ at $a=-\frac12$. In both cases the price of the separation consists of positive terms with one spatial scale per frequency annulus, controlled by Lemma \ref{onescalesum}.}\label{tabdict}
\end{table}

\headneeds{70pt}\medskip
\noindent\textsf{(C1) Cubic wave-packets and the cubic chart---counterpart of Sections \ref{direct} and \ref{native}.}

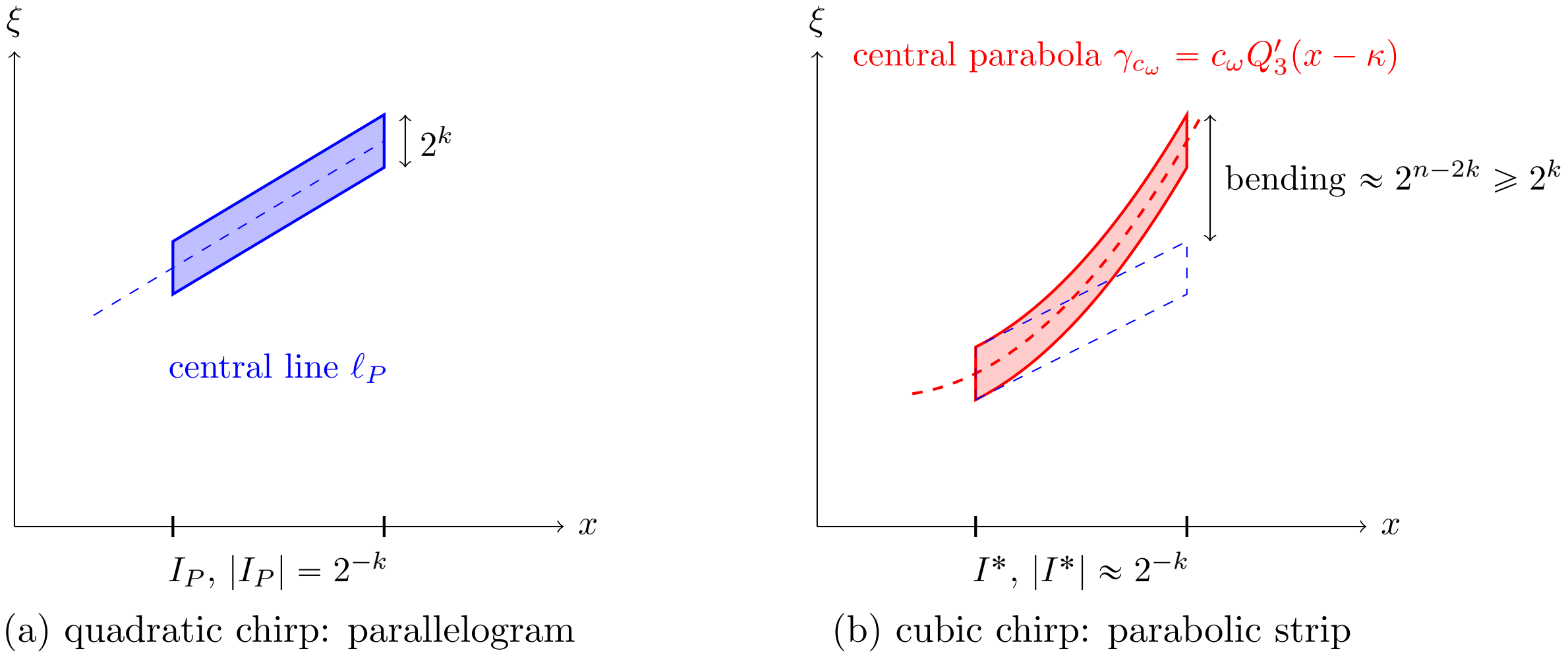
\begin{figure}[H]
\centering
\begin{tikzpicture}[scale=1.06]
\begin{scope}
\draw[->] (0,0)--(5.2,0) node[right]{\footnotesize $x$}; \draw[->] (0,0)--(0,4.5) node[above]{\footnotesize $\xi$};
\draw[thick] (1.5,-0.1)--(1.5,0.1); \draw[thick] (3.5,-0.1)--(3.5,0.1); \node[below] at (2.5,-0.1){\footnotesize $I_P$, $|I_P|=2^{-k}$};
\fill[blue!25,draw=blue,thick] (1.5,2.2)--(3.5,3.4)--(3.5,3.9)--(1.5,2.7)--cycle;
\draw[blue,dashed] (0.75,2.0)--(3.5,3.65);
\draw[<->] (3.7,3.4)--(3.7,3.9); \node[right] at (3.7,3.65){\footnotesize $2^k$};
\node[blue] at (2.5,1.5){\footnotesize central line $\ell_P$};
\node at (2.6,-1.0){\small (a) quadratic chirp: parallelogram};
\end{scope}
\begin{scope}[xshift=7.6cm]
\draw[->] (0,0)--(5.2,0) node[right]{\footnotesize $x$}; \draw[->] (0,0)--(0,4.5) node[above]{\footnotesize $\xi$};
\draw[thick] (1.5,-0.1)--(1.5,0.1); \draw[thick] (3.5,-0.1)--(3.5,0.1); \node[below] at (2.5,-0.1){\footnotesize $I^*$, $|I^*|\approx2^{-k}$};
\fill[red!20,draw=red,thick] plot[domain=1.5:3.5,samples=40] (\x,{1.2+0.5*(\x-1.5)+0.3*(\x-1.5)^2}) -- plot[domain=3.5:1.5,samples=40] (\x,{1.7+0.5*(\x-1.5)+0.3*(\x-1.5)^2}) -- cycle;
\draw[red,thick,dashed] plot[domain=0.9:3.65,samples=40] (\x,{1.45+0.5*(\x-1.5)+0.3*(\x-1.5)^2});
\draw[blue,dashed] (1.5,1.2)--(3.5,2.2)--(3.5,2.7)--(1.5,1.7)--cycle;
\draw[<->] (3.72,2.7)--(3.72,3.9); \node[right] at (3.72,3.3){\footnotesize bending $\approx2^{n-2k}\geq2^k$};
\node[red,anchor=west] at (0.2,4.45){\footnotesize central parabola $\g_{c_\o}=c_\o Q_3'(x-\kappa)$};
\node at (2.6,-1.0){\small (b) cubic chirp: parabolic strip};
\end{scope}
\end{tikzpicture}
\caption{\small The two kinds of tiles at the height $\approx2^n$. (a) In the range $j>m$ (Sections \ref{twomod}--\ref{tritiles}) the packets are quadratic wave-packets, and the tile is the parallelogram of height $2^k$ around the line given by the derivative of the phase: the cubic part of any phase correction would bend this line by $O(2^{n-3k})\leq O(1)$ heights. (b) On the wedge $j\leq m<2j$ at $a=-\frac12$ the packets are the cubic wave-packets \eqref{cubicpacket}, and the tile is the strip of height $\approx2^k$ around the arc of the parabola \eqref{parabola}: the arc bends away from its tangent parallelogram (dashed) by $\approx2^{n-2k}$, which for $k\leq\frac n3$ is at least the height $2^k$ of the tile. At $k\approx\frac n3$ the two pictures coincide up to bounded dilations.}\label{figcubic}
\end{figure}

\smallskip
\noindent\emph{Quadratic case.} For $j>m$ the curvature $t^2$ in the argument of $g$ was traded for quadratic modulations at the trade-off scale $2^{j+m}$ (Step 1 of Section \ref{direct}, made exact in Lemma \ref{alias}), and these modulations were then transferred to the three inputs in the form of quadratic chirps (Step 2 and the identity \eqref{introquad}). On the wedge $j\leq m<2j$ this is no longer possible (Section \ref{amezzolist}): the tiles are bent by the cubic part of the phase by at least their own height, and the natural wave-packets are cubic (Figure \ref{figcubic}).

\figneeds{323pt}{figcubic}

\noindent\emph{Cubic case.} Instead of trading the curvature for modulations and then the modulations for chirps, we perform both steps at once, by a change of variables. Let $c:=-\frac{2}{a(1+a)}=8$ and
\begin{equation}\label{Q3def}
Q_3(u):=u+\frac c2u^2+\frac{c^2}{6}u^3=u+4u^2+\frac{32}{3}u^3\,,\qquad Q_3'(u)=1+8u+32u^2\,,
\end{equation}
the cubic Taylor polynomial of the exponential chart $\frac1c(e^{cu}-1)$ of the approach \textsf{(II)}. A direct computation gives, for every $u,v\in\R$,
\begin{equation}\label{cubicid}
Q_3(u+av+v^2)=(1+a)\,Q_3(u)-a\,Q_3(u-v)+E_3(u,v)\qquad(a=-\tfrac12)\,,
\end{equation}
with $E_3(u,v):=32u^2v^2+12v^4-32uv^3-16v^5+32uv^4+\tfrac{32}{3}v^6$, a residual of degree at least four. This is the cubic counterpart of \eqref{introquad}: the latter states that a triple of quadratic chirps absorbs the term $t^2$, while \eqref{cubicid} states that in the coordinate $Q_3$ the curve itself is a straight line, up to terms of the fourth order. For a general $a$ the residual contains, in addition, the cubic term $-\frac{2(2a+1)}{3a(1+a)}v^3$, which vanishes precisely at $a=-\frac12$: this is the algebraic form of the cubic quasi-resonance.

The residual is small only locally, and this dictates the common structure at a fixed annulus $n$. Let $J:=\lfloor\frac n4\rfloor+1$, so that $2^{n-4J}\leq1$ and $J\leq j$ for every $j\in\J^{mid}_n$, and consider the \emph{patches} $I_\kappa:=[\kappa,\kappa+2^{-J})$, $\kappa\in2^{-J}\Z$ (in this appendix $\kappa$ denotes the left endpoint of a patch, and not a separation parameter). On a patch we use the \emph{chart coordinate}
\begin{equation}\label{chartcoord}
X:=Q_{3,\kappa}(x):=Q_3(x-\kappa)\,,\qquad T:=X-Q_{3,\kappa}(x-t)\,.
\end{equation}
By \eqref{cubicid} with $u=x-\kappa$ and $v=t$, the three arguments $x-t$, $x-\frac t2+t^2$ and $x$ of a piece of $\L^{mid}$ lie, in this coordinate, on the \emph{straight line} $(X-T,\,X-\frac T2,\,X)$ of the bilinear Hilbert transform with slope $a=-\frac12$, up to a displacement of the second one: if $y:=Q_{3,\kappa}^{-1}(X-\frac T2)$ is the physical point of the straight line, then $x-\frac t2+t^2=y+\delta$, with $Q_{3,\kappa}(y+\delta)-Q_{3,\kappa}(y)=E_3(x-\kappa,t)$. Since every monomial of $E_3(u,v)$ contains $v^2$ and has degree at least four, while $Q_3'\approx1$ near the patch, we get $\delta=\delta(x,t)=O\big(2^{-4J}\,2^{-2(j-J)}\big)$ for $|t|\approx2^{-j}$, together with its normalized derivatives $(2^{-J}\partial_x)^\alpha(2^{-j}\partial_t)^\beta\delta$. The patches are the counterparts of the ancestors $K_0$ of Section \ref{hgrouping}, with $\frac n4$ in place of $\frac n3$: in both cases the length of the common interval is the largest one for which the first neglected term of the phase---of size $2^{n-3J}$ there, $2^{n-4J}$ here---remains bounded.

At the frequency $2^n$ the displacement produces the phase $2^n\delta=O\big(2^{n-4J}\,2^{-2(j-J)}\big)=O\big(2^{-2(j-J)}\big)$: bounded, and small only far from the top scale $2^{-J}$ of the patch. To exploit this without destroying the cancellation of the signed kernel, the displacement is kept exactly: in the quadratic case the exactness of the trade-off was secured by Lemma \ref{alias}; here it is secured by the reproducing formula
\begin{equation}\label{reproduce}
g_n(y+\delta)=\int_\R g_n\big(y+2^{-n}z\big)\,\Theta\big(z-2^n\delta\big)\,dz\,,
\end{equation}
valid for an even $\Theta\in\s(\R)$ with $\hat\Theta$ compactly supported and equal to one on the rescaled support of $\hat g_n$. Applied with $y$ the point of the straight line, it turns each piece of $\L^{mid}$ into a superposition---with rapidly decaying weights in the translation parameter $z$---of single scale forms along a straight line in the coordinate $X$, with the kernels $\rho_j(t)\,\Theta\big(z-2^n\delta(x,t)\big)$.

\smallskip
\noindent\emph{What changes.} The chart does in a single step, and for all the frequencies of the annulus at once, what the quadratic modulations did band by band; in exchange, the kernel is no longer $\rho_j(t)$: it depends, slowly, on $x$, and it is no longer odd in $t$.

\headneeds{70pt}\medskip
\noindent\textsf{(C2) The separation---counterpart of Sections \ref{annular} and \ref{onescale}.}

\smallskip
\noindent\emph{Quadratic case.} The kernel $\frac1t$ being homogeneous, the separation was placed in the signed kernel \emph{before} any other operation, by re-summing its dyadic pieces into the kernels $\sigma_j$ of Lemma \ref{annkernel}; the price consisted of two endpoint terms per frequency annulus.

\smallskip
\noindent\emph{Cubic case.} After \textsf{(C1)} the kernels are no longer the dyadic pieces of a homogeneous kernel, and the above device is not available. The separation is extracted from the kernels themselves, as follows:
\begin{itemize}
\item \emph{the even parts are remainders}: by the bound on $2^n\delta$ in \textsf{(C1)}, the even part in $t$ of the kernel, $\frac12\rho_j(t)\big[\Theta\big(z-2^n\delta(x,t)\big)-\Theta\big(z-2^n\delta(x,-t)\big)\big]$, carries the geometric gain $2^{-2(j-J)}$; it produces positive single scale terms which, at a fixed value of $j-J$, have one spatial scale per frequency annulus and are thus controlled by Lemma \ref{onescalesum};
\item \emph{the odd parts have zero mean} in $t$---hence, the Jacobian of the chart being accounted for, also in $T$ at fixed $X$, although they need not be odd in $T$---and their slow dependence on the first variable is removed by a Fourier series expansion (after a smooth localization to an enlargement of the patch), whose coefficients decay rapidly in the Fourier index $\mu$;
\item \emph{the signed sum over the scales is a truncated Hilbert kernel}: for fixed auxiliary parameters $(z,\mu)$, the sum over $j\in\J^{mid}_n$ of the resulting mean zero kernels is a kernel $K^{(n)}$ in the variable $T$ whose symbol obeys, up to rapidly decaying factors in $(z,\mu)$,
\begin{equation}\label{symbolbd}
\big|\partial_\zeta^k\widehat{K^{(n)}}(\zeta)\big|\lesssim_{k,M}|\zeta|^{-k}\,\min\Big\{1,\ 2^{-\frac n4}|\zeta|,\ \big(2^{-\frac n3}|\zeta|\big)^{-M}\Big\}\,,\qquad\zeta\neq0\,;
\end{equation}
\item \emph{its Littlewood--Paley pieces are separated}: decomposing $\widehat{K^{(n)}}$ by means of a partition of unity adapted to the annuli $\{C_02^k\leq|\zeta|\leq4C_02^k\}$, $k\in\Z$, we obtain kernels $\sigma^{(n)}_k$ at the scales $2^{-k}$ which are the exact analogues of the kernels $\sigma_j$: their Fourier transforms live in a large annulus, and this is all that was used of $\sigma$ in Sections \ref{model}--\ref{tritiles}. The pieces with $k\notin[J,n]$ are, again, single scale remainders with a geometric gain.
\end{itemize}

\smallskip
\noindent\emph{What changes.} The separation is produced \emph{after} the change of variables, and from the summed signed kernel---whose zero mean is inherited from the oddness of $\rho$---rather than from the homogeneity of $\frac1t$. In both cases its price consists of positive terms with one spatial scale per frequency annulus.

\headneeds{70pt}\medskip
\noindent\textsf{(C3) The model---counterpart of Section \ref{model}.}

\smallskip
\noindent\emph{Quadratic case.} After factoring out the quadratic chirps, each linearized form became the flat form \eqref{flat}, with the symbol $\hat\sigma\big(2^{-j}(\xi-\eta)\big)$; its discretization (Whitney squares, Fourier series, Gabor reproducing formula) produced the refined model, the band projection of the second input being moved onto the packet in Lemma \ref{modwin}.

\smallskip
\noindent\emph{Cubic case.} With $\sigma^{(n)}_k$ in place of $\sigma_j$, the main term is the sum over $n$ and $J\leq k\leq n$ of the forms
\begin{equation}\label{flatX}
\iint_{\R^2}F(X-T)\,G\Big(X-\frac T2\Big)\,\overline{H(X)}\,\sigma^{(n)}_k(T)\,dT\,dX=\iint_{\R^2}\hat F(\xi)\,\hat G(\eta)\,\overline{\hat H(\xi+\eta)}\,\widehat{\sigma^{(n)}_{k}}\Big(\xi+\frac\eta2\Big)\,d\xi\,d\eta\,,
\end{equation}
where $F$, $G$, $H$ are the three inputs, localized to a fixed enlargement of the patch and expressed in the coordinate $X$ (the second one being localized before its translation by $2^{-n}z$, and the third one carrying a unimodular factor). These are the flat forms \eqref{flat} with $l=0$ and with the singular line $\xi=a\eta=-\frac\eta2$, and the discretization of Sections \ref{whitney}--\ref{sampling} applies verbatim. It produces a positive model indexed by \emph{ordinary} tri-tiles in the coordinate $X$---triples of rectangles $I\times\o_i$ with $|I|=2^{-k}$, $|\o_i|\approx2^k$, whose frequency centers $(\xi_1,\xi_2,\xi_1+\xi_2)$ obey the sum relation and the separation $|\xi_1+\frac{\xi_2}{2}|\approx C_02^k$---and built from Gabor packets: the analogue of the refined model \eqref{mainrmonhybsep}.

\smallskip
\noindent\emph{What changes.} There are no chirps to factor out and no frequency bands to cut; hence Lemma \ref{modwin} and the mismatch index $d$ have no counterpart. The chart has done, in advance, the work of the quadratic modulations.

\headneeds{70pt}\medskip
\noindent\textsf{(C4) Cubic wave-packets on patches---counterpart of Sections \ref{tritilesdef}--\ref{refgroup}.}

\smallskip
\noindent\emph{Quadratic case.} The slopes of the parallelogram tiles depend on the scale and on the frequency band. In order to compare the tiles of different scales we grouped them under ancestors $K_0$ and parent bands, we replaced each wave-packet by a reference packet of a common slope, at a geometric cost (Lemma \ref{complemma}), and only then we removed the common quadratic phase---the shear \eqref{shear}---which turned the parallelograms of a group into rectangles.

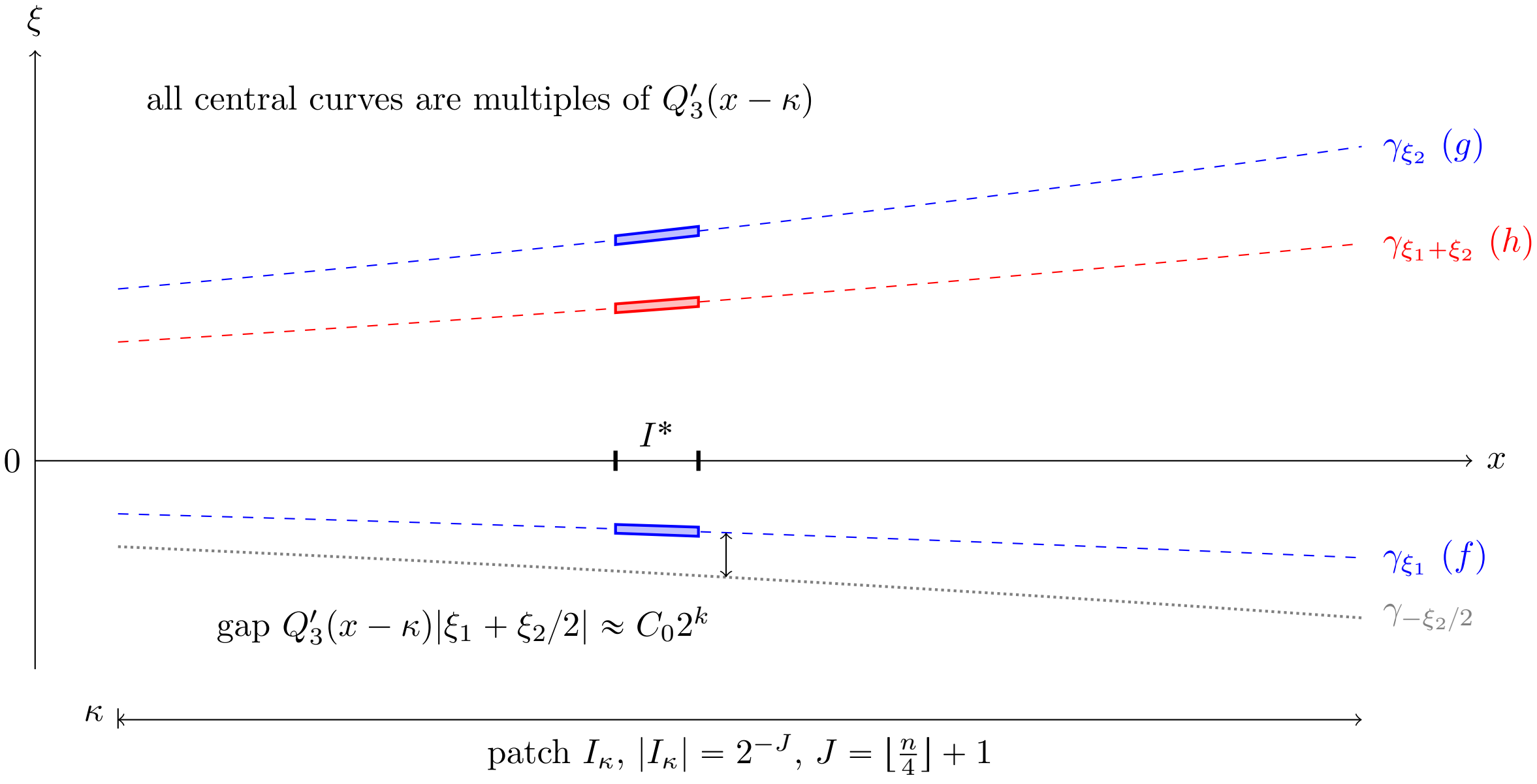
\begin{figure}[H]
\centering
\begin{tikzpicture}[xscale=1.4,yscale=1.28]
\def\prof(#1){(1+0.07*(#1-0.6)+0.00245*(#1-0.6)^2)}
\draw[->] (0,2.1)--(10.4,2.1) node[right]{\footnotesize $x$}; \draw[->] (0,0.45)--(0,5.35) node[above]{\footnotesize $\xi$};
\node[left] at (0,2.1){\footnotesize $0$};
\draw[<->] (0.6,0.05)--(9.6,0.05); \node[below] at (5.1,0.05){\footnotesize patch $I_\kappa$, $|I_\kappa|=2^{-J}$, $J=\lfloor\frac n4\rfloor+1$};
\draw (0.6,0.14)--(0.6,-0.02); \node[left] at (0.6,0.1){\footnotesize $\kappa$};
\draw[very thick] (4.2,2.02)--(4.2,2.18); \draw[very thick] (4.8,2.02)--(4.8,2.18); \node[above] at (4.5,2.1){\footnotesize $I^*$};
\foreach \c/\col in {1.36/blue,-0.42/blue,0.94/red}{
 \draw[\col,dashed] plot[domain=0.6:9.6,samples=44] (\x,{2.1+\c*\prof(\x)});
 \fill[\col!25,draw=\col,thick] plot[domain=4.2:4.8,samples=12] (\x,{2.1+(\c-0.027)*\prof(\x)}) -- plot[domain=4.8:4.2,samples=12] (\x,{2.1+(\c+0.027)*\prof(\x)}) -- cycle;
}
\draw[gray,densely dotted,thick] plot[domain=0.6:9.6,samples=44] (\x,{2.1-0.68*\prof(\x)});
\node[blue,right] at (9.65,{2.1+1.36*\prof(9.6)}){\footnotesize $\g_{\xi_2}$ ($g$)};
\node[blue,right] at (9.65,{2.1-0.42*\prof(9.6)}){\footnotesize $\g_{\xi_1}$ ($f$)};
\node[red,right] at (9.65,{2.1+0.94*\prof(9.6)}){\footnotesize $\g_{\xi_1+\xi_2}$ ($h$)};
\node[gray,right] at (9.65,{2.1-0.68*\prof(9.6)}){\footnotesize $\g_{-\xi_2/2}$};
\draw[<->] (5.0,{2.1-0.68*\prof(5)})--(5.0,{2.1-0.42*\prof(5)});
\node[fill=white,inner sep=1pt,below] at (3.1,0.98){\footnotesize gap $Q'_3(x-\kappa)|\xi_1+\xi_2/2|\approx C_0 2^k$};
\node[anchor=west] at (0.7,4.95){\footnotesize all central curves are multiples of $Q'_3(x-\kappa)$};
\end{tikzpicture}
\caption{\small A tri-tile of cubic wave-packets over an interval $I^*\subseteq I_\kappa$, $|I^*|\approx2^{-k}$, at the height $\approx2^n$ (vertical scale compressed). The three central curves are the parabolas $\g_{\xi_1},\g_{\xi_2},\g_{\xi_1+\xi_2}$, scalar multiples of the common profile $Q_3'(\cdot-\kappa)$ of the patch; the sum relation and the separation $|\xi_1+\frac{\xi_2}{2}|\approx C_02^k$ from the dotted comparison curve are read off in the coordinate $X=Q_3(x-\kappa)$, where the three tiles are ordinary rectangles. Compare with Figure \ref{figtritile}.}\label{figcubictri}
\end{figure}

\smallskip
\noindent\emph{Cubic case.} The model of \textsf{(C3)} lives in the chart coordinate, where its tiles are rectangles from the very beginning; let us read it in the physical variable. Through the unitary map $U_\kappa\psi(x):=Q_3'(x-\kappa)^{\frac12}\,\psi\big(Q_{3,\kappa}(x)\big)$, a Gabor packet $\psi_P=e^{ic_\o X}\theta(X)$ of this model, with the spatial scale $|I|=2^{-k}$, becomes
\begin{equation}\label{cubicpacket}
U_\kappa\psi_P(x)=Q_3'(x-\kappa)^{\frac12}\,\theta\big(Q_{3,\kappa}(x)\big)\,e^{i\,c_\o\,Q_3(x-\kappa)}\,,
\end{equation}
a \emph{cubic wave-packet}: its amplitude is adapted to the physical interval $I^*:=Q_{3,\kappa}^{-1}(I)$ and its phase is a \emph{cubic chirp}, whose derivative is the \emph{parabola}
\begin{equation}\label{parabola}
\g_{c_\o}(x):=c_\o\,Q_3'(x-\kappa)=c_\o\big(1+8(x-\kappa)+32(x-\kappa)^2\big)\,.
\end{equation}
Its time-frequency portrait is a \emph{parabolic strip} of height $\approx2^k$ around the arc of $\g_{c_\o}$ over $I^*$, the cubic analogue of the parallelograms of Section \ref{tritilesdef} (Figure \ref{figcubictri}).

\figneeds{336pt}{figcubictri}

\noindent\emph{What changes.} All the central parabolas of a patch are multiples of the single profile $Q_3'(\cdot-\kappa)$; hence one change of variables---the chart---maps \emph{all} the parabolic strips of the patch onto rectangles, simultaneously for all the scales and all the frequencies, and, $U_\kappa$ being unitary, the cubic wave-packets of a patch inherit the \emph{exact} orthogonality relations of the Gabor packets. Thus the patch plays the role of the ancestor $K_0$, the common cubic phase that of the reference quadratic phase and the chart that of the shear; but there are no parent bands and no reference packets, \emph{no comparison lemma is needed}, and the comparison error of Section \ref{comperror} has no counterpart. This is the benefit of producing the wave-packets through a chart; its cost was paid in \textsf{(C1)} and \textsf{(C2)}: the residual phase, and the loss of the homogeneity and of the oddness of the kernel.

\headneeds{70pt}\medskip
\noindent\textsf{(C5) The forest estimate and the summation---counterpart of Sections \ref{treesec}--\ref{restricted}.}

\smallskip
\noindent\emph{Quadratic case.} The forest estimate of Proposition \ref{forest} was applied in each reference group; the energies of the groups were square summed over the parent bands by a $TT^*$ argument (Lemma \ref{sqsum}), the sizes were controlled by averages, and the restricted summation was done in Section \ref{restricted}.

\smallskip
\noindent\emph{Cubic case.} Inside each patch the tri-tiles of the scales $J\leq k\leq n$ form the analogue of a reference group, and Proposition \ref{forest} applies to them in its classical form, with a vanishing common curvature. The energies are bounded by the $L^2$ norms of the three inputs localized to the patch---the chart has Jacobian $1+O(2^{-J})$---and their square sum over the patches and over the annuli follows from the bounded overlap of the localizations and from \eqref{annplanch}. The sizes are bounded by the averages of the inputs over the physical intervals $I^*$ of the tiles; here a chart interval $I$ lying outside the image of a fixed enlargement of the patch---its tile only sees the tails of the packets---is first moved, in the chart coordinate and keeping its length, next to this image, so that $|I^*|\approx2^{-k}\geq2^{-n}$ in all cases. The restricted summation is then the one of Section \ref{restricted}, with the pairs (patch, annulus) in place of the groups $(n,K_0,b)$, followed by the summation over the auxiliary parameters $(z,\mu)$, against their rapidly decaying weights.

\smallskip
\noindent\emph{What changes.} There is one group per patch and no parent bands; hence no analogue of Lemma \ref{sqsum} is needed: the orthogonality between the frequency annuli is used in the physical variable only. Adding the remainders of \textsf{(C2)} we obtain Theorem \ref{excthm}.

\section*{Acknowledgments}

The author was partially supported by the NSF grant DMS-2400238 and by the Simons Travel grant MPS-TSM-00008072. The author is grateful to his Purdue colleague Xiangxiong Zhang for offering him access to his Claude team account.

\section*{AI disclosure}

The main body of this paper---in particular the key ideas of its crux, Sections \ref{TRplus}--\ref{tritiles}, and, most importantly, the higher order wave-packet point of view \textsf{(I)} of the philosophical outlook in Section \ref{structure}---is due solely to the author, and it was completed by the author during 2025, in the form of a set of \LaTeX{} notes. These notes were subsequently provided to two AI systems, OpenAI's ChatGPT 6.2 Astra and Anthropic's Claude Fable 5.2, whose role was that of an assistant: they helped with refining the estimates, with addressing the technical issues and with rounding up the write-up into its present form. In addition, the AI suggested the chart coordinate point of view \textsf{(II)}, which is used in Section \ref{Maxoutline} and, in a local cubic form, in the Appendix.

\end{document}